\documentclass[11pt,a4paper]{amsart}
\usepackage[T1]{fontenc}
\usepackage[utf8]{inputenc}
\usepackage{lmodern}
\usepackage{amsmath,amssymb,amsfonts,amsthm,mathtools,mathrsfs}
\usepackage{mathdots}
\usepackage{mathabx}
\usepackage{aligned-overset}
\usepackage[a4paper,top=2.5cm,bottom=2.5cm,left=2.3cm,right=2.3cm]{geometry}
\usepackage{microtype}
\usepackage{xcolor}
\usepackage{float}
\usepackage{tikz}
\usetikzlibrary{arrows.meta,decorations.pathreplacing}
\definecolor{DeepTeal}{HTML}{005F65}
\definecolor{Burgundy}{HTML}{70304B}
\usepackage[colorlinks=true,linkcolor=DeepTeal,citecolor=Burgundy,urlcolor=DeepTeal]{hyperref}
\hypersetup{
  pdftitle={Blow-ups and rectifiability of sets of finite perimeter in Carnot groups},
  pdfauthor={Simone Verzellesi},
  pdfsubject={Geometric measure theory in Carnot groups},
  pdfdisplaydoctitle=true
}
\usepackage[noabbrev,capitalize,nameinlink]{cleveref}
\Crefname{subsection}{Subsection}{Subsections}
\Crefname{equation}{}{}
\creflabelformat{equation}{\textup{(#2#1#3)}}

\makeatletter
\renewcommand{\tableofcontents}{%
  \begingroup
  \vspace{-1.7\linespacing}%
  \small
  \renewcommand{\contentsnamefont}{\raggedright\normalfont\Large\bfseries}%
  \def\@pnumwidth{1.55em}%
  \def\@tocrmarg{2.55em}%
  \def\@dotsep{4.5}%
  \def\tocsection##1##2##3{%
    \@ifnotempty{##2}{\numberline{##2}}##3}%
  \let\tocsubsection\tocsection
  \def\l@section{\@tocline{1}{.22em plus 1pt minus 1pt}{0pt}{1.5em}{\bfseries}}%
  \def\@tocpagenum##1{\hss##1}%
  \def\l@subsection{\@dottedtocline{2}{1.5em}{2.3em}}%
  \@starttoc{toc}\contentsname
  \par\removelastskip 
  \endgroup
}

\AddToHook{env/figure/begin}{\renewcommand{\@captionfont}{\normalfont\small}}

\renewcommand{\@secnumfont}{\bfseries}
\renewcommand{\section}{\@startsection{section}{1}{\z@}%
  {-1.2\linespacing \@plus -.5\linespacing \@minus -.2\linespacing}%
  {.6\linespacing}{\normalfont\fontsize{14}{17}\selectfont\bfseries\centering}}
\renewcommand{\subsection}{\@startsection{subsection}{2}{\z@}%
  {-.9\linespacing \@plus -.4\linespacing \@minus -.2\linespacing}%
  {.35\linespacing}{\normalfont\fontsize{12}{15}\selectfont\bfseries\raggedright}}
\makeatother

\numberwithin{equation}{section}
\theoremstyle{plain}
\newtheorem{theorem}{Theorem}[section]
\newtheorem{lemma}[theorem]{Lemma}
\newtheorem{proposition}[theorem]{Proposition}
\newtheorem{corollary}[theorem]{Corollary}
\newcommand{\R}{\mathbb R}
\newcommand{\G}{\mathbb G}
\newcommand{\F}{\mathbb F}
\newcommand{\g}{\mathfrak g}
\newcommand{\dd}{\,\mathrm d}
\newcommand{\loc}{\mathrm{loc}}
\newcommand{\hhh}{\mathcal H}
\newcommand{\ind}{\mathbf{1}}
\newcommand{\pE}{\ind_E}
\newcommand{\mres}{\mathbin{\rule{0.065em}{0.60em}\rule{0.50em}{0.065em}}}

\newcommand{\ad}{\operatorname{ad}}
\DeclareMathOperator{\spt}{spt}
\DeclareMathOperator{\Card}{Card}
\allowdisplaybreaks[1]

\title[Blow-ups and rectifiability in Carnot groups]
  {Blow-ups and rectifiability of sets\\
   of finite perimeter in Carnot groups}
\author[S.~Verzellesi]{Simone Verzellesi}
\address{Department of Decision Sciences and BIDSA, Bocconi University\\
   Via R\"ontgen 1, 20136 Milano, Italy}
\email{simone.verzellesi@unibocconi.it}
\date{\today}
\thanks{\textit{Acknowledgements.} The author thanks Francesco Serra Cassano for his insightful suggestions about the content of this work.}
\thanks{\textit{Memberships and funding information.} S.V. is a member of INdAM--GNAMPA. S.V. received funding through INdAM-GNAMPA 2026 Project \emph{Variational, Geometric, and Analytic Perspectives on Regularity}, CUP E53C25002010001. S.V. received funding from the European Union: the European Research Council (ERC), through StG “ANGEVA”, project number: 101076411. Views and opinions expressed are however those of the author only and do not necessarily reflect those of the European Union or the European Research Council. Neither the European Union nor the granting authority can be held responsible for them.}
\thanks{\textit{AI usage statement.} The author used ChatGPT-6 Astra, ChatGPT-6.2 Astra, and ChatGPT-6.3 Astra to assist in the development of ideas and proofs and in the revision of the manuscript. The author has fully rewritten the presentation of all ideas developed with AI assistance, with the aim of adhering to his usual standards of mathematical rigor and clarity of exposition.}
\thanks{\textit{Conflict of interest.} The author has no financial interests or conflicts of interest related to the subject matter.}
\thanks{\textit{Data availability statement.} Data sharing is not applicable, as no datasets were generated or analyzed during this study.}
\makeatletter
\renewcommand{\@settitle}{%
  \begin{center}
    \fontsize{14}{17}\selectfont\bfseries
    \uppercasenonmath\@title
    \@title
  \end{center}%
}
\renewcommand{\@setauthors}{%
  \begingroup
  \centering\footnotesize
  \def\printauthor##1\and##2\@nil{%
    {\normalsize\scshape ##1\par}%
    \vspace{2pt}%
    \def\remainingauthors{##2}%
  }%
  \def\author##1{\medskip\expandafter\printauthor\remainingauthors\@nil}%
  \def\address##1##2{##2\par}%
  \def\email##1##2{\href{mailto:##2}{\texttt{##2}}\par}%
  \vspace{10pt}%
  \expandafter\printauthor\authors\and\@nil
  \addresses
  \endgroup
  \global\let\addresses\@empty
}
\makeatother

\begin{document}

\begin{abstract}
We prove that, in every Carnot group, the blow-ups of a set of locally finite horizontal perimeter converge at almost every perimeter point to the vertical halfspace determined by the horizontal inner normal. As a consequence, the reduced boundary is countably rectifiable by intrinsic regular hypersurfaces.
\end{abstract}

\maketitle
\tableofcontents
\clearpage

\section{Introduction}

De Giorgi~\cite{DG} proved that the reduced boundary of a set $E\subseteq\R^n$ of locally finite perimeter can be covered, up to a set of zero $(n-1)$-dimensional Hausdorff measure, by countably many hypersurfaces of class $C^1$. A crucial ingredient in his proof is the \emph{blow-up theorem}. More precisely, for \emph{every} point $p$ of the reduced boundary of $E$, we have
\begin{equation*}
 \ind_{(E-p)/r}\longrightarrow\ind_{H_{\nu_E(p)}}
 \qquad\text{in }L^1_{\loc}(\R^n)
 \quad\text{as }r\downarrow0,
\end{equation*}
where $\nu_E(p)$ denotes the inner unit normal to $E$ at $p$ and $H_\nu=\{x\in\R^n:\langle x,\nu\rangle>0\}$.

\medskip
In the setting of Carnot groups, Franchi, Serapioni and Serra Cassano established the analogues of De Giorgi's blow-up and rectifiability theorems, first in the Heisenberg groups~\cite{FSSC01} and subsequently in all Carnot groups of step two~\cite[Theorems~3.1 and~3.4]{FSSC03}. Here, blow-ups are defined by means of left translations and group dilations, and the roles of Euclidean halfspaces and $C^1$ hypersurfaces are played by vertical halfspaces and intrinsic regular hypersurfaces, respectively. Already in step three, however, the blow-up theorem may fail at individual points of the reduced boundary. Indeed, in the Engel group, the same authors constructed a set of locally finite horizontal perimeter whose blow-ups at a point of its reduced boundary converge to a set which is not a vertical halfspace~\cite[Example~1]{FSSC03}.

\medskip
Ambrosio~\cite[Section~10, Problem~1]{Amb03} raised the question of whether the rectifiability theorem extends to arbitrary Carnot groups. An important contribution towards the solution of this problem was made by Ambrosio, Kleiner and Le Donne~\cite[Theorem~1.2]{AKLD}: in every Carnot group, at almost every perimeter point of a set of locally finite horizontal perimeter, the blow-ups converge to the vertical halfspace determined by the horizontal inner normal along \emph{some} sequence of scales. In this paper, we prove that, at almost every perimeter point, this convergence holds along \emph{every} sequence of scales. As a consequence, we establish the rectifiability of the reduced boundary in arbitrary Carnot groups.

\medskip
To state our main result, let $\G$ be a Carnot group with group law $\ast$ and dilations $\delta_r$. We fix a scalar product $\langle\cdot,\cdot\rangle$ on the first layer $V_1$ of its Lie algebra, and denote by $\hhh$ the horizontal distribution obtained by left translation of $V_1$. The natural distance on $\G$ associated with this sub-Riemannian structure is the \emph{Carnot--Carath\'eodory distance}, which we denote by $d$. We write $B(p,r)$ for the open ball of center $p$ and radius $r$ with respect to $d$. Given a set $E\subseteq\G$ of locally finite horizontal perimeter, we denote by $\mu_E$ and $\nu_E$ its \emph{perimeter measure} and \emph{horizontal inner normal}, respectively, so that
\begin{equation*}
 D_{\hhh}\pE=\nu_E\mu_E,\qquad
 \mu_E=|D_{\hhh}\pE|.
\end{equation*}
Denoting by $\pi_1$ the projection onto $V_1$ in exponential coordinates, we set
\begin{equation*}
 E_{p,r}=\delta_{1/r}(p^{-1}\ast E),\qquad
 H_\nu=\{g\in\G:\langle\pi_1(g),\nu\rangle>0\}
\end{equation*}
for every $p\in\G$, every $r>0$ and every unit vector $\nu\in V_1$. We call $E_{p,r}$ the \emph{blow-up} of $E$ at the point $p$ and scale $r$, and $H_\nu$ the \emph{centered vertical halfspace} with inner normal $\nu$. Its left translates are called \emph{vertical halfspaces}. Finally, an \emph{intrinsic regular hypersurface}, or $C^1_{\hhh}$ hypersurface, is locally the zero set of a continuous function with continuous, nonvanishing horizontal gradient.

\begin{theorem}\label{universal}
Let $\G$ be a Carnot group of homogeneous dimension $Q$, and let $E\subseteq\G$ be a set of locally finite horizontal perimeter. Then, for $\mu_E$-almost every $p\in\G$, we have
\begin{equation}\label{eq_flat}
 \ind_{E_{p,r}}\longrightarrow\ind_{H_{\nu_E(p)}}
 \qquad\text{in }L^1_{\loc}(\G)
 \quad\text{as }r\downarrow0.
\end{equation}
Moreover, there exist countably many $C^1_{\hhh}$ hypersurfaces $S_i\subseteq\G$ such that
\begin{equation*}
 \mathcal S^{Q-1}\left(\partial_{\hhh}^*E\setminus\bigcup_{i=1}^{\infty} S_i\right)=0,
\end{equation*}
where $\partial_{\hhh}^*E$ is the reduced boundary of $E$ and $\mathcal S^{Q-1}$ is the spherical Hausdorff measure associated with $d$.
\end{theorem}

The rectifiability of the reduced boundary of $E$ follows from~\Cref{eq_flat} by a general criterion recalled by Bellettini and Le Donne~\cite[Theorem~7.2]{BLD}. Alternatively, one can appeal to the Marstrand--Mattila rectifiability criterion established by Merlo~\cite[Theorem~3 and Proposition~B.13]{Mer}, or to a volume approximation criterion of Idu and Maiale (see~\cite[Lemma~5.7 and Remark~5.9(i)]{IM}). Regarding the latter, denoting by $|\cdot|$ the Haar measure on $\G$, we can equivalently express~\Cref{eq_flat} as
\begin{equation*}
 \big|(E\triangle(p\ast H_{\nu_E(p)}))\cap B(p,r)\big|=o(r^Q)
 \qquad\text{as }r\downarrow0.
\end{equation*}
This is precisely the first-order approximation required by the latter criterion.

\medskip
A different approach to the rectifiability problem was pursued by Don, Le Donne, Moisala and Vittone~\cite[Theorems~1.5 and~1.6]{DLMV}. They proved that, in every Carnot group, the \emph{whole} reduced boundary of a set of locally finite horizontal perimeter can be covered by countably many sets satisfying an \emph{outer cone property}. More precisely, for each such set $\Gamma$, there exists a nonempty open set $C\subseteq\G$, invariant under group dilations, such that
\begin{equation*}
 \Gamma\cap(p\ast C)=\varnothing
 \qquad\text{for every }p\in\Gamma.
\end{equation*}
Under an additional algebraic assumption on $\G$, they also proved that the reduced boundary can be covered, up to a set of vanishing $\mathcal S^{Q-1}$ measure, by countably many intrinsic Lipschitz graphs. This assumption is satisfied by all filiform Carnot groups, including the Engel group.

\medskip
The \emph{essential boundary} of $E$ consists of the points at which $E$ has neither density zero nor density one. Since the essential boundary is contained in the reduced boundary up to a set of vanishing $\mathcal S^{Q-1}$ measure~\cite[Theorem~4.2]{DV}, \Cref{universal} also yields its countable rectifiability by $C^1_{\hhh}$ hypersurfaces. By localization, as in \Cref{sec_tangents}, we thus obtain the \emph{rectifiability property} of Don and Vittone~\cite[Definition~1.4]{DV} in every Carnot group.

\medskip
The rectifiability of the reduced boundary also allows us to apply the area formula established by Magnani~\cite[Theorem~1.2]{Mag}. More precisely, in every Carnot group $\G$, there exists a positive function $\sigma$ on the unit sphere of $V_1$ such that, for every set $E\subseteq\G$ of locally finite horizontal perimeter, we have
\begin{equation}\label{perimeter_area_formula}
 \mu_E=\sigma(\nu_E)\,\mathcal S^{Q-1}\mres\partial_{\hhh}^*E.
\end{equation}
\Cref{universal} has further consequences for the fine properties of functions of bounded horizontal variation. Indeed, Julia, Nicolussi Golo and Vittone~\cite[Corollary~3.6]{JNV} proved that, for every $C^1_{\hhh}$ hypersurface $S$ and every $p\in S$, the limit
\begin{equation*}
 \lim_{r\downarrow0}
 \frac{\mathcal S^{Q-1}(S\cap B(p,r))}{r^{Q-1}}
\end{equation*}
exists, is finite and strictly positive, and depends only on the horizontal normal to $S$ at $p$. In particular, every Carnot group satisfies the \emph{density property} of Don and Vittone~\cite[Definition~3.8]{DV}. Combining this result with \Cref{universal}, we obtain the following corollary from~\cite[Theorems~1.5,~1.6 and~1.7]{DV} whenever $\dim V_1\ge2$. The one-dimensional case is classical. Given a function $u$ of bounded horizontal variation, we denote by $S_u$ and $J_u$ its approximate discontinuity set and approximate jump set, respectively, and write
\begin{equation*}
 D_{\hhh}u
 =D_{\hhh}^a u+D_{\hhh}^j u+D_{\hhh}^c u
\end{equation*}
for the decomposition of its distributional horizontal gradient into its absolutely continuous, jump and Cantor parts.

\begin{corollary}\label{bv_consequences}
Let $\G$ be a Carnot group of homogeneous dimension $Q$, let $\Omega\subseteq\G$ be open, and let $u\colon\Omega\to\R^k$ be a function of bounded horizontal variation. Then the following statements hold.
\begin{enumerate}
\item[\textup{(i)}] The set $S_u$ is countably rectifiable by $C^1_{\hhh}$ hypersurfaces, and
\begin{equation*}
 \mathcal S^{Q-1}(S_u\setminus J_u)=0.
\end{equation*}
\item[\textup{(ii)}] For every Borel set $B\subseteq\Omega$ of $\sigma$-finite $\mathcal S^{Q-1}$ measure, we have
\begin{equation*}
 |D_{\hhh}^c u|(B)=0.
\end{equation*}
\item[\textup{(iii)}] Denoting by $\sigma$ the function appearing in the area formula~\Cref{perimeter_area_formula} for the perimeter measure, we have
\begin{equation*}
 D_{\hhh}^j u
 =\sigma(\nu_u)(u^+-u^-)\otimes\nu_u\,
 \mathcal S^{Q-1}\mres J_u,
\end{equation*}
where $\nu_u$ denotes the horizontal jump normal and $u^+$ and $u^-$ are the corresponding approximate traces of $u$.
\end{enumerate}
\end{corollary}

\medskip
In connection with~\textup{(i)}, we point out that the countable rectifiability of the approximate jump set $J_u$ has recently been established for every locally integrable function $u$, in the more general setting of equiregular Carnot--Carath\'eodory spaces (see~\cite[Theorem~1.1]{DM}).

\subsection*{Tangents and sets with constant horizontal normal}

We now return to the blow-up problem. Let $E\subseteq\G$ be a set of locally finite horizontal perimeter, and fix $p\in\partial_{\hhh}^*E$. We say that a measurable set $F\subseteq\G$ is a \emph{tangent} of $E$ at $p$ if
\begin{equation*}
 \ind_{E_{p,r_j}}\longrightarrow\ind_F
 \qquad\text{in }L^1_{\loc}(\G)
 \quad\text{for some sequence }r_j\downarrow0.
\end{equation*}
At \emph{every} point of the reduced boundary, the family of blow-ups is relatively compact in $L^1_{\loc}(\G)$ as $r\downarrow0$ (see~\Cref{prop_tangents}). Consequently, to establish~\Cref{eq_flat} at $p$, it suffices to show that every tangent of $E$ at $p$ coincides with $H_{\nu_E(p)}$ up to a Haar-null set.

\medskip
A fundamental observation is that all tangents of $E$ at $p$ have the same \emph{constant horizontal normal}. More precisely, every such tangent $F$ has locally finite horizontal perimeter and satisfies
\begin{equation*}
 D_{\hhh}\ind_F=\nu_E(p)\mu_F,\qquad
 e\in\spt\mu_F,
\end{equation*}
where $e$ denotes the identity of $\G$ (see \Cref{prop_tangents}). Franchi, Serapioni and Serra Cassano~\cite[Lemma~3.2]{FSSC03} proved that, in Carnot groups of step two, every nontrivial set with constant horizontal normal is a vertical halfspace (see also~\cite[Proposition~5.4]{AKLD} for a different proof). Since $e\in\spt\mu_F$, the boundary of this halfspace passes through the identity, and hence $F=H_{\nu_E(p)}$ up to a Haar-null set. The same rigidity property holds in certain Carnot groups of higher step. Indeed, Marchi~\cite[Theorems~3.10,~4.12 and~4.13]{Mar} proved that every nontrivial set with constant horizontal normal is a vertical halfspace in Carnot groups of type $\star$, a class containing groups of arbitrarily large step. He thus obtained~\Cref{eq_flat} at \emph{every} point of the reduced boundary, and deduced its rectifiability. These results were subsequently extended by Le Donne and Moisala~\cite[Theorem~1.5 and Corollary~1.6]{LDM} to the strictly larger class of Carnot groups of type $\Diamond$. In step three, the same authors obtained a complete characterization of the groups enjoying this rigidity property~\cite[Theorem~1.2]{LDM}. More precisely, a Carnot group of step three enjoys this property if and only if its Lie algebra admits no quotient of Engel type.

\medskip
We stress that the rigidity property discussed above concerns sets whose horizontal normal is constant in the whole group. A stronger, local version of this property characterizes the class of \emph{hypergenerated Carnot groups}~\cite[Theorem~4.1]{LNPV}. More precisely, in these groups, if a set of locally finite horizontal perimeter has constant horizontal normal in a ball centered at a point of its measure-theoretic boundary, then the latter coincides in that ball with a vertical hyperplane. The two rigidity properties are already different in the first Heisenberg group, where the global one holds, while the local one fails.

\medskip
In the Engel group, Bellettini and Le Donne~\cite[Theorem~1.4]{BLD13} proved that every nontrivial set with constant horizontal normal coincides, up to a Haar-null set, with a Euclidean Lipschitz domain. Such a set, however, need not be a vertical halfspace, as the example mentioned above shows. Indeed, the set $E$ constructed by Franchi, Serapioni and Serra Cassano~\cite[Example~1]{FSSC03} has constant horizontal normal and is invariant under group dilations (see also~\cite[Section~7]{AKLD}). Moreover,
\begin{equation*}
 e\in\partial_{\hhh}^*E,\qquad E_{e,r}=E\ne H_{\nu_E(e)}
 \qquad\text{for every }r>0.
\end{equation*}
Thus, the tangent at $e$ is unique, although it is not a vertical halfspace. In the free Carnot group of rank two and step three, Bellettini and Le Donne~\cite[Proposition~3.7 and Theorem~6.3]{BLD} constructed a set with constant horizontal normal for which even uniqueness fails: The identity belongs to its reduced boundary, and the blow-ups at this point converge to distinct limits along two sequences of scales.

\medskip
Since every tangent $F$ of $E$ at a point of its reduced boundary has constant horizontal normal, it is natural to ask what information can be obtained by studying the blow-ups of $F$ itself. In this direction, Bellettini and Le Donne~\cite[Proposition~7.3]{BLD} proved that, in Carnot groups of step at most four, every set $F$ with constant horizontal normal admits only vertical halfspaces as tangents at $\mu_F$-almost every point. This property, however, does not imply that $F$ itself is a vertical halfspace, as shown by the example in the Engel group discussed above.

\medskip
To prove~\Cref{eq_flat}, we therefore work directly with the blow-ups of $E$. Suppose that, at some point $p$ of its reduced boundary, $E$ admits a tangent $F$ different from $H_{\nu_E(p)}$. We shall exploit the constancy of the horizontal normal of $F$ to show that a certain configuration of the two phases $E$ and $E^c$ must then occur near $p$ at arbitrarily small scales. A summability estimate in terms of the perimeter of $E$ will allow us to show that this can happen only on a $\mu_E$-negligible set of points.

\subsection*{The blow-up theorem in free Carnot groups}

To study the relative position of the two phases, we will use graded automorphisms that fix the horizontal inner normal and dilate the directions orthogonal to it in the first layer. Since such automorphisms need not exist in an arbitrary Carnot group, we first reduce the proof of~\Cref{eq_flat} to the case of free Carnot groups. For integers $m,s\ge2$, we denote by $\F_{m,s}$ the \emph{free Carnot group} of rank $m$ and step $s$. Its Lie algebra is obtained from the free Lie algebra on $m$ generators by setting all brackets of length greater than $s$ equal to zero. We endow the first layer with the scalar product for which the generators are orthonormal.

\medskip
Denote by $s$ the step of $\G$. The case $s=1$ is covered by De Giorgi's theorem, while the case $s=2$ was settled by Franchi, Serapioni and Serra Cassano~\cite[Theorem~3.1]{FSSC03}. We may therefore assume that $s\ge3$. Let $m$ be the rank of $\G$. There exists a surjective homogeneous group homomorphism
\begin{equation*}
 \Phi\colon\F_{m,s}\to\G
\end{equation*}
whose differential at the identity induces an isometry between the first layers. As we shall see in \Cref{sec_reduction}, the \emph{lift} $\widetilde E=\Phi^{-1}(E)$ has locally finite horizontal perimeter in $\F_{m,s}$, and taking blow-ups commutes with lifting. More precisely,
\begin{equation*}
 \widetilde E_{\widetilde p,r}=\Phi^{-1}(E_{p,r})
 \qquad\text{for every }\widetilde p\in\Phi^{-1}(p)
 \text{ and every }r>0.
\end{equation*}
This allows us to deduce~\Cref{eq_flat} for $E$ from the analogous convergence for $\widetilde E$. It therefore suffices to establish the following result.

\begin{theorem}\label{main}
Let $m\ge2$ and $s\ge3$ be integers, and let $E\subseteq\F_{m,s}$ be a set of locally finite horizontal perimeter. Then, for $\mu_E$-almost every $p\in\F_{m,s}$,
\begin{equation*}
 \ind_{E_{p,r}}\longrightarrow
 \ind_{H_{\nu_E(p)}}
 \qquad\text{in }L^1_{\loc}(\F_{m,s})
 \quad\text{as }r\downarrow0.
\end{equation*}
\end{theorem}

We stress that, for every $m\ge2$ and $s\ge3$, the free Carnot group $\F_{m,s}$ admits nontrivial sets with constant horizontal normal which are not vertical halfspaces. Indeed, this follows from the example in the Engel group and~\cite[Proposition~2.7]{LDM}, since the Engel group is a homogeneous quotient of $\F_{m,s}$. As anticipated above, we will exploit the fact that every invertible linear map of the first layer of $\F_{m,s}$ extends uniquely to a graded automorphism of the whole group.

\subsection*{Idea of the proof}

Let $\G=\F_{m,s}$, with $m\ge2$ and $s\ge3$, and let $E\subseteq\G$ be a set of locally finite horizontal perimeter. We shall prove that, for $\mu_E$-almost every $p\in\partial_{\hhh}^*E$,
\begin{equation}\label{tangent_inclusion}
 H_{\nu_E(p)}\subseteq F
 \qquad\text{for every tangent $F$ of $E$ at $p$},
\end{equation}
up to a Haar-null set. Indeed, passing to the complement preserves the perimeter measure, reverses the horizontal inner normal and replaces each tangent by its complement. Applying~\Cref{tangent_inclusion} to $E^c$ therefore gives the opposite inclusion. The convergence in~\Cref{eq_flat} then follows from the relative compactness of the blow-ups in $L^1_{\loc}(\G)$ (see \Cref{prop_tangents}).

\medskip
In order to prove~\Cref{tangent_inclusion}, we will investigate what happens at a point $p\in\partial_{\hhh}^*E$ admitting a tangent $F$ such that
\begin{equation*}
 |H_{\nu_E(p)}\cap F^c|>0.
\end{equation*}
Fix a unit vector $Y\in V_1$, and denote by $y(g)=\langle\pi_1(g),Y\rangle$ the \emph{height} of $g$. Up to a rotation of the first layer, we may assume that $\nu_E(p)=Y$. Since $F$ has constant horizontal inner normal $Y$, we have, in the sense of distributions,
\begin{equation*}
 Y\ind_F\ge0,\qquad
 X\ind_F=0\quad\text{for every }X\in V_1\text{ orthogonal to }Y.
\end{equation*}
In particular, $\ind_F$ admits a representative which is nondecreasing along almost every integral curve of $Y$. This monotonicity alone, however, provides no comparison between points at different heights lying on distinct integral curves of $Y$. Now, $F$ has positive measure in every neighborhood of $e$, while the assumption $|H_Y\cap F^c|>0$ ensures that $F^c$ has a support point at strictly positive height. Since every group dilation of $F$ is again a tangent of $E$ at $p$ (see \Cref{sec_tangents}), we may assume that the height of this point is as large as needed. We refer to the horizontal directions orthogonal to $Y$ as \emph{tangential directions}, since they are tangent to the vertical hyperplane $\{y=0\}$. By the freeness of $\G$, for every $t>0$ there exists a unique graded automorphism $\Delta_t$ of $\G$ such that
\begin{equation*}
 \Delta_t(Y)=Y,\qquad
 \Delta_t(X)=tX
 \quad\text{for every }X\in V_1\text{ orthogonal to }Y.
\end{equation*}
We call $\Delta_t$ a \emph{tangential dilation}. As we shall see in \Cref{sec_anisotropic_balls}, these dilations preserve the height of every point and satisfy
\begin{equation*}
 \Delta_t(g)\longrightarrow\exp(y(g)Y)
 \qquad\text{as }t\downarrow0
\end{equation*}
for every $g\in\G$. Thus, by applying a tangential dilation of sufficiently small factor to $F$, we can bring the support point of $F^c$ arbitrarily close to the $Y$-axis without changing its height. The crucial observation is that, since
\begin{equation*}
 (Y+X)\ind_F=Y\ind_F\ge0
 \qquad\text{for every }X\in V_1\text{ orthogonal to }Y,
\end{equation*}
we can compare the values of $\ind_F$ along suitable horizontal paths of increasing height. Exploiting these comparisons, we shall show that, after a suitable translation and tangential dilation of $F$, we can find two bounded open regions, one lying strictly below the other, such that the lower region is occupied by the transformed set and the upper one by its complement, up to Haar-null sets. The two regions can be chosen independently of $F$ (see \Cref{detect}). The effect of the tangential dilation and the role of the horizontal paths are illustrated in \Cref{fig_phases}.

\medskip
We now wish to recognize this configuration in the blow-ups of $E$ converging to $F$. To this end, we consider a suitable \emph{weighted average} over each of the two regions. We denote by $W_-$ and $V_+$ the lower and upper regions, respectively, which we can choose so that
\begin{equation*}
 W_-\subseteq\{y<0\},\qquad V_+\subseteq\{y>0\}.
\end{equation*}
We fix two probability densities $\rho_-\in C_c^\infty(W_-)$ and $\rho_+\in C_c^\infty(V_+)$, and define the \emph{density gap} of $f\in L^\infty(\G)$ by
\begin{equation*}
 \mathcal G(f)=
 \int_{W_-}f\rho_-\dd g
 -\int_{V_+}f\rho_+\dd g.
\end{equation*}
Apart from the precise choice of the two regions and of the probability densities, the main purpose of this quantity is to detect the relative position of the two phases. As we shall see in \Cref{sec_changes_of_scale}, in order to place the two regions on opposite sides of the hyperplane of height zero, we may left-translate $F$ by $\exp(-2Y)$. Moreover, for every sufficiently large $A\ge1$, the function
\begin{equation*}
 f=\ind_{\Delta_{1/A}(\exp(-2Y)\ast F)}
\end{equation*}
is equal to one almost everywhere in $W_-$ and to zero almost everywhere in $V_+$. Since the opposite holds for $\ind_{H_Y}$, we have
\begin{equation*}
 \mathcal G(f)=1,\qquad
 \mathcal G(\ind_{H_Y})=-1.
\end{equation*}
Fix such an $A$, and let $b_j\downarrow0$ be a sequence of scales such that
\begin{equation*}
 \ind_{E_{p,b_j}}\longrightarrow\ind_F
 \qquad\text{in }L^1_{\loc}(\G).
\end{equation*}
Setting
\begin{equation*}
 f_j=\ind_{\Delta_{1/A}(\exp(-2Y)\ast E_{p,b_j})},
\end{equation*}
since both the translation and the tangential dilation are independent of $j$, we have
\begin{equation*}
 f_j\longrightarrow f
 \qquad\text{in }L^1_{\loc}(\G).
\end{equation*}
In particular, the weighted averages of $f_j$ over $W_-$ and $V_+$ converge to one and zero, respectively.
The effect of the left translation on the blow-ups of $E$ is simply to change their center. Indeed,
\begin{equation*}
 \exp(-2Y)\ast E_{p,b_j}=E_{q_j,b_j},
 \qquad\text{where }q_j=p\ast\exp(2b_jY).
\end{equation*}
Thus, the center of the blow-up moves from $p$ to $q_j$, at distance $2b_j$ from $p$. Since $\Delta_{1/A}^{-1}=\Delta_A$,
\begin{equation*}
 \begin{split}
 f_j(g)=\ind_{E_{q_j,b_j}}(\Delta_A(g))=\pE\big(q_j\ast\delta_{b_j}(\Delta_A(g))\big).
 \end{split}
\end{equation*}
Consequently, fixing a ball $B_R=B(e,R)$ containing both $W_-$ and $V_+$, we see that the computation of $\mathcal G(f_j)$ only involves the portion of $E$ contained in
\begin{equation*}
 q_j\ast\delta_{b_j}\big(\Delta_A(B_R)\big).
\end{equation*}
Since $\delta_{b_j}\circ\Delta_A$ multiplies the tangential directions by $Ab_j$ and the normal direction $Y$ by $b_j$, we call this set an \emph{anisotropic ball} of center $q_j$, direction $Y$, \emph{tangential scale} $Ab_j$ and \emph{normal scale} $b_j$. The ratio $A$ between the two scales may depend on the tangent $F$, but is independent of $j$.

\medskip
The convergence of $f_j$ to $f$ provides us with further information. Indeed, since left translations and tangential dilations preserve the constant horizontal inner normal $Y$, we have
\begin{equation*}
 (Y+X)f\ge0
 \qquad\text{for every }X\in V_1\text{ orthogonal to }Y.
\end{equation*}
These inequalities, which play a crucial role in the comparison of the density gaps at different scales, may fail for the functions $f_j$. To quantify the extent to which they fail, for every $N\ge1$ we introduce in \Cref{sec_path_comparison} the \emph{defect} $\mathcal D_N(f_j)$, measuring how negative the pairings
\begin{equation*}
 \langle(Y+X)f_j,\varphi\rangle
\end{equation*}
can be as $X$ varies among the tangential vectors of norm at most $N$, and $\varphi$ varies in a suitable class of test functions supported in $B_N$. Since both the density gap and the defect are continuous with respect to convergence in $L^1_{\loc}(\G)$, and $\mathcal D_N(f)=0$, we conclude that, for every fixed $N\ge1$,
\begin{equation*}
 \mathcal G(f_j)\longrightarrow1,\qquad
 \mathcal D_N(f_j)\longrightarrow0.
\end{equation*}
We have thus associated with a point $p$ at which~\Cref{tangent_inclusion} fails a sequence of anisotropic balls of scales $Ab_j,b_j$, whose centers lie at distance $2b_j$ from $p$, and for which the density gap converges to one and the defect converges to zero. We will exploit the occurrence of this configuration at arbitrarily small scales to prove that the set of points at which~\Cref{tangent_inclusion} fails is $\mu_E$-negligible. 
Since $\mu_E$ is absolutely continuous with respect to $\mathcal S^{Q-1}$ (see \Cref{prop_tangents}), it suffices to cover this set by balls of arbitrarily small radii for which the sum of the $(Q-1)$-st powers of the radii is arbitrarily small. To this end, observe that
\begin{equation*}
 p\in\overline B(q_j,2b_j)
 \qquad\text{for every }j,
\end{equation*}
so that $p$ belongs to arbitrarily small Carnot--Carath\'eodory balls having the same centers as the anisotropic balls. Since the sequence of scales $b_j$ may vary from point to point, we will need to construct a covering by Carnot--Carath\'eodory balls of different radii. We will choose these balls so that, for every $\delta>0$, those of radius less than $\delta$ still cover the set. If the sum of the $(Q-1)$-st powers of their radii is finite, then, by discarding the larger balls, we obtain coverings for which this sum is arbitrarily small. This observation motivates the summability estimate that we now describe.

\medskip
As we shall see in \Cref{sec_end}, whenever~\Cref{tangent_inclusion} fails at a point $p$, we can find a tangent violating~\Cref{tangent_inclusion} along a sequence of dyadic scales. The preliminary dilation of the tangent can then be taken to be a power of two, so that the new scales are still dyadic. We may therefore restrict our attention to scales of the form $b=2^{-k}$, with $k\ge1$. Moreover, by a localization argument, we may assume that $\mu_E(\G)<\infty$. Take $R$ and $N$ sufficiently large, and fix $A\ge1$. At each dyadic scale $b=2^{-k}$, consider a finite family of pairwise disjoint anisotropic balls of tangential scale $Ab$ and normal scale $b$, with centers $q\in\mathcal P_k\subseteq\G$ and unit directions $\nu(q)\in V_1$. We stress that the centers need not belong to the reduced boundary of $E$ and that the directions may vary with the center. For every $q\in\mathcal P_k$, we denote by $f_q$ the characteristic function of the set obtained from $E_{q,b}$ by first applying a rotation sending $\nu(q)$ to $Y$, and then applying the tangential dilation $\Delta_{1/A}$. The rotation is fixed once and for all for each direction. In this way, we extend the construction of the functions $f_j$ to arbitrary centers and directions. We require that, for every $q\in\mathcal P_k$, the density gap $\mathcal G(f_q)$ be sufficiently close to one and the defect $\mathcal D_N(f_q)$ be sufficiently small. We will make this requirement precise in \Cref{sec_end}. As we shall see in \Cref{sec_dyadic_summability}, the assumptions on the density gap and the defect imply that the perimeter of $E$ in each of these anisotropic balls is bounded from below by $c_A b^{Q-1}$, independently of its center and direction. Hence, by disjointness,
\begin{equation*}
 2^{-k(Q-1)}\Card(\mathcal P_k)
 \le C_A\mu_E(\G).
\end{equation*}
The difficulty in summing over the scales is that the same portion of the perimeter may be counted infinitely many times. From \Cref{sum}, we shall deduce the following \emph{summability estimate}:
\begin{equation*}
 \sum_{k\ge1}2^{-k(Q-1)}\Card(\mathcal P_k)
 \le C_A\mu_E(\G).
\end{equation*}
To understand the relevance of this estimate, denote by $\mathcal N_A$ the set of points $p\in\G$ for which, at infinitely many dyadic scales $b=2^{-k}$, there exists an anisotropic ball of scales $Ab,b$ satisfying the above conditions on the density gap and the defect, whose center $q$ satisfies
\begin{equation*}
 d(p,q)\le2b.
\end{equation*}
Both the center and the direction may depend on the scale. By a maximality argument, we can choose the families $\mathcal P_k$ in the summability estimate so that, for every $k_0\ge1$,
\begin{equation*}
 \mathcal N_A\subseteq
 \bigcup_{k\ge k_0}\bigcup_{q\in\mathcal P_k}
 B(q,C_A2^{-k}).
\end{equation*}
As $k_0\to\infty$, the radii of the balls in this covering tend uniformly to zero. By the summability estimate, so does the sum of their $(Q-1)$-st powers. Hence $\mathcal S^{Q-1}(\mathcal N_A)=0$.

\medskip
The preceding argument yields a negligible set $\mathcal N_A$ for each fixed ratio $A$. Recall that $A$ must be sufficiently large for the density gap of the characteristic function of $\Delta_{1/A}(\exp(-2Y)\ast F)$ to equal one. Although this choice may depend on the tangent $F$, every sufficiently large $A$ is admissible (see~\Cref{detect}). We may therefore restrict ourselves to positive integers. By countable subadditivity and the absolute continuity of $\mu_E$ with respect to $\mathcal S^{Q-1}$, we have
\begin{equation*}
 \mu_E\left(\bigcup_{A=1}^{\infty}\mathcal N_A\right)=0.
\end{equation*}
Fix a point $p$ of the reduced boundary outside this union. Thus, $p\notin\mathcal N_A$ for every positive integer $A$. Suppose by contradiction that~\Cref{tangent_inclusion} fails at $p$. Choose a tangent $F$ violating~\Cref{tangent_inclusion} along a sequence of dyadic scales $b_j\downarrow0$, and fix a sufficiently large integer $A$. We have described the construction of the anisotropic balls under the assumption that $\nu_E(p)=Y$. In general, these balls have scales $Ab_j,b_j$, direction $\nu_E(p)$ and centers
\begin{equation*}
 q_j=p\ast\exp(2b_j\nu_E(p)).
\end{equation*}
The density gap converges to one and the defect to zero. Since $d(p,q_j)=2b_j$, the conditions defining $\mathcal N_A$ are therefore satisfied at infinitely many dyadic scales. Hence $p\in\mathcal N_A$, contradicting the choice of $p$. This proves~\Cref{tangent_inclusion}, and hence the blow-up theorem.

\medskip
The paper is organized as follows. In \Cref{sec_prelim}, we recall some basic properties of sets of locally finite horizontal perimeter and of their tangents. In \Cref{sec_reduction}, we reduce the proof of \Cref{universal} to the blow-up theorem in free Carnot groups. In \Cref{sec_free}, we study the relative position of the two phases of a tangent, and compare the density gaps associated with anisotropic balls having the same center and different scales. Since this comparison involves increasing the tangential scale, initially disjoint anisotropic balls may overlap. In \Cref{sec_packing}, we establish a packing estimate which allows us to control this overlap. Finally, in \Cref{sec_sum}, we combine these two results to establish the summability estimate over dyadic scales, and to complete the proof of the blow-up theorem.

\section{Preliminaries}\label{sec_prelim}

\Cref{universal} describes the blow-ups of a set of locally finite horizontal perimeter at \emph{almost every} point with respect to the perimeter measure. We begin by recalling what can be said about the blow-ups at \emph{every} point of the reduced boundary, without any restriction on the step of the group.

\subsection{Horizontal perimeter in Carnot groups}\label{sec_carnot}

For the basic properties of Carnot groups, we refer to~\cite{BLU}. A \emph{Carnot group} $(\G,\ast)$ is a connected, simply connected nilpotent Lie group whose Lie algebra $\g$ is endowed with a \emph{stratification}
\begin{equation*}
 \g=V_1\oplus\cdots\oplus V_s,\qquad
 [V_1,V_j]=V_{j+1}\quad\text{for every }j=1,\ldots,s,
\end{equation*}
where $V_s\ne\{0\}$ and $V_{s+1}=\{0\}$. The integers $m=\dim V_1$ and $s$ are the \emph{rank} and the \emph{step} of $\G$, respectively.
We denote by $e$ the identity of $\G$, and by $L_g(h)=g\ast h$ the left translation by $g\in\G$. We identify $\g$ with the space of left-invariant vector fields on $\G$. In particular, the integral curve of $Z\in\g$ starting from $g\in\G$ is $t\mapsto g\ast\exp(tZ)$. The exponential map $\exp\colon\g\to\G$ is a diffeomorphism and provides a global system of coordinates on $\G$, called \emph{exponential coordinates}. For every $g\in\G$, we denote by $\pi_1(g)$ the $V_1$-component of $\exp^{-1}(g)$.
For every $r>0$, the \emph{dilation} $\delta_r$ is the automorphism of $\G$ determined by
\begin{equation*}
 \delta_r(\exp Z)=\exp(r^jZ)
 \qquad\text{for every }j=1,\ldots,s\text{ and every }Z\in V_j.
\end{equation*}
Every automorphism $A$ of $\G$ satisfies
\begin{equation*}
 A(\exp Z)=\exp\big((\mathrm d A)_e Z\big)
 \qquad\text{for every }Z\in\g.
\end{equation*}
Thus, in exponential coordinates, we identify $A$ with its differential at $e$, and use the same symbol for both. An automorphism is \emph{graded} if it preserves each layer of $\g$, or equivalently if it commutes with every dilation.
We fix a scalar product $\langle\cdot,\cdot\rangle$ on $V_1$, and denote by $|\cdot|$ and $\|\cdot\|$ the induced norm and the corresponding operator norm, respectively. For a graded automorphism $A$, we denote by $\|A\|$ the operator norm of its restriction to $V_1$, and by $\det A$ its determinant on the whole Lie algebra $\g$. We transport the scalar product by left translation to the fibers $\hhh_p=(\mathrm dL_p)_e(V_1)$ of the \emph{horizontal distribution} $\hhh$.
An absolutely continuous curve is \emph{horizontal} if it is tangent to $\hhh$ almost everywhere. The \emph{Carnot--Carath\'eodory distance} $d(p,q)$ between two points $p,q\in\G$ is the infimum of the lengths of horizontal curves joining them. The distance $d$ is left invariant and homogeneous with respect to the dilations, namely
\begin{equation*}
 d\big(g\ast\delta_r(p),g\ast\delta_r(q)\big)=r\,d(p,q)
\end{equation*}
for every $g,p,q\in\G$ and every $r>0$. We denote by $B(p,r)$ and $\overline B(p,r)$ the open and closed balls of center $p$ and radius $r$, respectively, and set $B_r=B(e,r)$ and $\overline B_r=\overline B(e,r)$. Lipschitz constants are always understood with respect to $d$.
We denote by $\mathrm dg$ a Haar measure on $\G$. It is invariant under both left and right translations and agrees, up to a constant factor, with Lebesgue measure in exponential coordinates. We write $|E|$ for the Haar measure of a measurable set $E\subseteq\G$.
The \emph{homogeneous dimension} of $\G$ is defined by $Q=\sum_{j=1}^s j\dim V_j$. We denote by $\mathcal S^{Q-1}$ the $(Q-1)$-dimensional spherical Hausdorff measure associated with $d$.
It is well known that
\begin{equation*}
 |\delta_r(E)|=r^Q|E|,\qquad |B(p,r)|=r^Q|B_1|
\end{equation*}
for every measurable set $E\subseteq\G$, every $p\in\G$ and every $r>0$.
Since the flow of every left-invariant vector field $Z\in\g$ consists of right translations, $Z$ is divergence-free with respect to Haar measure. Thus, for every $f\in L^1_{\loc}(\G)$, the distributional derivative of $f$ along $Z$ reads as
\begin{equation*}
 \langle Zf,\varphi\rangle=-\int_{\G}fZ\varphi\dd g
 \qquad\text{for every }\varphi\in C_c^\infty(\G).
\end{equation*}
Fix an orthonormal basis $X_1,\ldots,X_m$ of $V_1$. We denote by $D_{\hhh}f$ the \emph{distributional horizontal gradient} of $f$, whose components with respect to this basis are $X_1f,\ldots,X_mf$.
We say that a measurable set $E\subseteq\G$ has \emph{locally finite horizontal perimeter} if $D_{\hhh}\pE$ is a vector-valued Radon measure. In this case, we consider its polar decomposition
\begin{equation*}
 D_{\hhh}\pE=\nu_E\mu_E,\qquad \mu_E=|D_{\hhh}\pE|.
\end{equation*}
We call $\mu_E$ the \emph{perimeter measure} of $E$, and $\nu_E$ its \emph{horizontal inner normal}. In particular, $|\nu_E|=1$ at $\mu_E$-almost every point. Given a unit vector $\nu\in V_1$, we say that $E$ has \emph{constant horizontal inner normal} $\nu$ if
\begin{equation*}
 D_{\hhh}\pE=\nu\mu_E.
\end{equation*}
If $\mu_E(\G)<\infty$, we say that $E$ has \emph{finite horizontal perimeter}.
Let $U\subseteq\G$ be open. A continuous function $f\colon U\to\R$ is of \emph{class $C^1_{\hhh}$} if its distributional horizontal gradient is represented by a continuous vector field, which we denote by $\nabla_{\hhh}f$ and call the \emph{horizontal gradient} of $f$.
Following~\cite[Definition~1.6]{FSSCH}, we say that a set $S\subseteq\G$ is an \emph{intrinsic regular hypersurface}, or a \emph{$C^1_{\hhh}$ hypersurface}, if for every $p\in S$ there exist an open neighborhood $U$ of $p$ and a function $f\in C^1_{\hhh}(U)$ such that
\begin{equation*}
 S\cap U=\{g\in U:f(g)=0\},\qquad
 \nabla_{\hhh}f(g)\ne0\quad\text{for every }g\in U.
\end{equation*}

\subsection{Blow-ups at points of the reduced boundary}\label{sec_tangents}

Let $E\subseteq\G$ be a set of locally finite horizontal perimeter. The polar decomposition of $D_{\hhh}\pE$ determines the horizontal inner normal $\nu_E$ only up to a $\mu_E$-negligible set. In order to give a pointwise meaning to the normal appearing in~\Cref{eq_flat}, we consider its averages with respect to the perimeter measure.
The \emph{reduced boundary} $\partial_{\hhh}^*E$ consists of the points $p\in\spt\mu_E$ for which the limit
\begin{equation*}
 \nu_E(p)=\lim_{r\downarrow0}\frac{1}{\mu_E(B(p,r))}
 \int_{B(p,r)}\nu_E\dd\mu_E
\end{equation*}
exists and has unit norm. Given a unit vector $\nu\in V_1$, recall that the \emph{centered vertical halfspace} with inner normal $\nu$ is given by
\begin{equation*}
 H_\nu=\{g\in\G:\langle\pi_1(g),\nu\rangle>0\}.
\end{equation*}
Its left translates are called \emph{vertical halfspaces}. We denote by
\begin{equation*}
 \Pi_\nu=\partial H_\nu=\{g\in\G:\langle\pi_1(g),\nu\rangle=0\}
\end{equation*}
the \emph{vertical hyperplane} with normal $\nu$ passing through $e$. Fix $p\in\G$. For every $r>0$, we call
\begin{equation*}
 E_{p,r}=\delta_{1/r}(p^{-1}\ast E)
\end{equation*}
the \emph{blow-up} of $E$ at the point $p$ and scale $r$. To study the convergence in~\Cref{eq_flat}, we first consider the subsequential limits of the blow-ups of $E$ at $p$. More precisely, we say that a measurable set $F\subseteq\G$ is a \emph{tangent} of $E$ at $p$ if
\begin{equation*}
 \ind_{E_{p,r_j}}\longrightarrow\ind_F
 \qquad\text{in }L^1_{\loc}(\G)\quad\text{for some sequence }r_j\downarrow0.
\end{equation*}
We denote by $\operatorname{Tan}(E,p)$ the family of all tangents of $E$ at $p$.
The following result collects some well-known properties of the perimeter measure and of the tangents at reduced boundary points. In particular, at every such point $p$, tangents exist and have constant horizontal normal $\nu_E(p)$. For the underlying density and compactness results, we refer to~\cite{Amb} and~\cite{GN}, respectively.

\begin{proposition}\label{prop_tangents}
Let $E\subseteq\G$ be a set of locally finite horizontal perimeter. Then $\mu_E$ is concentrated on $\partial_{\hhh}^*E$, where it is comparable to $\mathcal S^{Q-1}$. Moreover, for every $p\in\partial_{\hhh}^*E$, the family
\begin{equation*}
 \big\{\ind_{E_{p,r}}:0<r<1\big\}
\end{equation*}
is relatively compact in $L^1_{\loc}(\G)$, every $F\in\operatorname{Tan}(E,p)$ has locally finite horizontal perimeter, and
\begin{equation}\label{eq_tangent}
 D_{\hhh}\ind_F=\nu_E(p)\mu_F,\qquad e\in\spt\mu_F.
\end{equation}
\end{proposition}

\begin{proof}
The assertions concerning $\mu_E$ follow directly from~\cite[(4.18)]{AKLD}.
Fix $p\in\partial_{\hhh}^*E$. By the homogeneity of the horizontal perimeter,~\cite[Proposition~5.3(i)]{AKLD} and the local finiteness of $\mu_E$, for every $R>0$ we have
\begin{equation*}
 \sup_{0<r<1}\mu_{E_{p,r}}(B_R)
 =\sup_{0<r<1}\frac{\mu_E(B(p,Rr))}{r^{Q-1}}<\infty.
\end{equation*}
Hence the relative compactness follows from~\cite[(4.14)]{AKLD}, while every tangent has locally finite horizontal perimeter by lower semicontinuity. Finally,~\Cref{eq_tangent} follows from~\cite[Proposition~5.3(ii)]{AKLD}.
\end{proof}
Observe that, for every $p\in\G$, the family $\operatorname{Tan}(E,p)$ is invariant under group dilations. Indeed, if $F\in\operatorname{Tan}(E,p)$ is obtained along a sequence $r_j\downarrow0$, then, for every $r>0$,
\begin{equation*}
 \ind_{E_{p,r_j/r}}=\ind_{\delta_r(E_{p,r_j})}\longrightarrow\ind_{\delta_r(F)}
 \qquad\text{in }L^1_{\loc}(\G),
\end{equation*}
whence $\delta_r(F)\in\operatorname{Tan}(E,p)$. In particular, if $p\in\partial_{\hhh}^*E$, then $F$ and $\delta_r(F)$, although possibly different, have the same constant horizontal inner normal $\nu_E(p)$ by~\Cref{eq_tangent}. Moreover, for every $p\in\partial_{\hhh}^*E$ and every $F\in\operatorname{Tan}(E,p)$, both $F$ and its complement have positive measure in every neighborhood of $e$. Indeed, otherwise $D_{\hhh}\ind_F$ would vanish on such a neighborhood, contradicting~\Cref{eq_tangent}.
By the relative compactness established in \Cref{prop_tangents}, at every $p\in\partial_{\hhh}^*E$ the convergence in~\Cref{eq_flat} is equivalent to
\begin{equation*}
 \operatorname{Tan}(E,p)=\{H_{\nu_E(p)}\}.
\end{equation*}
The horizontal inner normal $\nu_E(p)$ is well defined at \emph{every} point $p$ of the reduced boundary and, by~\Cref{eq_tangent}, is shared by all tangents of $E$ at $p$. As the examples recalled in the introduction show, however, these tangents need not be unique, and even a unique tangent need not be a vertical halfspace. We shall prove that, at $\mu_E$-\emph{almost every} point $p$ of the reduced boundary, the tangent is unique and coincides with $H_{\nu_E(p)}$.
We point out that the local character of the problem allows us to restrict ourselves to bounded sets of finite horizontal perimeter. Indeed, by~\cite[Lemma~2.21]{FSSC03}, for every $p\in\G$ and almost every $r>0$, the set $E\cap B(p,r)$ has finite horizontal perimeter. Since the perimeter measures, reduced boundaries, horizontal inner normals and tangents of $E$ and $E\cap B(p,r)$ agree in $B(p,r)$, the conclusion follows by exhausting $\G$ by a sequence of such balls.

\section{Reduction to free Carnot groups}\label{sec_reduction}

In this section, we show that the blow-up theorem in free Carnot groups (\Cref{main}) implies both conclusions of \Cref{universal} in arbitrary Carnot groups. Since the rectifiability of the reduced boundary follows from~\Cref{eq_flat} by~\cite[Theorem~7.2]{BLD}, the main point is to understand how the convergence in~\Cref{eq_flat} passes to the quotient.
To this end, when $\G$ has step at least three, we lift a set $E\subseteq\G$ of locally finite horizontal perimeter to the free Carnot group of the same rank and step. We will see that, in suitable exponential coordinates, the lift $\widetilde E$ and its perimeter measure take the form
\begin{equation*}
 \widetilde E=E\times\R^k,\qquad
 \mu_{\widetilde E}=\mu_E\otimes\mathcal L^k,
\end{equation*}
where $k$ is the difference between the topological dimensions of the two groups and $\mathcal L^k$ denotes Lebesgue measure on $\R^k$. 
Let $m,s\ge2$. Following~\cite[Definition~14.1.1]{BLU}, we say that a nilpotent Lie algebra $\mathfrak f_{m,s}$ of step $s$, generated by $\widetilde X_1,\ldots,\widetilde X_m$, is \emph{free} on these generators if it satisfies the following \emph{universal property}. For every nilpotent Lie algebra $\mathfrak n$ of step $s$ and every choice of $Z_1,\ldots,Z_m\in\mathfrak n$, there exists a unique Lie algebra homomorphism
\begin{equation*}
 T\colon\mathfrak f_{m,s}\to\mathfrak n,\qquad
 T(\widetilde X_i)=Z_i\quad\text{for every }i=1,\ldots,m.
\end{equation*}
The \emph{free Carnot group} $\F_{m,s}$ of rank $m$ and step $s$ is the connected, simply connected Lie group whose Lie algebra is the free nilpotent Lie algebra $\mathfrak f_{m,s}$ (see~\cite[Definition~14.1.3]{BLU}). Its stratification is given by
\begin{equation*}
 \mathfrak f_{m,s}=\widetilde V_1\oplus\cdots\oplus\widetilde V_s,\qquad
 \widetilde V_1=\operatorname{span}\{\widetilde X_1,\ldots,\widetilde X_m\},
\end{equation*}
where $\widetilde V_j$ is spanned by the iterated brackets of length $j$ of the generators for every $j=2,\ldots,s$. We endow $\widetilde V_1$ with the scalar product making the generators orthonormal.
Let $\G$ be a Carnot group of step $s$. Taking $\mathfrak n=\g$ and $Z_1,\ldots,Z_m\in V_1$ in the universal property, we obtain a \emph{graded homomorphism}, since $T$ maps each bracket of the generators to the corresponding bracket of their images, and hence
\begin{equation*}
 T(\widetilde V_j)\subseteq V_j\qquad\text{for every }j=1,\ldots,s.
\end{equation*}
It follows that the group homomorphism $\Phi=\exp\circ T\circ\exp^{-1}$ is \emph{homogeneous}, namely
\begin{equation*}
 \Phi\circ\delta_r=\delta_r\circ\Phi\qquad\text{for every }r>0.
\end{equation*}
In \Cref{sec_free}, we will use the universal property to change the orthonormal frame, and to dilate the horizontal directions by different factors. Indeed, every invertible linear map of $\widetilde V_1$ onto itself extends uniquely to a graded automorphism of $\F_{m,s}$ (see~\cite[Lemma~14.1.4]{BLU}). Moreover, for graded automorphisms $A_h$ and $A$ of $\F_{m,s}$, we have
\begin{equation*}
 \big\|A_h|_{\widetilde V_1}-A|_{\widetilde V_1}\big\|\longrightarrow0
 \qquad\Longrightarrow\qquad
 A_h\longrightarrow A\quad\text{locally uniformly on }\F_{m,s}.
\end{equation*}
Assume now that $\G$ has rank $m$. Following~\cite[Section~17.1]{BLU}, we choose as images of the free generators the vectors of the orthonormal basis $X_1,\ldots,X_m$ of $V_1$ fixed in \Cref{sec_carnot}. This gives a homogeneous homomorphism
\begin{equation*}
 \Phi\colon\F_{m,s}\to\G,\qquad
 \mathrm d\Phi_e(\widetilde X_i)=X_i\quad\text{for every }i=1,\ldots,m.
\end{equation*}
Since the brackets of length $j$ of $X_1,\ldots,X_m$ span $V_j$, we have
\begin{equation*}
 \mathrm d\Phi_e(\widetilde V_j)=V_j\qquad\text{for every }j=1,\ldots,s.
\end{equation*}
Thus $\Phi$ is surjective and identifies $\G$ with the quotient $\F_{m,s}/\ker\Phi$. Moreover, $\mathrm d\Phi_e$ maps an orthonormal basis of $\widetilde V_1$ onto an orthonormal basis of $V_1$. We shall identify the first layers of the two groups through this isometry.
In exponential coordinates, $\Phi$ is the linear map $\mathrm d\Phi_e$. Set
\begin{equation*}
 k=\dim\ker\mathrm d\Phi_e=\dim\F_{m,s}-\dim\G.
\end{equation*}
For every $j=1,\ldots,s$, we lift a basis of $V_j$ to $\widetilde V_j$ and complete it to a basis of $\widetilde V_j$ by adding vectors in $\ker\mathrm d\Phi_e\cap\widetilde V_j$ (see~\cite[Proposition~17.1.1]{BLU}). In the corresponding exponential coordinates, we can identify $\F_{m,s}$ with $\G\times\R^k$ in such a way that
\begin{equation*}
 \Phi(x,z)=x,\qquad \pi_1(x,z)=\pi_1(x)
\end{equation*}
for every $x\in\G$ and every $z\in\R^k$, where the second identity follows from the injectivity of $\mathrm d\Phi_e$ on $\widetilde V_1$.
Since we are using exponential coordinates, we may take the product of Haar measure on $\G$ and Lebesgue measure on $\R^k$ as Haar measure on $\F_{m,s}$.

\begin{proof}[Proof of \Cref{universal} assuming \Cref{main}]
For $s=1$ and $s=2$, the conclusions follow from~\cite[Theorems~III--VI]{DG} and~\cite[Theorems~3.1 and~3.4]{FSSC03}, respectively, by the localization argument of \Cref{sec_tangents}. We may therefore assume that $s\ge3$, which implies $m\ge2$. Given a set $E\subseteq\G$ of locally finite horizontal perimeter, consider its \emph{lift}
\begin{equation*}
 \widetilde E=\Phi^{-1}(E)=E\times\R^k.
\end{equation*}
To apply \Cref{main} to $\widetilde E$, we first compute its perimeter measure and horizontal inner normal. Since $\Phi$ is a group homomorphism and $\mathrm d\Phi_e(\widetilde X_i)=X_i$, for every $f\in C^\infty(\G)$, every $i=1,\ldots,m$ and every $(x,z)\in\F_{m,s}$ we have
\begin{equation*}
 \begin{split}
 \widetilde X_i(f\circ\Phi)(x,z)
=\left.\frac{\mathrm d}{\mathrm dt}\right|_{t=0}
 f\big(\Phi((x,z)\ast\exp(t\widetilde X_i))\big)=\left.\frac{\mathrm d}{\mathrm dt}\right|_{t=0}
 f\big(x\ast\exp(tX_i)\big)=X_i f(x).
 \end{split}
\end{equation*}
Hence, by Fubini's theorem, for every $\varphi\in C_c^\infty(\F_{m,s})$ we obtain
\begin{equation*}
 \big\langle\widetilde X_i(f\circ\Phi),\varphi\big\rangle
 =\left\langle X_i f,\int_{\R^k}\varphi(\cdot,z)\dd z\right\rangle.
\end{equation*}
By approximation, this identity holds for every $f\in L^1_{\loc}(\G)$. Taking $f=\pE$ and recalling that $X_i\pE$ is a signed Radon measure, we obtain
\begin{equation*}
 \begin{split}
 \big\langle\widetilde X_i\ind_{\widetilde E},\varphi\big\rangle
 =\int_{\G}\left(\int_{\R^k}\varphi(x,z)\dd z\right)\dd(X_i\pE)(x)=\int_{\G\times\R^k}\varphi\dd\big((X_i\pE)\otimes\mathcal L^k\big).
 \end{split}
\end{equation*}
Hence, by the polar decomposition of $D_{\hhh}\pE$,
\begin{equation*}
 \begin{split}
 D_{\hhh}\ind_{\widetilde E}
 =\big((X_i\pE)\otimes\mathcal L^k\big)_{i=1}^m=(\nu_E\circ\Phi)(\mu_E\otimes\mathcal L^k).
 \end{split}
\end{equation*}
In particular, $\widetilde E$ has locally finite horizontal perimeter, and moreover
\begin{equation*}
 \mu_{\widetilde E}=\mu_E\otimes\mathcal L^k,\qquad
 \nu_{\widetilde E}(x,z)=\nu_E(x)
 \quad\text{for }\mu_{\widetilde E}\text{-almost every }(x,z).
\end{equation*}
We next show that taking blow-ups commutes with lifting. Since $\Phi$ is a homogeneous homomorphism, for every $(p,z),g\in\F_{m,s}$ and every $r>0$ we have
\begin{equation*}
 \Phi\big((p,z)\ast\delta_r(g)\big)=p\ast\delta_r\big(\Phi(g)\big).
\end{equation*}
Consequently,
\begin{equation*}
 \begin{split}
 \ind_{\widetilde E_{(p,z),r}}(g)
 =\ind_{\widetilde E}\big((p,z)\ast\delta_r(g)\big)=\pE\big(p\ast\delta_r(\Phi(g))\big)
 =\ind_{E_{p,r}}\big(\Phi(g)\big),
 \end{split}
\end{equation*}
and hence
\begin{equation*}
 \widetilde E_{(p,z),r}=\Phi^{-1}(E_{p,r})=E_{p,r}\times\R^k.
\end{equation*}
In particular, the blow-ups of $\widetilde E$ at $(p,z)$ are independent of $z$. Moreover, since $\pi_1(x,z)=\pi_1(x)$, for every unit vector $\nu\in V_1$ the centered vertical halfspace in $\F_{m,s}$ with inner normal $\nu$ is $H_\nu\times\R^k$.
By \Cref{main}, for $\mu_{\widetilde E}$-almost every $(p,z)\in\F_{m,s}$ we have
\begin{equation}\label{ejrcnrijvnrji}
 \ind_{\widetilde E_{(p,z),r}}\longrightarrow
 \ind_{H_{\nu_E(p)}\times\R^k}
 \qquad\text{in }L^1_{\loc}(\F_{m,s})\quad\text{as }r\downarrow0.
\end{equation}
Since $\mu_{\widetilde E}=\mu_E\otimes\mathcal L^k$, then, for $\mu_E$-almost every $p\in\G$, \Cref{ejrcnrijvnrji} holds for $\mathcal L^k$-almost every $z\in\R^k$. Fix such a $p$, choose one such $z$ and set $\nu=\nu_E(p)$. Then, for every compact set $K\subseteq\G$ we have
\begin{equation*}
 \begin{split}
 \int_K\big|\ind_{E_{p,r}}(x)-\ind_{H_\nu}(x)\big|\dd x
 =\int_{K\times[0,1]^k}
 \big|\ind_{\widetilde E_{(p,z),r}}(x,w)-\ind_{H_\nu\times\R^k}(x,w)\big|\dd x\dd w
 \to 0\qquad\text{as }r\downarrow0.
 \end{split}
\end{equation*}
This proves~\Cref{eq_flat} at $p$.
We are left to prove the rectifiability of the reduced boundary. By the localization argument of \Cref{sec_tangents}, we may assume that $E$ is bounded and has finite horizontal perimeter. By~\Cref{eq_flat}, for $\mu_E$-almost every $p\in\G$ we have
\begin{equation*}
 \operatorname{Tan}(E,p)=\{H_{\nu_E(p)}\}.
\end{equation*}
Since $H_{\nu_E(p)}$ has constant horizontal normal and is invariant under translations by $[\G,\G]$, it is a vertical halfspace in the sense of~\cite[Definition~7.1]{BLD}. The thesis follows from~\cite[Theorem~7.2]{BLD} and \Cref{prop_tangents}.
\end{proof}

\section{The relative position of the two phases}\label{sec_free}

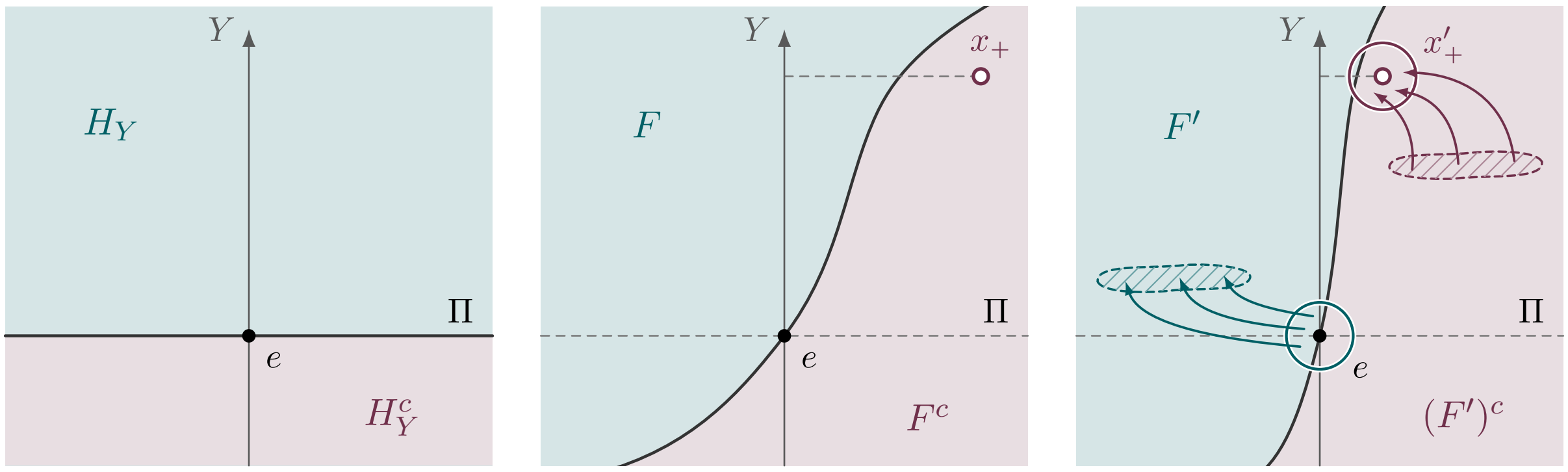
\begin{figure}[H]
\centering
\begin{tikzpicture}[
  font=\small, line cap=round,
  boundary/.style={draw=black!80, line width=0.85pt},
  guide/.style={draw=black!55, line width=0.45pt, dash pattern=on 2.5pt off 2pt},
  support ball/.style={line width=0.8pt,preaction={draw=white,line width=1.8pt}},
  comparison/.style={-{Latex[length=1.45mm,width=1.05mm]},line width=0.7pt}
]
\foreach \offset in {0,5.45,10.90}{
  \fill[DeepTeal!16] (\offset cm,0) ++(-2.48,-1.32) rectangle ++(4.96,4.67);
}
\fill[Burgundy!16] (-2.48,-1.32) rectangle (2.48,0);
\draw[boundary] (-2.48,0) -- (2.48,0);
\node[DeepTeal] at (-1.40,2.15) {\normalsize $H_Y$};
\node[Burgundy] at (1.46,-0.83) {\normalsize $H_Y^c$};
\foreach \offset/\factor in {5.45/1,10.90/0.32}{
  \begin{scope}[xshift=\offset cm]
    \begin{scope}
      \clip (-2.48,-1.32) rectangle (2.48,3.35);
      \begin{scope}[xscale=\factor]
        \path[boundary,fill=Burgundy!16]
          (-1.90,-1.40) .. controls (-0.94,-1.14) and (-0.45,-0.58) .. (0,0)
          .. controls (0.58,0.76) and (0.62,1.58) .. (0.94,2.26)
          .. controls (1.14,2.69) and (1.50,3.04) .. (2.22,3.45)
          -- (8,3.45) -- (8,-1.40) -- cycle;
      \end{scope}
    \end{scope}
    \draw[guide] (-2.48,0) -- (2.48,0);
    \draw[guide] (0,2.64) -- ({2*\factor},2.64);
  \end{scope}
}
\foreach \offset in {0,5.45,10.90}{
  \begin{scope}[xshift=\offset cm]
    \draw[black!65,line width=0.5pt,-{Latex[length=1.8mm]}]
      (0,-1.32) -- (0,3.12) node[left] {$Y$};
    \node[above left] at (2.42,0) {$\Pi$};
    \fill (0,0) circle (1.95pt);
  \end{scope}
}
\node[below right=1pt] at (0,0) {$e$};
\begin{scope}[xshift=5.45cm]
  \node[DeepTeal] at (-1.40,2.15) {\normalsize $F$};
  \node[Burgundy] at (1.46,-0.83) {\normalsize $F^c$};
  \node[below right=1pt] at (0,0) {$e$};
  \draw[Burgundy,fill=white,line width=1pt] (2,2.64) circle (2.15pt)
    node[above=1pt,xshift=3pt] {$x_+$};
\end{scope}
\begin{scope}[xshift=10.90cm]
  \node[DeepTeal] at (-1.40,2.15) {\normalsize $F'$};
  \node[Burgundy] at (1.46,-0.83) {\normalsize $(F')^c$};
  \draw[DeepTeal,support ball] (0,0) circle (0.34);
  \draw[Burgundy,support ball] (0.64,2.64) circle (0.34);
  \node[below right,inner sep=1pt] at (0.29,-0.23) {$e$};
  \draw[Burgundy,fill=white,line width=1pt] (0.64,2.64) circle (2.15pt);
  \node[Burgundy,right,inner sep=1pt] at (1.01,2.96) {$x'_+$};
  \foreach \phasecolor/\direction/\cx/\cy in {DeepTeal/1/-1.48/0.58,Burgundy/-1/1.48/1.74}{
    \begin{scope}[shift={(\cx,\cy)},scale=\direction,color=\phasecolor,
                  line width=0.65pt,dash pattern=on 2.2pt off 1.5pt]
      \draw[clip] (-0.78,-0.03)
        .. controls (-0.73,-0.14) and (-0.32,-0.15) .. (-0.04,-0.12)
        .. controls (0.26,-0.09) and (0.68,-0.13) .. (0.76,-0.01)
        .. controls (0.85,0.11) and (0.41,0.16) .. (0.10,0.14)
        .. controls (-0.21,0.10) and (-0.81,0.16) .. cycle;
      \foreach \i in {-7,...,7}{
        \draw[solid,\phasecolor!58,line width=0.4pt] ({0.16*\i-0.4},-0.4) -- ++(0.8,0.8);
      }
    \end{scope}
  }
  \draw[DeepTeal,comparison] (-0.20,-0.11) .. controls (-0.89,-0.05) and (-1.82,0.09) .. (-1.98,0.56);
  \draw[DeepTeal,comparison] (-0.16,0.07) .. controls (-0.82,0.12) and (-1.28,0.24) .. (-1.43,0.60);
  \draw[DeepTeal,comparison] (-0.07,0.20) .. controls (-0.49,0.26) and (-0.83,0.35) .. (-0.98,0.62);
  \draw[Burgundy,comparison] (0.94,1.69) .. controls (0.98,2.04) and (0.83,2.29) .. (0.54,2.48);
  \draw[Burgundy,comparison] (1.41,1.75) .. controls (1.38,2.21) and (1.15,2.43) .. (0.75,2.50);
  \draw[Burgundy,comparison] (1.98,1.78) .. controls (1.90,2.43) and (1.42,2.66) .. (0.84,2.68);
\end{scope}
\end{tikzpicture}
\caption{Here $y(x_+)\ge4$. Contracting $F$ in the horizontal directions orthogonal to $Y$ gives $F'$ and sends $x_+$ to $x'_+$ at the same height. The hatched regions are shown after left translation by $\exp(2Y)$. The arrows indicate horizontal paths of increasing height from the ball centered at $e$ to the lower region, and from the upper one to the ball centered at $x'_+$. By the forthcoming~\Cref{detect}, $F'$ fills the lower region and $(F')^c$ the upper one.}
\label{fig_phases}
\end{figure}

In view of \Cref{sec_reduction}, it remains to prove \Cref{main}. Throughout the rest of the paper, we work in the free Carnot group $\G=\F_{m,s}$, with $m\ge2$ and $s\ge3$. We fix an orthonormal basis $X_1,\ldots,X_m$ of $V_1$, and set $Y=X_m$. We denote by $y$ the height in the direction $Y$, and by $\Pi$ the vertical hyperplane of height zero, namely
\begin{equation*}
 y(g)=\langle\pi_1(g),Y\rangle,\qquad \Pi=\Pi_Y=\ker y.
\end{equation*}
The freeness of $\G$ allows us to reduce the study of tangents to the case of horizontal inner normal $Y$. Indeed, by the universal property recalled in \Cref{sec_reduction}, every orthogonal map $O$ of $V_1$ extends uniquely to a graded automorphism of $\G$, denoted by the same symbol. This extension preserves the lengths of horizontal curves, and hence the distance $d$. Moreover,
\begin{equation*}
 |B_1|=|O(B_1)|=|\det O|\,|B_1|,
\end{equation*}
whence $O$ preserves Haar measure.
For every unit vector $\nu\in V_1$ we fix an orthogonal map $R_\nu$ of $V_1$ such that
\begin{equation*}
 R_\nu(Y)=\nu,\qquad R_Y=\mathrm{Id}.
\end{equation*}
Let $E\subseteq\G$ be a set of locally finite horizontal perimeter, and fix $p\in\partial_{\hhh}^*E$. In order to prove~\Cref{tangent_inclusion}, we will study what happens if
\begin{equation*}\tag{T}\label{tangent_condition}
 |H_{\nu_E(p)}\cap F^c|>0\qquad\text{for some }F\in\operatorname{Tan}(E,p).
\end{equation*}
Fix such a tangent $F$, and set $\nu=\nu_E(p)$. By~\Cref{eq_tangent}, $R_\nu^{-1}(F)$ has constant horizontal inner normal $Y$. Since $R_\nu$ commutes with dilations and maps $H_Y$ onto $H_\nu$, we may assume that $\nu_E(p)=Y$ by replacing $E$, $p$ and $F$ by $R_\nu^{-1}(E)$, $R_\nu^{-1}(p)$ and $R_\nu^{-1}(F)$, respectively. We refer to $F$ and its complement $F^c=\G\setminus F$ as the two \emph{phases}. After this reduction, the inequality in~\Cref{tangent_condition} reads $|H_Y\cap F^c|>0$. Thus, $F^c$ has positive measure above height zero, while $F$ has positive measure in every neighborhood of $e$ by~\Cref{eq_tangent}. We can therefore choose $x_+\in\G$ such that
\begin{equation*}
 e\in\spt(\ind_F\dd g),\qquad x_+\in\spt(\ind_{F^c}\dd g),\qquad y(x_+)>0.
\end{equation*}
We now ask what the relative position of $e$ and $x_+$ tells us about the blow-ups of $E$ converging to $F$. The support conditions alone give us no quantitative information on the proportion of the two phases in neighborhoods of these points. In~\Cref{detect}, we exploit the constancy of the horizontal normal of $F$ to obtain a stronger conclusion. Namely, we can fix two bounded open regions, one lying strictly below the other, independently of $F$, such that, after a suitable rescaling and translation of $F$, its characteristic function is equal to one almost everywhere in the lower region and to zero almost everywhere in the upper one (see~\Cref{fig_phases}).
The freeness of $\G$ also plays a role in the choice of the rescaling. Indeed, by the universal property recalled in~\Cref{sec_reduction}, we can contract the horizontal directions orthogonal to $Y$ while fixing $Y$ by means of a graded automorphism of $\G$. As we shall see in~\Cref{sec_anisotropic_balls}, by choosing the contraction factor sufficiently small, we can bring $x_+$ arbitrarily close to the $Y$-axis without changing its height, while $e$ remains fixed. This will allow us to exploit the monotonicity of the characteristic function of the rescaled set along suitable horizontal paths of increasing height, as illustrated in~\Cref{fig_phases}. The contraction factor may depend on $F$ and $x_+$ but, once chosen, remains fixed along any sequence of blow-ups converging to $F$.
To transfer this information to the blow-ups of $E$, we shall use the density gap mentioned in the introduction, namely the difference between two weighted averages of the characteristic function, one over each region. The independence of the two regions from $F$ will allow us to use the same pair of averages for all tangents.
As explained in the introduction, applying the same rescaling and translation to the blow-ups of $E$ converging to $F$, we obtain, by local $L^1$ convergence, a sequence of density gaps converging to one. In order to establish the summability estimate of~\Cref{sec_sum}, we will need to compare the density gaps associated with anisotropic balls at different scales. In particular, we are interested in understanding how much the density gap can decrease when we increase the tangential scale and decrease the normal one. To this end, recall that, by~\Cref{eq_tangent},
\begin{equation*}
 Z\ind_F=\langle Z,Y\rangle\mu_F\ge0
 \qquad\text{for every }Z\in V_1\text{ with }\langle Z,Y\rangle>0.
\end{equation*}
As we shall see in~\Cref{sec_changes_of_scale}, exploiting once more the monotonicity along horizontal paths of increasing height, we can choose the new scales so that the density gap of a set with constant horizontal inner normal $Y$ cannot decrease. When we replace $F$ by a blow-up of $E$, however, these inequalities may fail. In~\Cref{propagate}, we show that the resulting decrease in the density gap is controlled by the defect at the new scales.
Unless otherwise specified, constants denoted by $C$ may change from line to line, and depend only on $\G$ and on the auxiliary choices fixed independently of the scales.

\subsection{Anisotropic dilations and balls}\label{sec_anisotropic_balls}

\begin{figure}[H]
\centering
\begin{tikzpicture}[
  font=\small, line cap=round,
  boundary/.style={line width=1pt,fill opacity=0.11},
  guide/.style={draw=black!70,line width=0.65pt,dash pattern=on 2.2pt off 1.65pt},
  direction/.style={-{Latex[length=1.8mm]},line width=0.6pt},
  radius line/.style={DeepTeal,line width=0.8pt},
  angle arc/.style={draw=black!75,line width=0.6pt}
]
\def\tilt{15}
\def\majoraxis{3.24}
\def\minoraxis{1.08}
\def\unitradius{1.72}
\foreach \panel/\offset/\sx/\sy in
  {L/0/1/1,R/8.9/{\unitradius/\majoraxis}/{\unitradius/\minoraxis}}{
  \begin{scope}[xshift=\offset cm,xscale=\sx,yscale=\sy]
    \path[boundary,draw=DeepTeal,fill=DeepTeal]
      (0,0) ellipse [x radius=\majoraxis cm,y radius=\minoraxis cm];
    \begin{scope}[rotate=\tilt]
      \path[boundary,draw=Burgundy,fill=Burgundy]
        (0,0) ellipse [x radius=\majoraxis cm,y radius=\minoraxis cm];
      \coordinate (tip\panel) at (\majoraxis,0);
    \end{scope}
    \coordinate (center\panel) at (0,0);
    \coordinate (end\panel) at (\majoraxis,0);
  \end{scope}
  \draw[DeepTeal,line width=0.6pt] (center\panel) -- (end\panel);
  \draw[Burgundy,line width=0.7pt] (center\panel) -- (tip\panel);
  \draw[guide] (tip\panel) -- (tip\panel |- center\panel)
    coordinate[midway] (height\panel);
}
\draw[radius line] (-\majoraxis,0) -- (0,0)
  node[midway,below] {$a$} -- (0,-\minoraxis) node[midway,right] {$b$};
\draw[direction,DeepTeal] (0,0) -- (0,2.02) node[above right] {$\nu'=Y$};
\draw[direction,Burgundy] (0,0) -- ({90+\tilt}:2.02) node[above left] {$\nu$};
\draw[angle arc] (1.12,0) arc (0:\tilt:1.12);
\node at ({\tilt/2}:1.61) {$\theta$};
\node[DeepTeal] at (-2.05,1.42) {$\mathcal B_1(e,\nu';a,b)$};
\node[Burgundy] at (-2.05,-1.96) {$\mathcal B_1(e,\nu;a,b)$};
\node[right=2pt,Burgundy] at (heightL) {$a\sin\theta$};
\node[right=3pt,Burgundy] at (heightR) {$\dfrac ab\sin\theta$};
\draw[black!70,line width=0.7pt,-{Latex[length=2.2mm]}]
  (4.72,0) -- (6.51,0) node[midway,above] {$\Lambda_{\nu',a,b}^{-1}$};
\begin{scope}[xshift=8.9cm]
  \draw[radius line] (-\unitradius,0) -- (0,0)
    node[midway,below] {$1$} -- (0,-\unitradius) node[midway,right] {$1$};
  \draw[direction,DeepTeal] (0,0) -- (0,2.16) node[above] {$Y$};
  \node[Burgundy,right] at (1.62,1.93) {$S(B_1)$};
  \node[DeepTeal,right] at (1.32,-1.23) {$B_1$};
\end{scope}
\foreach \panel in {L,R}{
  \fill (center\panel) circle (1.95pt);
  \draw[Burgundy,fill=white,line width=1pt] (tip\panel) circle (2.15pt);
}
\end{tikzpicture}
\caption{On the left, two anisotropic balls with center $e$ and scales $a,b$, whose directions $\nu$ and $\nu'=Y$ form an angle $\theta$. On the right, their images under $\Lambda_{\nu',a,b}^{-1}$. The figure shows the projections of these sets onto the plane spanned by the two directions in the first layer.}
\label{fig_anisotropic_balls}
\end{figure}
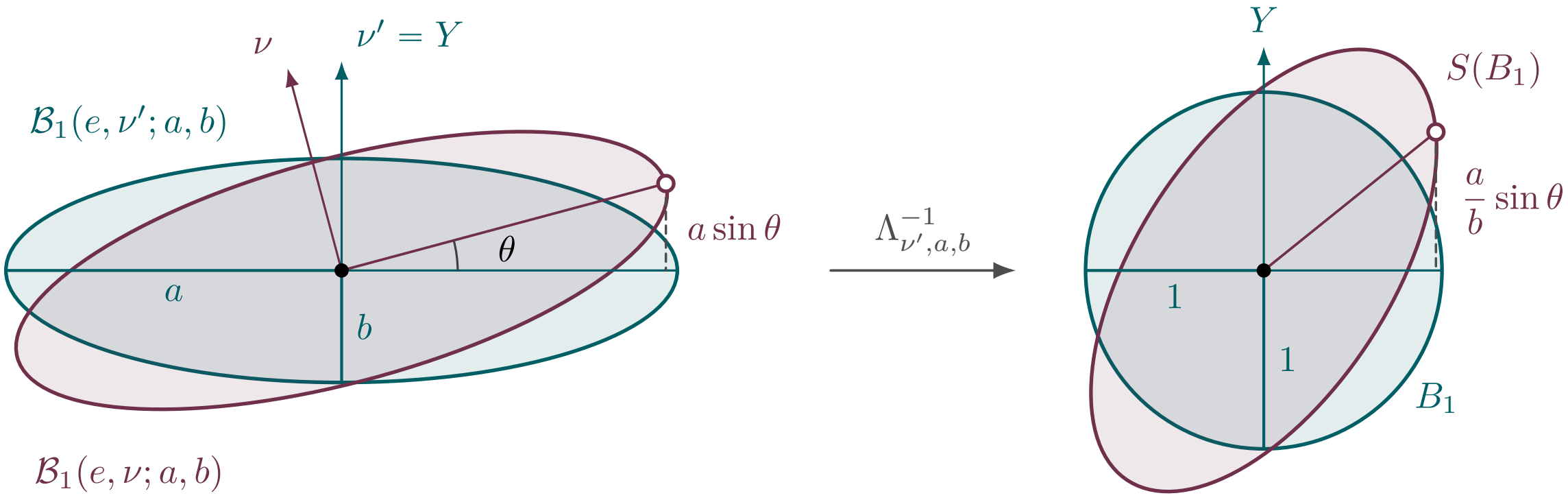

Both the rescaling illustrated in \Cref{fig_phases} and the comparison of the two averages at different scales lead us to dilate the direction $Y$ and the horizontal directions orthogonal to $Y$ independently. As in the introduction, we refer to the latter as \emph{tangential directions}, since they are tangent to the vertical hyperplane $\Pi$. By the universal property recalled in \Cref{sec_reduction}, for every $a,b>0$ there exists a unique graded automorphism $D_{a,b}$ of $\G$ such that
\begin{equation*}
 D_{a,b}(X_\ell)=aX_\ell\quad\text{for every }\ell=1,\ldots,m-1,
 \qquad D_{a,b}(Y)=bY.
\end{equation*}
We call $D_{a,b}$ an \emph{anisotropic dilation}.
For $a=b$ we recover the usual dilations, namely $D_{r,r}=\delta_r$ for every $r>0$. We denote by $J_{a,b}=\det D_{a,b}$ the Jacobian of $D_{a,b}$ with respect to Haar measure. By uniqueness, for every $a,b,a',b'>0$ we have
\begin{equation*}
 D_{a,b}\circ D_{a',b'}=D_{aa',bb'},\qquad
 J_{a,b}J_{a',b'}=J_{aa',bb'}.
\end{equation*}
Fix $b>0$. For every $X\in V_1$ we have
\begin{equation*}
 D_{a,b}(X)\longrightarrow b\langle X,Y\rangle Y
 \qquad\text{as }a\downarrow0.
\end{equation*}
Since $D_{a,b}$ preserves Lie brackets, for every $X,Z\in V_1$ we obtain
\begin{equation*}
 D_{a,b}([X,Z])=[D_{a,b}(X),D_{a,b}(Z)]
 \longrightarrow b^2\langle X,Y\rangle\langle Z,Y\rangle[Y,Y]=0.
\end{equation*}
Recalling that $V_{j+1}=[V_1,V_j]$ for every $j=1,\ldots,s-1$, we deduce that $D_{a,b}(Z)\to0$ for every $Z\in V_2\oplus\cdots\oplus V_s$. Moreover, the convergence of $D_{a,b}$ on $\g$ is uniform on compact subsets. Applying the exponential map, we obtain
\begin{equation}\label{collapse}
 D_{a,b}(g)\longrightarrow\exp\big(b\,y(g)Y\big)
 \qquad\text{as }a\downarrow0,
\end{equation}
uniformly on compact subsets of $\G$.
For every $t>0$, we denote by $\Delta_t$ the \emph{tangential dilation} of factor $t$, namely the graded automorphism of $\G$ that fixes $Y$ and multiplies every tangential vector by $t$. Thus, $\Delta_t=D_{t,1}$. These maps leave each level set of $y$ invariant. Indeed,
\begin{equation*}
 y(\Delta_t(g))=y(g)\qquad\text{for every }g\in\G.
\end{equation*}
By~\Cref{collapse}, as $t\downarrow0$ the point $\Delta_t(x_+)$ approaches the $Y$-axis without changing its height, while $\Delta_t(e)=e$ (see~\Cref{fig_phases}). Since $\Delta_t$ is a diffeomorphism, $e$ and $\Delta_t(x_+)$ are support points of the corresponding phases of $\Delta_t(F)$. Moreover, tangential dilations preserve the constant horizontal inner normal of $F$. Indeed, fix $t>0$ and observe that, for every $\varphi\in C_c^\infty(\G)$ and every $\ell=1,\ldots,m-1$,
\begin{equation*}
 X_\ell(\varphi\circ\Delta_t)=t(X_\ell\varphi)\circ\Delta_t,\qquad
 Y(\varphi\circ\Delta_t)=(Y\varphi)\circ\Delta_t.
\end{equation*}
Thus, recalling that $D_{\hhh}\ind_F=Y\mu_F$ by~\Cref{eq_tangent}, 
\begin{equation*}
 \begin{split}
 \langle X_\ell\ind_{\Delta_t(F)},\varphi\rangle
 =-\int_{\Delta_t(F)}X_\ell\varphi\dd g=\frac{J_{t,1}}{t}\langle X_\ell\ind_F,\varphi\circ\Delta_t\rangle=0.
 \end{split}
\end{equation*}
Similarly, for every nonnegative $\varphi\in C_c^\infty(\G)$, we have
\begin{equation*}
 \begin{split}
 \langle Y\ind_{\Delta_t(F)},\varphi\rangle
 =-\int_{\Delta_t(F)}Y\varphi\dd g=J_{t,1}\langle Y\ind_F,\varphi\circ\Delta_t\rangle\ge0.
 \end{split}
\end{equation*}
Consequently,
\begin{equation*}
 D_{\hhh}\ind_{\Delta_t(F)}=Y\mu_{\Delta_t(F)}.
\end{equation*}
Although all tangents of $E$ at a given point of $\partial_{\hhh}^*E$ have the same horizontal inner normal, the latter may vary along the reduced boundary of $E$. In order to study the blow-ups of $E$ at different points simultaneously, we shall therefore allow the direction of the anisotropic dilations to vary.
Fix a unit vector $\nu\in V_1$ and $a\ge b>0$. For every $q\in\G$ and every $R>0$, we set
\begin{equation*}
 \Lambda_{\nu,a,b}=R_\nu\circ D_{a,b},\qquad
 \mathcal B_R(q,\nu;a,b)=q\ast\Lambda_{\nu,a,b}(B_R).
\end{equation*}
We call $\mathcal B_R(q,\nu;a,b)$ the \emph{anisotropic ball} of center $q$, radius $R$ and direction $\nu$, with \emph{tangential scale} $a$ and \emph{normal scale} $b$. We denote by $A=a/b$ the ratio of the two scales. To compare the portions of $E$ contained in different anisotropic balls, we will map each of these balls onto $B_R$. To see how this operation relates to the usual blow-ups of $E$, observe that
\begin{equation*}
 D_{a,b}=\delta_b\circ\Delta_A.
\end{equation*}
Hence, recalling that $R_\nu$ commutes with the group dilations, the map
\begin{equation*}
 x\longmapsto\Lambda_{\nu,a,b}^{-1}(q^{-1}\ast x)
 =\Delta_{1/A}\big(R_\nu^{-1}(\delta_{1/b}(q^{-1}\ast x))\big)
\end{equation*}
sends $\mathcal B_R(q,\nu;a,b)$ onto $B_R$ and $E$ onto
\begin{equation*}
 \Delta_{1/A}\big(R_\nu^{-1}(E_{q,b})\big).
\end{equation*}
In other words, we first take the blow-up of $E$ at $q$ at scale $b$, then apply the isometry $R_\nu^{-1}$ sending $\nu$ to $Y$, and finally contract the resulting set in the horizontal directions orthogonal to $Y$, leaving the height of each point unchanged. In particular, for fixed $q$ and $\nu$, increasing $a$ while keeping $b$ fixed amounts to contracting the same set $R_\nu^{-1}(E_{q,b})$ further towards the $Y$-axis (see \Cref{fig_phases}). If instead we let $b\downarrow0$ with $a=Ab$ for a fixed $A\ge1$, we apply the same tangential dilation $\Delta_{1/A}$ to the sets $R_\nu^{-1}(E_{q,b})$ obtained at successively smaller scales.
Since $R_\nu$ is orthogonal on $V_1$ and $a\ge b$, we have
\begin{equation*}
 b|X|\le|\Lambda_{\nu,a,b}X|\le a|X|
 \qquad\text{for every }X\in V_1.
\end{equation*}
Therefore, $\Lambda_{\nu,a,b}$ and $\Lambda_{\nu,a,b}^{-1}$ are Lipschitz continuous with constants at most $a$ and $1/b$, respectively. In particular,
\begin{equation*}
 B(q,bR)\subseteq\mathcal B_R(q,\nu;a,b)\subseteq B(q,aR),
\end{equation*}
with equality throughout when $a=b$.
For a fixed direction $\nu$, the anisotropic ball $\mathcal B_R(q,\nu;a,b)$ is independent of the choice of the orthogonal map $R_\nu$ sending $Y$ to $\nu$. Indeed, let
\begin{equation*}
 \mathcal O_Y=\{O\in\mathrm O(V_1):O(Y)=Y\}.
\end{equation*}
Any other choice of $R_\nu$ is of the form $R_\nu\circ O$, for some $O\in\mathcal O_Y$. Since every such $O$ preserves the orthogonal complement of $Y$ in $V_1$, it commutes with $D_{a,b}$. Hence,
\begin{equation*}
 (R_\nu\circ O\circ D_{a,b})(B_R)
 =(\Lambda_{\nu,a,b}\circ O)(B_R)
 =\Lambda_{\nu,a,b}(B_R).
\end{equation*}
In what follows, we will need to compare anisotropic balls whose directions may vary both with the center and with the scales. To isolate the effect of a change of direction, we first compare two anisotropic balls with the same center and scales but different directions $\nu,\nu'$. Observe that the map
\begin{equation*}
 x\longmapsto\Lambda_{\nu',a,b}^{-1}(q^{-1}\ast x)
\end{equation*}
sends $\mathcal B_R(q,\nu';a,b)$ onto $B_R$ and $\mathcal B_R(q,\nu;a,b)$ onto $S(B_R)$ (see \Cref{fig_anisotropic_balls}), where
\begin{equation*}
 S=\Lambda_{\nu',a,b}^{-1}\circ\Lambda_{\nu,a,b}.
\end{equation*}
Since $V_1$ generates $\g$ as a Lie algebra, every graded automorphism is uniquely determined by its restriction to $V_1$. We shall therefore measure distances between graded automorphisms using the operator norm on $V_1$. We impose no continuity assumption on the choice $\nu\mapsto R_\nu$. In particular, even for nearby directions $\nu,\nu'$, the map $S$ need not be close to the identity. However, if $S\in\mathcal O_Y$, then $S(B_R)=B_R$, so that the two anisotropic balls coincide. In order to apply the forthcoming \Cref{propagate}, we will need $S$ to belong to a suitable neighborhood of $\mathcal O_Y$. The following lemma shows that this is the case whenever $\frac ab|\nu-\nu'|$ is sufficiently small.

\begin{lemma}\label{lem_frame_change}
For every pair of unit vectors $\nu,\nu'\in V_1$ there exists $O\in\mathcal O_Y$ such that, for every $a\ge b>0$, the map $S=\Lambda_{\nu',a,b}^{-1}\circ\Lambda_{\nu,a,b}$ satisfies
\begin{equation}\label{frame_change}
 \|S-O\|\le\frac ab|\nu-\nu'|.
\end{equation}
\end{lemma}

\begin{proof}
Let $P$ be a rotation sending $\nu$ to $\nu'$ in a plane containing them and acting as the identity on its orthogonal complement. Then $\|P-\mathrm{Id}\|=|\nu-\nu'|$. Setting $O=R_{\nu'}^{-1}\circ P\circ R_\nu$, we have $O(Y)=Y$ and
\begin{equation*}
 \|R_{\nu'}^{-1}\circ R_\nu-O\|=\|\mathrm{Id}-P\|=|\nu-\nu'|.
\end{equation*}
Since $O$ commutes with $D_{a,b}$, for every $a\ge b>0$ we obtain
\begin{equation*}
 \begin{split}
 \|S-O\|=\big\|D_{a,b}^{-1}\circ(R_{\nu'}^{-1}\circ R_\nu-O)\circ D_{a,b}\big\|\le\|D_{a,b}^{-1}\|\,\|R_{\nu'}^{-1}\circ R_\nu-O\|\,\|D_{a,b}\|=\frac ab|\nu-\nu'|.
 \end{split}
\end{equation*}
\end{proof}

\subsection{Comparison along horizontal paths}\label{sec_path_comparison}

We return to the construction illustrated in~\Cref{fig_phases}. We now wish to understand how the presence of $F$ in every neighborhood of $e$ can be used to show that $F$ fills an entire open region above height zero. Similarly, starting from $x_+$, we wish to obtain the analogous conclusion for $F^c$ in an open region below $x_+$. To this end, we shall establish the following monotonicity property of $\ind_F$. Let $V,W\subseteq\G$ be two bounded nonempty open sets. If every point of $V$ can be joined to every point of $W$ by a suitable horizontal path along which $y$ is strictly increasing, then
\begin{equation}\label{tangent_comparison}
 \operatorname*{ess\,sup}_V\ind_F\le\operatorname*{ess\,inf}_W\ind_F.
\end{equation}
In the proof of~\Cref{detect}, we will use~\Cref{testing_regions} to verify that the required paths exist for two different choices of $V$ and $W$. We now examine the consequences of~\Cref{tangent_comparison} in each case. Suppose first that $V=B_r$ for some $r>0$. By the support condition at $e$, we have
\begin{equation*}
 1=\operatorname*{ess\,sup}_{B_r}\ind_F\le\operatorname*{ess\,inf}_W\ind_F,
\end{equation*}
whence $F$ fills $W$ up to a Haar-null set. Suppose instead that $W=B(x_+,r)$ for some $r>0$. By the support condition at $x_+$, we obtain
\begin{equation*}
 \operatorname*{ess\,sup}_V\ind_F\le\operatorname*{ess\,inf}_{B(x_+,r)}\ind_F=0,
\end{equation*}
whence $F^c$ fills $V$ up to a Haar-null set. In~\Cref{fig_phases}, these comparisons are illustrated for the rescaled set $F'$. The lower hatched region plays the role of $W$ in the first comparison and the upper one that of $V$ in the second. To prove~\Cref{tangent_inclusion} at almost every perimeter point, we will need to recognize the same configuration, up to a small error, in the blow-ups of $E$ at arbitrarily small scales. To this end, let $r_j\downarrow0$ be such that
\begin{equation*}
 \ind_{E_{p,r_j}}\longrightarrow\ind_F
 \qquad\text{in }L^1_{\loc}(\G).
\end{equation*}
Consider, for instance, the open set $W$ in the first of the two comparisons above. Since $F$ fills $W$ up to a Haar-null set, we have
\begin{equation*}
 |W\setminus E_{p,r_j}|
 =\int_W|\ind_{E_{p,r_j}}-\ind_F|\dd g\longrightarrow0.
\end{equation*}
However, whenever $|W\setminus E_{p,r_j}|>0$, we have
\begin{equation*}
 \operatorname*{ess\,inf}_W\ind_{E_{p,r_j}}=0
 \qquad\text{whereas}\qquad
 \operatorname*{ess\,inf}_W\ind_F=1.
\end{equation*}
For our purposes, it suffices to quantify how much of each region is occupied by the corresponding phase. This naturally leads us to consider averages. Indeed, notice that
\begin{equation*}
 \frac{1}{|W|}\int_W\ind_{E_{p,r_j}}\dd g
 =1-\frac{|W\setminus E_{p,r_j}|}{|W|}\longrightarrow1.
\end{equation*}
The same conclusion holds if we assign different weights to different points of $W$. More precisely, given a probability density $\sigma\in C_c^\infty(W)$, we call
\begin{equation*}
 \int_W f\sigma\dd g
\end{equation*}
the \emph{weighted average} of $f\in L^\infty(\G)$ over $W$ with respect to $\sigma$. In our case, by the local $L^1$ convergence of the blow-ups, we have
\begin{equation}\label{weighted_convergence}
 \int_W\ind_{E_{p,r_j}}\sigma\dd g\longrightarrow\int_W\ind_F\sigma\dd g=1.
\end{equation}
Similarly, the weighted average of $\ind_{E_{p,r_j}}$ over the set $V$ in the second comparison converges to zero for every fixed probability density in $C_c^\infty(V)$. Thus, the two weighted averages allow us to recognize the configuration illustrated in~\Cref{fig_phases}, up to a small error, along a sequence of blow-ups converging to $F$. In~\Cref{propagate}, we will also need to estimate how much the difference between the weighted average over the lower region and that over the upper one can decrease under a change of scale. To this end, we shall compare the average over each region with the corresponding average at the new scale. By~\Cref{tangent_comparison}, every weighted average of $\ind_F$ over $V$ is bounded above by every such average over $W$. Since this comparison may fail for the rescalings of $E$ considered in~\Cref{sec_anisotropic_balls}, we shall seek to estimate how much a weighted average of a function $f$ over $V$ can exceed one over $W$. In our applications, $f$ will be the characteristic function of a tangent $F$ or of one of these rescalings, namely
\begin{equation*}
 f(g)=\ind_F(g)\qquad\text{or}\qquad f(g)=\pE\big(q\ast\Lambda_{\nu,a,b}(g)\big).
\end{equation*}
To accommodate the weak$^*$ limits arising in~\Cref{sec_packing}, we shall formulate the comparison for arbitrary real-valued functions $f\in L^\infty(\G)$. We first explain how the comparison works for a tangent. Recalling~\Cref{eq_tangent}, the characteristic function $f=\ind_F$ satisfies
\begin{equation}\label{exact_conditions}
 Yf\ge0,\qquad X_\ell f=0\quad\text{for every }\ell=1,\ldots,m-1
\end{equation}
in the sense of distributions. More generally, whenever $f\in L^\infty(\G)$ satisfies~\Cref{exact_conditions}, we have
\begin{equation*}
 Zf=\langle Z,Y\rangle Yf\ge0
 \qquad\text{for every }Z\in V_1\text{ with }\langle Z,Y\rangle>0.
\end{equation*}
Since $\pi_1$ is a group homomorphism and $\pi_1(\exp(tZ))=tZ$ for every $Z\in V_1$, we have
\begin{equation*}
 y(g\ast\exp(tZ))=y(g)+t\langle Z,Y\rangle.
\end{equation*}
Hence, by parametrizing each horizontal segment of increasing height by its increase in height, we may assume that $\langle Z,Y\rangle=1$. In order to control the length of the segment in terms of this increase, we also bound the component of $Z$ orthogonal to $Y$. More precisely, for every $N\ge1$ we set
\begin{equation*}
 \Gamma_N=\{Y+X:X\in V_1,\ X\perp Y,\ |X|\le N\}.
\end{equation*}
For the construction of the paths connecting $V$ and $W$, we will only use directions in $\Gamma_1$. We call a horizontal path $\gamma$ \emph{admissible} if it consists of finitely many horizontal segments in directions belonging to $\Gamma_1$. More precisely, starting from $p\in\G$, we follow successively the integral curves of $Z_1,\ldots,Z_k\in\Gamma_1$ for times $t_1,\ldots,t_k\ge0$, respectively. The endpoint of $\gamma$ is therefore
\begin{equation*}
 q=p\ast\exp(t_1Z_1)\ast\cdots\ast\exp(t_kZ_k).
\end{equation*}
Since $\langle Z_i,Y\rangle=1$ and $|Z_i|\le\sqrt2$ for every $i=1,\ldots,k$, we have
\begin{equation*}
 y(q)-y(p)=\sum_{i=1}^k t_i,\qquad
 \operatorname{length}(\gamma)\le\sqrt2\big(y(q)-y(p)\big).
\end{equation*}
Suppose first that $f$ is smooth and satisfies~\Cref{exact_conditions}. For every $g\in\G$, every $Z\in\Gamma_1$ and every $t\in\R$, 
\begin{equation*}
 \frac{\mathrm d}{\mathrm dt}f(g\ast\exp(tZ))
 =Zf(g\ast\exp(tZ))\ge0.
\end{equation*}
Applying this observation successively along the segments of $\gamma$, we obtain $f(p)\le f(q)$. Hence, if every point of $V$ can be joined to every point of $W$ by an admissible path, then
\begin{equation*}
 \sup_V f\le\inf_W f.
\end{equation*}
For a general $f\in L^\infty(\G)$, however, the values of $f$ at the endpoints of a prescribed path depend on the choice of its representative. We shall therefore compare weighted averages of $f$ over $V$ and $W$. It is here that the smoothness of the probability densities considered in~\Cref{weighted_convergence} comes into play. Indeed, as we shall see in the proof of~\Cref{lem_comparison}, averaging over the starting points of the paths allows us, after a change of variables, to transfer differentiation to the weights, and to exploit the inequalities $Zf\ge0$ in the sense of distributions. For the rescalings of $\pE$ considered above, the inequality $Zf\ge0$ may fail even for $Z\in\Gamma_1$. To estimate how much a weighted average of $f$ can decrease along an admissible path, we are thus led to control how negative the pairing $\langle Zf,\varphi\rangle$ can be for a nonnegative test function $\varphi$. To this end, we impose a bound on both the size and the Lipschitz constant of $\varphi$. For every open set $\Omega\subseteq\G$, we set
\begin{equation*}
 \mathcal T(\Omega)=\{\varphi\in C_c^\infty(\Omega):0\le\varphi\le1,\ \operatorname{Lip}(\varphi)\le1\}.
\end{equation*}
For every $N\ge1$, we define the \emph{defect} of $f\in L^\infty(\G)$ by
\begin{equation*}
 \mathcal D_N(f)=\sup\{-\langle Zf,\varphi\rangle:Z\in\Gamma_N,\ \varphi\in\mathcal T(B_N)\}.
\end{equation*}
Observe that, if $f$ satisfies~\Cref{exact_conditions}, then $\mathcal D_N(f)=0$ for every $N\ge1$. Although the construction of admissible paths only involves directions in $\Gamma_1$, in the definition of the defect we allow $N$ to vary. Indeed, letting $N\to\infty$, we can test the distributional inequalities on arbitrarily large balls and in all directions of the form
\begin{equation*}
 Y+tX_\ell,\qquad t\in\R,\quad \ell=1,\ldots,m-1.
\end{equation*}
In~\Cref{lem_defect_limits}\,\textup{(ii)}, we will exploit the arbitrariness of $t$ to recover the equalities in~\Cref{exact_conditions} upon passage to the limit. The following lemma estimates, in terms of the defect, how much the weighted average of $f$ can decrease. When $f$ satisfies~\Cref{exact_conditions}, the defect vanishes, allowing us to recover~\Cref{tangent_comparison}.

\begin{lemma}\label{lem_comparison}
Let $f\in L^\infty(\G)$, $r\ge1$ and let $\rho,\sigma\in C_c^\infty(B_r)$ be probability densities. Suppose that every point of $\spt\rho$ can be joined to every point of $\spt\sigma$ by an admissible path. Then, for every $N\ge4r$, we have
\begin{equation}\label{transport}
 \int_{\G}f\sigma\dd g\ge\int_{\G}f\rho\dd g-C\mathcal D_N(f),
\end{equation}
where $C$ depends only on the group, $r$ and upper bounds for the $C^1$ norms of $\rho$ and $\sigma$. Suppose now that $f$ satisfies~\Cref{exact_conditions}. If $V,W\subseteq\G$ are bounded nonempty open sets such that every point of $V$ can be joined to every point of $W$ by an admissible path, then
\begin{equation}\label{exact_comparison}
 \operatorname*{ess\,sup}_V f\le \operatorname*{ess\,inf}_W f.
\end{equation}
\end{lemma}

\begin{proof}
The idea is to write $g'=g\ast k$, and to group the pairs $g\in\spt\rho$, $g'\in\spt\sigma$ according to the value of $k$. Indeed, for fixed $k$, all such pairs can be joined by left translates of a single admissible path from $e$ to $k$. Since both $\rho$ and $\sigma$ have integral one, we have
\begin{equation}\label{coverijfnrtjgvni}
 \begin{split}
 \int_{\G}f\sigma\dd g-\int_{\G}f\rho\dd g
 &=\int_{\G}\int_{\G}\big(f(g')-f(g)\big)\rho(g)\sigma(g')\dd g'\dd g\\
 &=\int_{\G}\int_{\G}\big(f(g\ast k)-f(g)\big)\rho(g)\sigma(g\ast k)\dd g\dd k.
 \end{split}
\end{equation}
 Observe that the inner integral vanishes unless
\begin{equation}\label{kvanishesoutsideball}
 k\in(\spt\rho)^{-1}\ast\spt\sigma\subseteq B_{2r}.
\end{equation}
Fix such a $k$. By assumption, there exists an admissible path $\gamma$ from $e$ to $k$. Since $|\nabla_{\hhh}y|=1$, we have $y(k)\le d(e,k)<2r$. Thus, for every $g\in\spt\rho$ and every $t\in[0,y(k)]$,
\begin{equation}\label{efjcnrjvngrijnibj}
 d(e,g\ast\gamma(t))\le d(e,g)+\operatorname{length}(\gamma)\le r+\sqrt2\,y(k)<4r.
\end{equation}
Since $\gamma(0)=e$ and $\gamma(y(k))=k$, the inner integral is the difference between the values at $t=y(k)$ and $t=0$ of the function
\begin{equation*}
 t\longmapsto\int_{\G}f(g\ast\gamma(t))\rho(g)\sigma(g\ast k)\dd g.
\end{equation*}
In order to differentiate this function with respect to $t$, we make the change of variables $x=g\ast\gamma(t)$. By the right invariance of the Haar measure, we obtain
\begin{equation*}
 \int_{\G}f(g\ast\gamma(t))\rho(g)\sigma(g\ast k)\dd g
 =\int_{\G}f(x)\varphi_t(x)\dd x,
\end{equation*}
where
\begin{equation*}
 \varphi_t(x)=\rho(x\ast\gamma(t)^{-1})\,\sigma(x\ast\gamma(t)^{-1}\ast k).
\end{equation*}
Each $\varphi_t$ is smooth and nonnegative. Moreover, by~\Cref{efjcnrjvngrijnibj},
\begin{equation*}
 \spt\varphi_t\subseteq(\spt\rho)\ast\gamma(t)\subseteq B_{4r}\subseteq B_N.
\end{equation*}
Since $k$ and $\gamma(t)$ belong to $B_{4r}$, it is simple to verify that 
\begin{equation*}
 \|\varphi_t\|_{L^\infty(\G)}+\|\nabla_{\hhh}\varphi_t\|_{L^\infty(\G)}\le C,
\end{equation*}
where $C$ depends on the group, $r$ and the $C^1$ norms of $\rho$ and $\sigma$. In particular, $\operatorname{Lip}(\varphi_t)\le C$, whence
\begin{equation*}
 \frac{\varphi_t}{C}\in\mathcal T(B_N).
\end{equation*}
Consider a segment of $\gamma$ in the direction $Z\in\Gamma_1$. Whenever $t$ and $t+h$ belong to the corresponding interval of parametrization, we have
\begin{equation*}
 \gamma(t+h)=\gamma(t)\ast\exp(hZ),\qquad
 \gamma(t+h)^{-1}=\exp(-hZ)\ast\gamma(t)^{-1}.
\end{equation*}
It follows from the definition of $\varphi_t$ that
\begin{equation*}
 \varphi_{t+h}(x)=\varphi_t(x\ast\exp(-hZ)),
\end{equation*}
whence $\partial_t\varphi_t=-Z\varphi_t$ in the interior of the interval. Recalling that $Z\in\Gamma_1\subseteq\Gamma_N$ and $\varphi_t/C\in\mathcal T(B_N)$, 
\begin{equation*}
 \begin{split}
 \frac{\mathrm d}{\mathrm dt}\int_{\G}f\varphi_t\dd x
 =-\int_{\G}fZ\varphi_t\dd x=\langle Zf,\varphi_t\rangle\ge-C\mathcal D_N(f).
 \end{split}
\end{equation*}
Therefore, the fundamental theorem of calculus grants that
\begin{equation*}
 \begin{split}
 \int_{\G}\big(f(g\ast k)-f(g)\big)\rho(g)\sigma(g\ast k)\dd g
 &=\int_{\G}f(x)\big(\varphi_{y(k)}(x)-\varphi_0(x)\big)\dd x\\
 &=\int_0^{y(k)}\frac{\mathrm d}{\mathrm dt}
 \left(\int_{\G}f\varphi_t\dd x\right)\dd t\\
 &\ge-Cy(k)\mathcal D_N(f)\\
 &\ge-2Cr\mathcal D_N(f).
 \end{split}
\end{equation*}
Recalling that $C$ is independent of $k$, \Cref{transport} follows from~\Cref{coverijfnrtjgvni,kvanishesoutsideball}.
Finally, suppose that $f$ satisfies~\Cref{exact_conditions}, and choose $r\ge1$ so that $V\cup W\subseteq B_r$. Since $\mathcal D_{4r}(f)=0$, by~\Cref{transport} we have
\begin{equation*}
 \int_V f\rho\dd g\le\int_W f\sigma\dd g
\end{equation*}
for every pair of probability densities $\rho\in C_c^\infty(V)$ and $\sigma\in C_c^\infty(W)$. Taking the supremum over $\rho$ and the infimum over $\sigma$ yields~\Cref{exact_comparison}.
\end{proof}
In the following sections, we will need to understand the behavior of the defect under passage to the limit.
In~\Cref{sec_end}, we shall exploit the continuity of $\mathcal D_N$ with respect to $L^1_{\loc}(\G)$ convergence for fixed $N$. In the compactness arguments of~\Cref{sec_packing}, we shall instead let $N\to\infty$ to recover~\Cref{exact_conditions} for weak$^*$ limits of sequences with vanishing defect.

\begin{lemma}\label{lem_defect_limits}
The defect enjoys the following properties.
\begin{enumerate}
\item[\textup{(i)}] For every $N\ge1$ and every $f_1,f_2\in L^\infty(\G)$, we have
\begin{equation}\label{error_continuity}
 |\mathcal D_N(f_1)-\mathcal D_N(f_2)|\le\sqrt{1+N^2}\,\|f_1-f_2\|_{L^1(B_N)}.
\end{equation}
\item[\textup{(ii)}] Let $N_i\ge1$ and $f_i,f\in L^\infty(\G)$ be such that
\begin{equation*}
 N_i\to\infty,\qquad \mathcal D_{N_i}(f_i)\to0,\qquad
 f_i\stackrel{*}{\rightharpoonup}f\quad\text{in }L^\infty(\G).
\end{equation*}
Then $f$ satisfies~\Cref{exact_conditions}.
\end{enumerate}
\end{lemma}

\begin{proof}
To prove \textup{(i)}, observe that, for every $Z\in\Gamma_N$ and every $\varphi\in\mathcal T(B_N)$, we have
\begin{equation*}
 |Z\varphi|\le |Z|\operatorname{Lip}(\varphi)\le\sqrt{1+N^2}.
\end{equation*}
Hence, by the definition of the defect,
\begin{equation*}
 \begin{split}
 |\mathcal D_N(f_1)-\mathcal D_N(f_2)|
 \le\sup_{\substack{Z\in\Gamma_N\\\varphi\in\mathcal T(B_N)}}
 \left|\int_{B_N}(f_1-f_2)Z\varphi\dd g\right|
 \le\sqrt{1+N^2}\,\|f_1-f_2\|_{L^1(B_N)}.
 \end{split}
\end{equation*}
To prove \textup{(ii)}, fix $\ell\in\{1,\ldots,m-1\}$ and a nonnegative function $\varphi\in C_c^\infty(\G)$. Since $N_i\to\infty$, for every fixed $t\in\R$ and all sufficiently large $i$ we have
\begin{equation*}
 Y+tX_\ell\in\Gamma_{N_i},\qquad \frac{\varphi}{C}\in\mathcal T(B_{N_i}),
\end{equation*}
where $C>0$ depends only on $\varphi$. By the definition of the defect, we thus obtain
\begin{equation*}
 \langle Yf_i,\varphi\rangle+t\langle X_\ell f_i,\varphi\rangle\ge-C\mathcal D_{N_i}(f_i).
\end{equation*}
Since $Y\varphi+tX_\ell\varphi\in L^1(\G)$, we may pass to the limit on the left-hand side by the weak$^*$ convergence of $f_i$ to $f$. Recalling that $\mathcal D_{N_i}(f_i)\to0$, we obtain
\begin{equation*}
 \langle Yf,\varphi\rangle+t\langle X_\ell f,\varphi\rangle\ge0
 \qquad\text{for every }t\in\R.
\end{equation*}
Since the left-hand side is affine in $t$, we have $\langle X_\ell f,\varphi\rangle=0$ and $\langle Yf,\varphi\rangle\ge0$. This yields~\Cref{exact_conditions}.
\end{proof}

\subsection{Weighted averages and changes of scale}\label{sec_changes_of_scale}

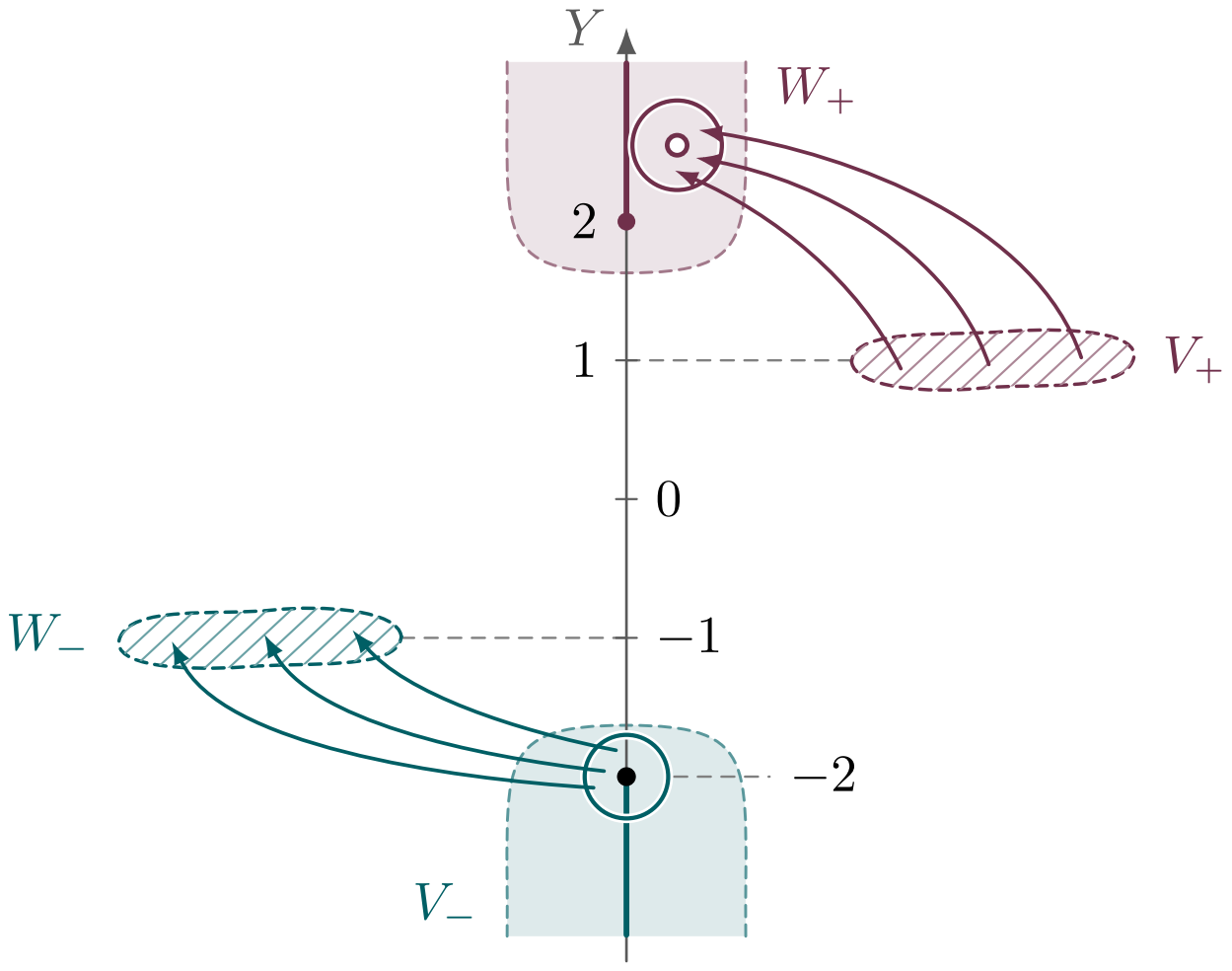
\begin{figure}[H]
\centering
\begin{tikzpicture}[
  font=\small, y=0.93cm, line cap=round,
  guide/.style={draw=black!50,line width=0.45pt,dash pattern=on 2.5pt off 2pt},
  support ball/.style={line width=0.8pt,preaction={draw=white,line width=1.8pt}},
  comparison/.style={-{Latex[length=1.6mm,width=1.15mm]},line width=0.7pt}
]
\foreach \direction/\phasecolor in {1/Burgundy,-1/DeepTeal}{
  \begin{scope}[scale=\direction]
    \path[draw=\phasecolor!65,fill=\phasecolor!13,line width=0.55pt,
          dash pattern=on 2.2pt off 1.5pt]
      (-0.80,3.15) .. controls (-0.79,1.92) and (-0.92,1.63) .. (0,1.63)
      .. controls (0.92,1.63) and (0.79,1.92) .. (0.80,3.15);
    \draw[guide] (0,1) -- (1.51,1);
    \begin{scope}[shift={(2.45,1)},color=\phasecolor,
                  line width=0.65pt,dash pattern=on 2.2pt off 1.5pt]
      \draw[clip] (-0.94,-0.01)
        .. controls (-0.92,-0.20) and (-0.42,-0.24) .. (-0.07,-0.20)
        .. controls (0.29,-0.16) and (0.88,-0.24) .. (0.95,0.01)
        .. controls (1.00,0.20) and (0.54,0.24) .. (0.12,0.21)
        .. controls (-0.31,0.17) and (-0.92,0.24) .. cycle;
      \foreach \i in {-7,...,7}{
        \draw[solid,\phasecolor!58,line width=0.4pt] ({0.16*\i-0.3},-0.3) -- ++(0.6,0.6);
      }
    \end{scope}
  \end{scope}
}
\draw[black!65,line width=0.5pt,-{Latex[length=1.8mm]}]
  (0,-3.33) -- (0,3.40) node[left] {$Y$};
\foreach \direction/\phasecolor in {1/Burgundy,-1/DeepTeal}{
  \draw[\phasecolor,line width=1.1pt] (0,2*\direction) -- (0,3.14*\direction);
  \fill[\phasecolor] (0,2*\direction) circle (1.7pt);
}
\foreach \h in {-1,0,1}{
  \draw[black!65] (-0.07,\h) -- (0.07,\h);
}
\foreach \h in {1,2}{
  \node[left] at (-0.06,\h) {$\h$};
}
\node[right] at (0.06,-1) {$-1$};
\draw[guide] (0.32,-2) -- (0.96,-2) node[right,black] {$-2$};
\node[right] at (0.06,0) {$0$};
\node[DeepTeal,left] at (-0.86,-2.94) {$V_-$};
\node[DeepTeal,left] at (-3.46,-1) {$W_-$};
\node[Burgundy,right] at (3.46,1) {$V_+$};
\node[Burgundy,right] at (0.86,2.94) {$W_+$};
\draw[DeepTeal,support ball] (0,-2) circle[radius=0.28cm];
\fill (0,-2) circle (1.8pt);
\draw[Burgundy,support ball] (0.34,2.55) circle[radius=0.30cm];
\draw[Burgundy,fill=white,line width=0.9pt] (0.34,2.55) circle (1.9pt);
\draw[DeepTeal,comparison] (-0.22,-2.08) .. controls (-1.24,-2.01) and (-2.72,-1.77) .. (-3.05,-1.02);
\draw[DeepTeal,comparison] (-0.15,-1.96) .. controls (-1.06,-1.85) and (-2.12,-1.59) .. (-2.43,-0.97);
\draw[DeepTeal,comparison] (-0.07,-1.81) .. controls (-0.74,-1.67) and (-1.49,-1.40) .. (-1.84,-0.94);
\draw[Burgundy,comparison] (1.84,0.94) .. controls (1.56,1.57) and (0.98,2.06) .. (0.32,2.37);
\draw[Burgundy,comparison] (2.43,0.97) .. controls (2.17,1.78) and (1.31,2.29) .. (0.46,2.46);
\draw[Burgundy,comparison] (3.05,1.02) .. controls (2.75,1.98) and (1.53,2.48) .. (0.48,2.66);
\end{tikzpicture}
\caption{The four open sets of~\Cref{testing_regions}. The arrows represent admissible paths from $V_-$ to $W_-$ and from $V_+$ to $W_+$. The two balls are obtained from those in~\Cref{fig_phases} by left translation by $\exp(-2Y)$, and are therefore centered at $\exp(-2Y)$ and $\exp(-2Y)\ast x'_+$.}
\label{fig_testing_regions}
\end{figure}

We now construct the two regions in~\Cref{fig_phases} and the admissible paths needed to apply~\Cref{exact_comparison}. The same construction will allow us to use~\Cref{transport} to estimate how much the density gap can decrease under a change of scales. Let $F$ be as in~\Cref{tangent_condition}, with $\nu_E(p)=Y$. Recall that the complementary phase has a support point $x_+$ at positive height. Since $\delta_r(F)$ is again a tangent of $E$ at $p$ (see~\Cref{sec_tangents}) and $y(\delta_r(x_+))=r\,y(x_+)$, we may assume that $y(x_+)\ge4$. As the height increases along admissible paths, we wish to place the two regions between the heights of $e$ and $x_+$. We can choose them around heights $1$ and $3$, respectively, as in~\Cref{fig_phases}. For the subsequent comparison at different scales, however, it will be convenient to have the two regions on opposite sides of $\Pi$. To this end, we apply $L_{\exp(-2Y)}$ to the entire configuration. The two regions now lie around heights $-1$ and $1$, respectively, while the two support points have heights
\begin{equation*}
 y(\exp(-2Y))=-2,\qquad y(\exp(-2Y)\ast x_+)=y(x_+)-2\ge2.
\end{equation*}
Observe that this translation preserves both the constant horizontal inner normal and the admissibility of horizontal paths. By~\Cref{collapse}, $\Delta_t$ fixes $\exp(-2Y)$ and
\begin{equation*}
 \Delta_t\big(\exp(-2Y)\ast x_+\big)\longrightarrow\exp\big((y(x_+)-2)Y\big)
 \qquad\text{as }t\downarrow0.
\end{equation*}
Recall that, in the first application of~\Cref{exact_comparison}, we wish to join a ball centered at the lower point to the lower region, whereas in the second we wish to join the upper region to a ball centered at the upper point. For the first comparison, it would therefore suffice to consider a neighborhood of $\exp(-2Y)$. However, when comparing averages at different scales in~\Cref{propagate}, we will apply an anisotropic dilation which brings both regions close to the $Y$-axis, moving the lower one below height $-2$ and the upper one above height $2$. It is therefore convenient to consider neighborhoods of the two half-lines illustrated in~\Cref{fig_testing_regions}.

\begin{lemma}\label{testing_regions}
There exist nonempty open sets $V_-,W_-,V_+,W_+\subseteq\G$ such that every point of $V_\pm$ can be joined to every point of $W_\pm$ by an admissible path. The sets $W_-$ and $V_+$ are bounded and satisfy
\begin{equation}\label{testing_heights}
 W_-\subseteq\left\{-\frac54<y<-\frac34\right\},\qquad
 V_+\subseteq\left\{\frac34<y<\frac54\right\}.
\end{equation}
Moreover,
\begin{equation*}
 \{\exp(-hY):h\ge2\}\subseteq V_-,\qquad \{\exp(hY):h\ge2\}\subseteq W_+.
\end{equation*}
\end{lemma}

\begin{proof}
Let $\mathcal C$ be the set of endpoints of admissible paths starting at $e$. By the very definition of an admissible path, $\mathcal C$ is the \emph{semigroup} generated by
\begin{equation*}
 \{\exp(tZ):t\ge0,\ Z\in\Gamma_1\}.
\end{equation*}
Since left translations preserve admissibility, for every $p,q\in\G$ we have
\begin{equation}\label{admissible_endpoints}
 \text{there exists an admissible path from $p$ to $q$}
 \quad\Longleftrightarrow\quad p^{-1}\ast q\in\mathcal C.
\end{equation}
To allow both endpoints of an admissible path to vary, we first show that $\mathcal C$ has nonempty interior. Since $\Gamma_1$ contains $Y$ and $Y+X_\ell$ for every $\ell=1,\ldots,m-1$, it spans $V_1$. Consequently, by the stratification of $\g$, the cone of nonnegative multiples of the elements of $\Gamma_1$ generates $\g$ as a Lie algebra. It follows from~\cite[Proposition~2.26]{BLD} that $\mathcal C$ has nonempty interior. Since $\mathcal C\subseteq\{y\ge0\}$, every interior point of $\mathcal C$ has positive height. Moreover, for every $r>0$, we have $\delta_r(\mathcal C)=\mathcal C$, since
\begin{equation*}
 \delta_r(\exp(tZ))=\exp(rtZ)
 \qquad\text{for every }t\ge0\text{ and every }Z\in\Gamma_1.
\end{equation*}
Recalling that $y(\delta_r(g))=r\,y(g)$ for every $g\in\G$, we may therefore fix a point $w$ in the interior of $\mathcal C$ such that $y(w)=1$. Let $\mathcal W$ be an open neighborhood of $w$ with compact closure contained in the interior of $\mathcal C$, so small that $3/4<y(g)<5/4$ for every $g\in\overline{\mathcal W}$. In order to construct $W_-$ and $V_+$, we first consider a necessary condition for the conclusion of the lemma to hold. Since $V_-$ and $W_+$ must contain $\exp(-2Y)$ and $\exp(2Y)$, respectively, we must be able to join $\exp(-2Y)$ to every point of $W_-$, and every point of $V_+$ to $\exp(2Y)$ by admissible paths. By~\Cref{admissible_endpoints}, this amounts to requiring that
\begin{equation*}
 \exp(2Y)\ast q\in\mathcal C\quad\text{for every }q\in W_-,
 \qquad
 p^{-1}\ast\exp(2Y)\in\mathcal C\quad\text{for every }p\in V_+.
\end{equation*}
To allow the endpoints of the two half-lines to vary in suitable neighborhoods, we require both displacements to belong to $\mathcal W$, and set
\begin{equation*}
 W_-=\exp(-2Y)\ast\mathcal W,\qquad
 V_+=\exp(2Y)\ast\mathcal W^{-1}.
\end{equation*}
The height bounds in~\Cref{testing_heights} follow from the additivity of $y$. Since $\overline{\mathcal W}$ is compact and contained in the interior of $\mathcal C$, by continuity of the map $(p,q)\mapsto p^{-1}\ast q$, we can choose open neighborhoods $U_-$ and $U_+$ of $\exp(-2Y)$ and $\exp(2Y)$, respectively, such that
\begin{equation*}
 p^{-1}\ast q\in\mathcal C\qquad\text{for every }(p,q)\in (U_-\times W_-)\cup(V_+\times U_+).
\end{equation*}
By~\Cref{admissible_endpoints}, every such pair of points can be joined by an admissible path from $p$ to $q$. We now set
\begin{equation*}
 V_-=\bigcup_{t\ge0}U_-\ast\exp(-tY),\qquad
 W_+=\bigcup_{t\ge0}U_+\ast\exp(tY).
\end{equation*}
Clearly, $V_-$ and $W_+$ are open neighborhoods of the two half-lines. Since $Y\in\Gamma_1$, every point of $V_-$ can be joined to a point of $U_-$ by following an integral curve of $Y$. Similarly, every point of $W_+$ can be reached from a point of $U_+$. The conclusion follows by concatenating the corresponding admissible paths.
\end{proof}
We fix the four open sets given by~\Cref{testing_regions}, and refer to $W_-$ and $V_+$ as the lower and upper \emph{testing regions}, respectively. We also fix two probability densities
\begin{equation*}
 \rho_-\in C_c^\infty(W_-),\qquad \rho_+\in C_c^\infty(V_+).
\end{equation*}
With these choices, we define the \emph{density gap} of $f\in L^\infty(\G)$ by
\begin{equation}\label{endpoints}
 \mathcal G(f)=\int_{W_-}f\rho_-\dd g-\int_{V_+}f\rho_+\dd g.
\end{equation}
By~\Cref{testing_heights}, we have $\mathcal G(f)\le0$ whenever $f$ is a nondecreasing function of the height. In particular,
\begin{equation*}
 \mathcal G(\ind_{H_Y})=-1.
\end{equation*}
On the other hand, if $f$ is equal to one almost everywhere in $W_-$ and to zero almost everywhere in $V_+$, then $\mathcal G(f)=1$. We now exploit the admissible paths provided by~\Cref{testing_regions} to show that, for a set with constant horizontal inner normal $Y$, suitable assumptions on the position of two support points, one for each phase, suffice to obtain this configuration after a tangential dilation (see~\Cref{fig_testing_regions}). Since the translation described above preserves the constant horizontal inner normal, although the translated set need no longer be a tangent of $E$ at $p$, we formulate the following result for arbitrary sets with constant horizontal inner normal $Y$.

\begin{lemma}\label{detect}
Let $F\subseteq\G$ be a set of locally finite horizontal perimeter with constant horizontal inner normal $Y$. Suppose that there exist
\begin{equation*}
 x_-\in\spt(\ind_F\dd g),\qquad x_+\in\spt(\ind_{F^c}\dd g)
\end{equation*}
such that
\begin{equation*}
 y(x_-)\le-2,\qquad y(x_+)\ge2.
\end{equation*}
Then, for every sufficiently large $A$, we have
\begin{equation*}
 W_-\subseteq\Delta_{1/A}(F),\qquad V_+\subseteq\Delta_{1/A}(F^c),
\end{equation*}
up to Haar-null sets. In particular,
\begin{equation}\label{tangent_test}
 \mathcal G(\ind_F\circ\Delta_A)=1.
\end{equation}
\end{lemma}

\begin{proof}
For every $A\ge1$, set
\begin{equation*}
 f=\ind_{\Delta_{1/A}(F)}=\ind_F\circ\Delta_A.
\end{equation*}
As observed in~\Cref{sec_anisotropic_balls}, $\Delta_{1/A}(F)$ has constant horizontal inner normal $Y$, so that $f$ satisfies~\Cref{exact_conditions}. Moreover,
\begin{equation*}
 \Delta_{1/A}(x_-)\in\spt(f\dd g),\qquad \Delta_{1/A}(x_+)\in\spt((1-f)\dd g).
\end{equation*}
By~\Cref{collapse}, we have
\begin{equation*}
 \Delta_{1/A}(x_\pm)\longrightarrow\exp\big(y(x_\pm)Y\big)
 \qquad\text{as }A\to\infty.
\end{equation*}
Since $y(x_-)\le-2$ and $y(x_+)\ge2$, by~\Cref{testing_regions} we can choose two open balls $B_-\subseteq V_-$ and $B_+\subseteq W_+$ centered at $\exp(y(x_-)Y)$ and $\exp(y(x_+)Y)$, respectively. Hence, for every sufficiently large $A$, we have
\begin{equation*}
 \Delta_{1/A}(x_-)\in B_-,\qquad \Delta_{1/A}(x_+)\in B_+.
\end{equation*}
By~\Cref{testing_regions}, every point of $B_-$ can be joined to every point of $W_-$, and every point of $V_+$ to every point of $B_+$, by an admissible path. Thus, recalling the support conditions and applying~\Cref{exact_comparison}, we obtain
\begin{equation*}
 1=\operatorname*{ess\,sup}_{B_-}f\le\operatorname*{ess\,inf}_{W_-}f,\qquad \operatorname*{ess\,sup}_{V_+}f\le\operatorname*{ess\,inf}_{B_+}f=0.
\end{equation*}
Hence $f=1$ almost everywhere in $W_-$ and $f=0$ almost everywhere in $V_+$, which proves the desired inclusions. Finally,~\Cref{tangent_test} follows from~\Cref{endpoints}.
\end{proof}
We now return to the set $E$. Recalling the construction in~\Cref{sec_anisotropic_balls}, we associate with the anisotropic ball $\mathcal B_R(q,\nu;a,b)$ the density gap
\begin{equation*}
 \mathcal G\big(\pE(q\ast\Lambda_{\nu,a,b}(\cdot))\big).
\end{equation*}
We wish to estimate how much this quantity can decrease when we increase the tangential scale and decrease the normal one, keeping the center fixed and allowing a small change in direction. More precisely, we shall pass from
\begin{equation*}
 \mathcal B_R(q,\nu;a,b)\qquad\text{to}\qquad \mathcal B_R(q,\nu';Ma,b/4),
\end{equation*}
where $M>1$. The reason for changing the two scales in opposite directions will become clearer in~\Cref{sec_packing,sec_sum}. Suppose first that $\nu'=\nu$. As in~\Cref{sec_anisotropic_balls}, the map
\begin{equation*}
 x\longmapsto\Lambda_{\nu,Ma,b/4}^{-1}(q^{-1}\ast x)
\end{equation*}
sends $\mathcal B_R(q,\nu;Ma,b/4)$ onto $B_R$ and $\mathcal B_R(q,\nu;a,b)$ onto $\Psi_M(B_R)$, where
\begin{equation*}
 \Psi_M=\Lambda_{\nu,Ma,b/4}^{-1}\circ\Lambda_{\nu,a,b}
 =D_{Ma,b/4}^{-1}\circ D_{a,b}=D_{1/M,4}.
\end{equation*}
In particular, $\Psi_M$ depends only on $M$. In view of~\Cref{testing_regions}, we have chosen $b/4$ as the new normal scale so that $\Psi_M$ sends $W_-$ strictly below height $-2$ and $V_+$ strictly above height $2$. Indeed, since $y(\Psi_M(g))=4y(g)$ for every $g\in\G$, by~\Cref{testing_heights} we obtain
\begin{equation*}
 \Psi_M(W_-)\subseteq\{-5<y<-3\},\qquad \Psi_M(V_+)\subseteq\{3<y<5\}.
\end{equation*}
By~\Cref{collapse}, as $M\to\infty$, the two images approach the segments of the $Y$-axis at heights in $[-5,-3]$ and $[3,5]$, respectively. Since these segments are compact subsets of $V_-$ and $W_+$, respectively, for every sufficiently large $M$ we have
\begin{equation*}
 \Psi_M(W_-)\subseteq V_-,\qquad \Psi_M(V_+)\subseteq W_+.
\end{equation*}
Hence, by~\Cref{testing_regions}, every point of $\Psi_M(W_-)$ can be joined to every point of $W_-$, and every point of $V_+$ to every point of $\Psi_M(V_+)$, by an admissible path. Suppose now that we also change the direction from $\nu$ to $\nu'$. We can first change the direction while keeping the scales $a,b$ fixed, as in~\Cref{sec_anisotropic_balls}, and then change the scales while keeping the new direction $\nu'$ fixed. Indeed, recalling that
\begin{equation*}
 S=\Lambda_{\nu',a,b}^{-1}\circ\Lambda_{\nu,a,b},
\end{equation*}
we have
\begin{equation*}
 \Lambda_{\nu',Ma,b/4}^{-1}\circ\Lambda_{\nu,a,b}
 =\Lambda_{\nu',Ma,b/4}^{-1}\circ\Lambda_{\nu',a,b}\circ S
 =\Psi_M\circ S.
\end{equation*}
By~\Cref{frame_change}, $S$ is close to $\mathcal O_Y$ provided that $\frac ab|\nu-\nu'|$ is sufficiently small. Every element of $\mathcal O_Y$ preserves the height. We shall exploit this fact in the proof of~\Cref{propagate} to show that, for every sufficiently large $M$, the map $\Psi_M\circ S$ sends the supports of $\rho_-$ and $\rho_+$ into $V_-$ and $W_+$, respectively. Denote by $f$ and $f'$ the rescalings of $\pE$ at the original and the new scales, respectively. More precisely, for every $g\in\G$, we set
\begin{equation*}
 f(g)=\pE\big(q\ast\Lambda_{\nu,a,b}(g)\big),\qquad
 f'(g)=\pE\big(q\ast\Lambda_{\nu',Ma,b/4}(g)\big).
\end{equation*}
It follows that
\begin{equation*}
 f=f'\circ\Psi_M\circ S.
\end{equation*}
The following lemma, applied to $f'$, shows that any decrease in the density gap from $\mathcal G(f)$ to $\mathcal G(f')$ is controlled by the defect $\mathcal D_N(f')$ at the new scales.

\begin{lemma}\label{propagate}
There exist $R>2$, $M_0>1$ and a compact neighborhood $\mathcal U$ of $\mathcal O_Y$ in the group of graded automorphisms of $\G$ with the following property. For every $M\ge M_0$ there exists a constant $C_M>0$ such that
\begin{equation*}
 \mathcal G(f\circ\Psi_M\circ S)\le \mathcal G(f)+C_M\mathcal D_N(f)
\end{equation*}
for every $S\in\mathcal U$, every $N\ge R$ and every $f\in L^\infty(\G)$. Moreover, the ball $B_{R/2}$ contains the supports of $\rho_-$ and $\rho_+$.
\end{lemma}

\begin{proof}
We shall apply~\Cref{transport} to compare the weighted averages of $f$ and $f\circ\Psi_M\circ S$ over each of the two testing regions. Since $\spt\rho_-\subseteq W_-$ and $\spt\rho_+\subseteq V_+$, \Cref{testing_regions} ensures the existence of the required admissible paths provided that
\begin{equation}\label{testing_inclusions}
 (\Psi_M\circ S)(\spt\rho_-)\subseteq V_-,\qquad
 (\Psi_M\circ S)(\spt\rho_+)\subseteq W_+.
\end{equation}
The map $(S,g)\mapsto y(S(g))-y(g)$ is continuous and vanishes on the compact set
\begin{equation*}
 \mathcal O_Y\times\big(\spt\rho_-\cup\spt\rho_+\big).
\end{equation*}
We can therefore choose a compact neighborhood $\mathcal U$ of $\mathcal O_Y$ such that
\begin{equation*}
 |y(S(g))-y(g)|<\frac14
\end{equation*}
for every $S\in\mathcal U$ and every $g\in\spt\rho_-\cup\spt\rho_+$. Recalling~\Cref{testing_heights}, we obtain
\begin{equation*}
 4y(S(g))<-2\quad\text{for every }g\in\spt\rho_-,
 \qquad
 4y(S(g))>2\quad\text{for every }g\in\spt\rho_+.
\end{equation*}
By~\Cref{collapse}, we have
\begin{equation*}
 (\Psi_M\circ S)(g)\longrightarrow\exp\big(4y(S(g))Y\big)
 \qquad\text{as }M\to\infty,
\end{equation*}
uniformly for $S\in\mathcal U$ and $g\in\spt\rho_-\cup\spt\rho_+$, since the points $S(g)$ range over a compact set. By the preceding height bounds and~\Cref{testing_regions}, the limits corresponding to the two supports lie in compact subsets of $V_-$ and $W_+$, respectively. Since both sets are open, there exists $M_0>1$ such that~\Cref{testing_inclusions} holds for every $M\ge M_0$ and every $S\in\mathcal U$. In order to apply~\Cref{transport} with $r=R/4$, we choose $R\ge4$ sufficiently large that $B_{R/4}$ contains the supports of $\rho_-$ and $\rho_+$ and their images under $\Psi_M\circ S$, for every $M\ge M_0$ and every $S\in\mathcal U$. Such a choice is possible since $\|\Psi_M\|\le4$ for every $M\ge M_0$ and $\mathcal U$ is compact. Fix $M\ge M_0$ and, for every $S\in\mathcal U$, set
\begin{equation*}
 \widetilde\rho_\pm=\frac{\rho_\pm\circ S^{-1}\circ\Psi_M^{-1}}{J_{1/M,4}\,|\det S|}.
\end{equation*}
By the change of variables $h=(\Psi_M\circ S)(g)$, for every $f\in L^\infty(\G)$ we have
\begin{equation*}
 \int_{W_-}(f\circ\Psi_M\circ S)\rho_-\dd g=\int_{\G}f\widetilde\rho_-\dd h,\qquad \int_{V_+}(f\circ\Psi_M\circ S)\rho_+\dd g=\int_{\G}f\widetilde\rho_+\dd h.
\end{equation*}
In particular, $\widetilde\rho_-$ and $\widetilde\rho_+$ are probability densities belonging to $C_c^\infty(B_{R/4})$. Moreover, by compactness of $\mathcal U$, their $C^1$ norms are uniformly bounded as $S$ varies in $\mathcal U$. In view of~\Cref{testing_inclusions} and~\Cref{testing_regions}, we can apply~\Cref{transport} with $r=R/4$ first to the pair $(\widetilde\rho_-,\rho_-)$, and then to the pair $(\rho_+,\widetilde\rho_+)$. Adding the resulting inequalities and recalling~\Cref{endpoints}, for every $N\ge R$ we obtain
\begin{equation*}
 \mathcal G(f\circ\Psi_M\circ S)\le \mathcal G(f)+C_M\mathcal D_N(f),
\end{equation*}
as desired.
\end{proof}
Throughout the rest of the paper, we fix $R$ and $M_0$ as in~\Cref{propagate}. In~\Cref{sec_packing,sec_sum}, we shall compare families of anisotropic balls whose directions may vary with the center and the scales. We will therefore need to quantify how close $\nu$ and $\nu'$ must be to ensure that $S$ belongs to the neighborhood $\mathcal U$ given by~\Cref{propagate}, and that both $S$ and $S^{-1}$ have uniformly bounded Lipschitz constants. Since every element of $\mathcal O_Y$ is an isometry of $\G$, shrinking $\mathcal U$ if necessary, we may assume that
\begin{equation*}
 \operatorname{Lip}(S)\le2,\qquad \operatorname{Lip}(S^{-1})\le2
 \qquad\text{for every }S\in\mathcal U.
\end{equation*}
By compactness of $\mathcal O_Y$, we can fix $0<\varepsilon<1$ so that every graded automorphism at distance at most $2\varepsilon$ from $\mathcal O_Y$ belongs to $\mathcal U$. In particular, by~\Cref{frame_change}, we have
\begin{equation}\label{admissible_frame_change}
 \Lambda_{\nu',a,b}^{-1}\circ\Lambda_{\nu,a,b}\in\mathcal U
 \qquad\text{whenever}\qquad
 |\nu-\nu'|\le2\varepsilon\frac ba.
\end{equation}
Consider again the rescalings $f$ and $f'$ of $\pE$ at the original and the new scales, respectively, with $M\ge M_0$ and $S\in\mathcal U$. If $f'$ satisfies~\Cref{exact_conditions}, its defect vanishes, and~\Cref{propagate} yields
\begin{equation*}
 \mathcal G(f)=\mathcal G(f'\circ\Psi_M\circ S)\le\mathcal G(f').
\end{equation*}
Thus, the density gap cannot decrease under the change of scales. Since~\Cref{exact_conditions} is preserved under left translations and tangential dilations, the same comparison applies to the corresponding rescalings of any function satisfying~\Cref{exact_conditions}. In~\Cref{sec_packing}, we will exploit this observation to show that a lower bound for the density gap persists throughout a whole interval of tangential scales (see~\Cref{persistence}). In~\Cref{sec_sum}, we will return to the rescalings of $\pE$, for which the defect need not vanish. In this case, \Cref{propagate} allows us to control any decrease in the density gap by the defect at the new scales.

\section{A packing estimate for anisotropic balls}\label{sec_packing}

\begin{figure}[H]
\centering
\begin{tikzpicture}[
  font=\small, line cap=round,
  original/.style={draw=DeepTeal,fill=DeepTeal,fill opacity=0.12,line width=0.85pt},
  enlarged/.style={draw=Burgundy,fill=Burgundy,fill opacity=0.075,line width=0.70pt},
  guide/.style={draw=black!48,line width=0.5pt,dash pattern=on 2pt off 2pt},
  leader/.style={line width=0.5pt,preaction={draw=white,line width=1.5pt}}
]
\foreach \cx in {-2.16,0,2.16}{
  \draw[guide] (\cx,0.43) -- (\cx,-0.8825);
  \path[original] (\cx,1.18) ellipse [x radius=0.90,y radius=0.75];
}
\foreach \cx in {-2.16,2.16}{
  \path[enlarged] (\cx,-1.07) ellipse [x radius=1.80,y radius=0.1875];
}
\path[enlarged,line width=1.15pt] (0,-1.07) ellipse [x radius=1.80,y radius=0.1875];
\foreach \cx in {-2.16,0,2.16}{
  \fill (\cx,1.18) circle (1.55pt);
  \fill (\cx,-1.07) circle (1.55pt);
}
\node[below=1pt] at (0,1.18) {$q_0$};
\node[below=1pt] at (2.16,1.18) {$q$};
\node[below=2pt] at (0,-1.2575) {$q_0$};
\node[below=2pt] at (2.16,-1.2575) {$q$};
\node[DeepTeal] at (0,2.30) {$\mathcal B_R(q_0,Y;a,b)$};
\node[Burgundy] at (0,-2.1175) {$\mathcal B_R(q_0,Y;Ma,b/4)$};
\draw[black!70,line width=0.7pt,-{Latex[length=2.2mm]}]
  (3.72,0) -- (6.53,0) node[midway,above=2pt] {$\Lambda_{Y,Ma,b/4}^{-1}\circ L_{q_0^{-1}}$};
\begin{scope}[shift={(8.55,0)}]
  \foreach \cx in {-0.84,0.84}{
    \path[enlarged] (\cx,0) circle (0.70);
  }
  \path[enlarged,line width=1.15pt] (0,0) circle (0.70);
  \foreach \cx in {-0.84,0,0.84}{
    \path[original] (\cx,0) ellipse [x radius=0.35,y radius=2.80];
    \fill (\cx,0) circle (1.55pt);
  }
  \draw[draw=black!58,line width=0.55pt,dash pattern=on 2.6pt off 2pt] (0,0) circle (1.40);
  \node[below=1pt] at (0,0) {$e$};
  \node[below=1pt] at (0.84,0) {$h$};
  \draw[leader,black!65] (150:1.40) -- (-1.94,1.36) node[left] {$B_{2R}$};
  \draw[leader,Burgundy] (-0.42,-0.56) -- (-1.47,-1.53) node[left] {$B_R$};
  \draw[leader,Burgundy] (1.26,-0.56) -- (1.94,-1.36) node[below] {$B(h,R)$};
  \draw[leader,DeepTeal] (1.12,1.68) -- (2.24,2.06) node[above] {$h\ast\Psi_M(B_R)$};
\end{scope}
\end{tikzpicture}
\caption{On the left, the upper row shows the original balls of scales $a,b$ and the lower row the new balls of scales $Ma,b/4$. The dashed lines indicate pairs of balls with the same center. On the right, after mapping the new ball centered at $q_0$ onto $B_R$, the original balls appear as vertical ellipses and the new ones as disks. The dashed circle represents $B_{2R}$, which contains all the transformed centers. We have taken $a>b$, with common direction $Y$ and centers on the $X_1$-axis. }
\label{fig_packing_normalization}
\end{figure}
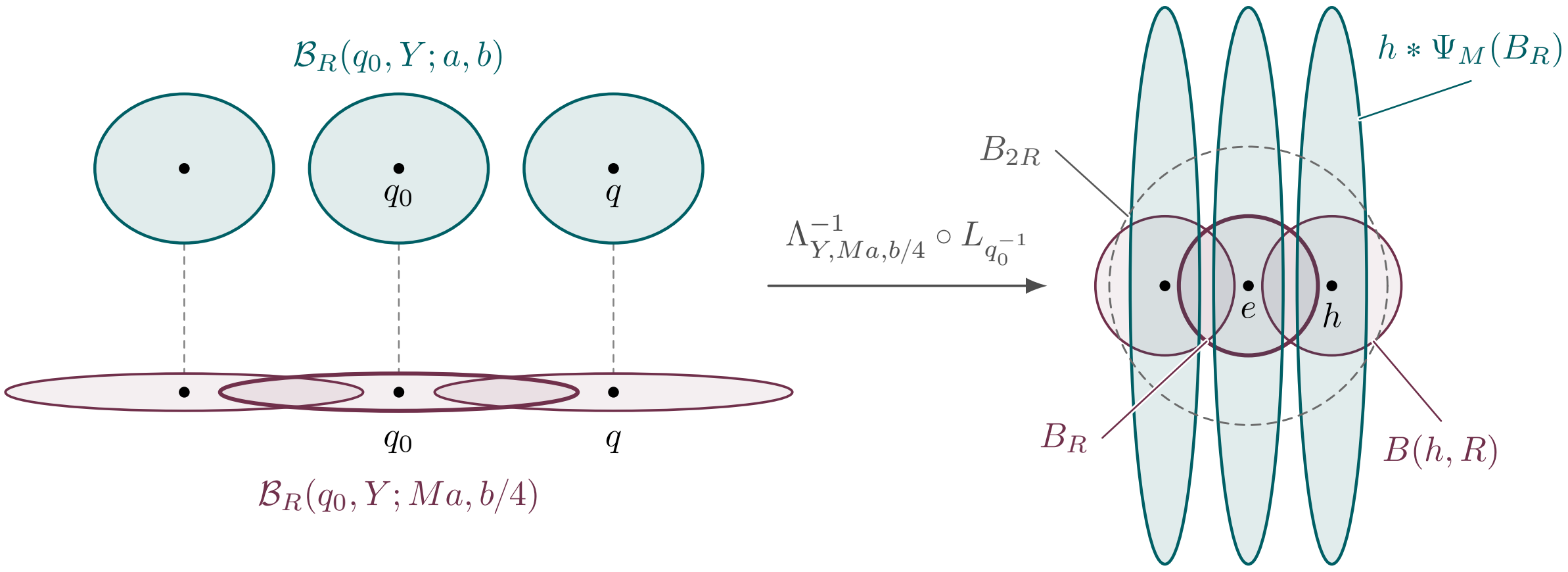

In~\Cref{propagate}, we estimated how much the density gap can decrease when we change the scales of a single anisotropic ball. We now consider a finite family of pairwise disjoint anisotropic balls of radius $R$ and scales $a,b$, with $a\ge b>0$, possibly having different directions. For $M\ge M_0$, we replace each ball by one with the same center and radius, scales $Ma,b/4$ and possibly a different direction. Since we have enlarged the tangential scale, the new balls may overlap. In~\Cref{sec_sum}, we will need to partition the new family into subfamilies of pairwise disjoint balls. As we shall see in~\Cref{sec_weight_comparison}, if each new ball meets at most $D$ members of the family, including itself, then such a partition exists with at most $D$ subfamilies. We are thus led to estimate how many new balls can meet a given one. Fix one of the new balls, say $\mathcal B_R(q_0,\nu'_0;Ma,b/4)$, and suppose that exactly $k$ new balls meet it. Consider the corresponding $k$ original balls. Recall that these balls are pairwise disjoint. Since left translations and rotations preserve Haar measure, each of them has volume $J_{a,b}|B_R|$, independently of its center and direction. Consequently, the volume of their union is precisely
\begin{equation*}
 kJ_{a,b}|B_R|.
\end{equation*}
Thus, estimating the number of new balls meeting the fixed one amounts to estimating the volume of the union of the corresponding original balls. To this aim, we apply to both families the map
\begin{equation*}
 x\longmapsto\Lambda_{\nu'_0,Ma,b/4}^{-1}(q_0^{-1}\ast x),
\end{equation*}
which sends $\mathcal B_R(q_0,\nu'_0;Ma,b/4)$ onto $B_R$. For each of these $k$ centers $q$, we denote by $h$ its image under this map. We shall first show that the transformed centers $h$ remain in a fixed bounded region, independently of $M$. To this end, we exploit the fact that the corresponding new balls meet the fixed one. Suppose first that all the balls in both families have direction $\nu'_0$. By the definition of $\Psi_M$, we have
\begin{equation*}
 \mathcal B_R(q,\nu'_0;a,b)\longmapsto h\ast\Psi_M(B_R),\qquad
 \mathcal B_R(q,\nu'_0;Ma,b/4)\longmapsto B(h,R).
\end{equation*}
Since the new ball centered at $q$ meets the fixed one, their images $B(h,R)$ and $B_R$ also intersect, whence $h\in B_{2R}$ (see~\Cref{fig_packing_normalization}).
We now return to the general case, in which the directions may vary from one ball to another, as well as when passing from the original scales to the new ones. Denote by $\nu$ and $\nu'$ the original and the new direction at $q$, respectively. Since $\nu'$ may differ from $\nu'_0$, the image of the new ball centered at $q$ need no longer coincide with $B(h,R)$. However, in~\Cref{sec_sum}, we will choose the new directions so that
\begin{equation*}
 \operatorname{Lip}\big(\Lambda_{\nu'_0,Ma,b/4}^{-1}\circ\Lambda_{\nu',Ma,b/4}\big)\le2
\end{equation*}
(see~\Cref{relative_frames}). Consequently, the image of $\mathcal B_R(q,\nu';Ma,b/4)$ is contained in $B(h,2R)$. Since this image meets $B_R$, we conclude that $h\in B_{3R}$. We now turn to the images of the original balls, whose disjointness will allow us to estimate $k$. As in the discussion preceding~\Cref{propagate}, we account for the difference between the directions $\nu$ and $\nu'_0$ by setting
\begin{equation}\label{packing_change_of_direction}
 S_h=\Lambda_{\nu'_0,a,b}^{-1}\circ\Lambda_{\nu,a,b}.
\end{equation}
Then
\begin{equation*}
 \Lambda_{\nu'_0,Ma,b/4}^{-1}\circ\Lambda_{\nu,a,b}=\Psi_M\circ S_h.
\end{equation*}
In~\Cref{sec_sum}, we will choose the new directions so that, in addition to the preceding Lipschitz estimate, we have $S_h\in\mathcal U$ (see~\Cref{relative_frames}). Denote by $\mathcal P\subseteq B_{3R}$ the set of transformed centers. For every $h\in\mathcal P$, the corresponding original ball is mapped onto
\begin{equation*}
 h\ast(\Psi_M\circ S_h)(B_R).
\end{equation*}
These images are pairwise disjoint. Moreover, since $\|\Psi_M\|\le4$, $\operatorname{Lip}(S_h)\le2$ and $h\in B_{3R}$, we have
\begin{equation*}
 h\ast(\Psi_M\circ S_h)(B_R)\subseteq B(h,8R)\subseteq B_{11R}.
\end{equation*}
Since $|\det S_h|=1$, each of these images has volume $J_{1/M,4}|B_R|$. Therefore,
\begin{equation*}
 J_{1/M,4}\Card(\mathcal P)\le\frac{|B_{11R}|}{|B_R|}=11^Q.
\end{equation*}
Since $\Card(\mathcal P)=k$ and $D_{a,b}=D_{Ma,b/4}\circ\Psi_M$, we have
\begin{equation*}
 J_{1/M,4}\Card(\mathcal P)
 =\frac{kJ_{a,b}|B_R|}{J_{Ma,b/4}|B_R|}.
\end{equation*}
Thus, the quantity we have estimated is the ratio between the volume of the union of the $k$ original balls and that of the new ball $\mathcal B_R(q_0,\nu'_0;Ma,b/4)$. Although we will also exploit this elementary volume comparison argument in~\Cref{sec_weight_comparison} (see~\Cref{overlap_bounds}), a uniform bound on this ratio will not suffice for the summability argument. Indeed, the change of scales introduces an additional factor growing with $M$, which we will need to compensate for. In~\Cref{pack}, which is the main result of this section, we shall show that, under two additional assumptions on the density gap and the defect, the above ratio can be bounded by a quantity tending to zero as $M\to\infty$. To motivate these assumptions, fix a set $E\subseteq\G$ of locally finite horizontal perimeter, and consider the rescalings of $\pE$ associated with the $k$ original balls, namely
\begin{equation*}
 f_q(g)=\pE\big(q\ast\Lambda_{\nu,a,b}(g)\big)
 \qquad\text{for every }g\in\G.
\end{equation*}
As we shall see in~\Cref{sec_end}, if~\Cref{tangent_condition} holds at some point $p\in\partial_{\hhh}^*E$, then~\Cref{detect} and the local $L^1$ convergence of the blow-ups allow us to find anisotropic balls at arbitrarily small scales near $p$ for which the density gap is arbitrarily close to one. We are therefore led to require that
\begin{equation*}
 \mathcal G(f_q)\ge\frac23
\end{equation*}
for each of the $k$ original balls. Here, any fixed threshold strictly between zero and one would work. Consider now the rescaling of $\pE$ associated with the new ball $\mathcal B_R(q_0,\nu'_0;Ma,b/4)$, namely
\begin{equation*}
 f'_{q_0}(g)=\pE\big(q_0\ast\Lambda_{\nu'_0,Ma,b/4}(g)\big)
 \qquad\text{for every }g\in\G.
\end{equation*}
Observe that all the functions $f_q$ can be expressed in terms of $f'_{q_0}$. Indeed, recalling that $h$ denotes the image of $q$ under the change of variables introduced above, and that $S_h$ is given by~\Cref{packing_change_of_direction}, we have
\begin{equation*}
 f_q(g)=f'_{q_0}\big(h\ast(\Psi_M\circ S_h)(g)\big)
 \qquad\text{for every }g\in\G.
\end{equation*}
We can therefore apply~\Cref{propagate} to the left translates $f'_{q_0}(h\ast\cdot)$. Since $h\in B_{3R}$, we have $h\ast B_R\subseteq B_{4R}$, whence, for every $N\ge4R$,
\begin{equation*}
 \mathcal D_R\big(f'_{q_0}(h\ast\cdot)\big)
 \le \mathcal D_N(f'_{q_0})
 \qquad\text{for every }h\in\mathcal P.
\end{equation*}
Thus, a single bound on the defect of $f'_{q_0}$ allows us to control the decrease of the density gap at all $k$ centers. This motivates our second assumption, namely that $\mathcal D_N(f'_{q_0})$ be sufficiently small. In our application of the following proposition, we will take $f=f'_{q_0}$ and the maps $S_h$ given by~\Cref{packing_change_of_direction}. The result holds more generally for arbitrary measurable functions $f\colon\G\to[0,1]$ and arbitrary families $(S_h)_{h\in\mathcal P}$ of elements of $\mathcal U$.

\begin{proposition}\label{pack}
Let $R$ and $M_0$ be as in~\Cref{propagate}, and let $\mathcal U$ be the neighborhood fixed at the end of~\Cref{sec_changes_of_scale}. For every sufficiently large $M\ge M_0$, there exists $N_M\ge R$ such that the following holds for every $N\ge N_M$. Let $\mathcal P\subseteq\overline B_{3R}$ be a finite set of centers and, for every $h\in\mathcal P$, let $S_h\in\mathcal U$. Suppose that the sets $h\ast(\Psi_M\circ S_h)(B_R)$, with $h\in\mathcal P$, are pairwise disjoint. If there exists a measurable function $f\colon\G\to[0,1]$ satisfying
\begin{equation*}
 \mathcal D_N(f)\le\frac1N,\qquad
 \mathcal G\big(f(h\ast(\Psi_M\circ S_h)(\cdot))\big)\ge\frac23
 \quad\text{for every }h\in\mathcal P,
\end{equation*}
then
\begin{equation}\label{center_volume}
 J_{1/M,4}\Card(\mathcal P)\le M^{-5/2}.
\end{equation}
\end{proposition}
The exponent $5/2$ in~\Cref{center_volume} can be replaced by any exponent strictly between two and three. The reason for choosing an exponent greater than two is that, as we shall see in~\Cref{sec_sum}, the change of scales introduces an additional factor $4M^2$ in the summability argument (see~\Cref{cost_ratio,new_weights}). With our choice of exponent,~\Cref{center_volume} gives
\begin{equation*}
 4M^2J_{1/M,4}\Card(\mathcal P)
 \le\frac4{\sqrt M}.
\end{equation*}
By choosing $M$ sufficiently large, we can therefore make this quantity smaller than $1/2$, as required in the recursive estimate~\Cref{density_decay}. We shall first prove the packing estimate under the stronger assumption that $f$ satisfies~\Cref{exact_conditions} on the whole group. The general case will then follow by a compactness argument. Under this stronger assumption, the defect of $f$ and of all its left translates vanishes. Hence, by~\Cref{propagate} and the lower bound on the density gap, we have
\begin{equation}\label{packing_gap_lower_bound}
 \mathcal G\big(f(h\ast\cdot)\big)
 \ge \mathcal G\big(f(h\ast(\Psi_M\circ S_h)(\cdot))\big)
 \ge\frac23\qquad\text{for every }h\in\mathcal P.
\end{equation}
Suppose now that $f$ depends only on the height $y$. Since $Yf\ge0$, $f$ agrees almost everywhere with a nondecreasing function of the height, and the same holds for each of its left translates. Thus, as observed after~\Cref{endpoints}, we have
\begin{equation}\label{height_gap_upper_bound}
 \mathcal G\big(f(h\ast\cdot)\big)\le0\qquad\text{for every }h\in\G.
\end{equation}
Comparing~\Cref{packing_gap_lower_bound} with~\Cref{height_gap_upper_bound}, we conclude that $\mathcal P$ must be empty. The idea is to exploit a descending induction argument to pass from invariance in all directions tangent to the level sets of $y$ to invariance in the \emph{horizontal} ones alone, as in~\Cref{exact_conditions}. At each step, allowing $f$ to vary in additional directions introduces an error term that contributes to the quantitative bound in~\Cref{center_volume}.

\subsection{The density gap at intermediate tangential scales}

In~\Cref{pack}, the maps $S_h$ may vary from one center to another. For the inductive argument in~\Cref{sec_packing_proof}, it is convenient to replace the sets $h\ast(\Psi_M\circ S_h)(B_R)$ by translates of a single set of the form $\Delta_t(B_\delta)$. We will see that this can be done while preserving disjointness. Moreover, if $f$ satisfies~\Cref{exact_conditions}, we will show that, for every $u\in[t,1]$, the lower bound on the density gap in~\Cref{packing_gap_lower_bound} remains valid with $f(h\ast\Delta_u(\cdot))$ in place of $f(h\ast\cdot)$.

\begin{lemma}\label{tangential_reduction}
Fix $M\ge M_0$, and let $f\colon\G\to[0,1]$ be a measurable function satisfying~\Cref{exact_conditions}. Suppose that a finite set $\mathcal P\subseteq\overline B_{3R}$, a family $(S_h)_{h\in\mathcal P}$ in $\mathcal U$ and $f$ satisfy the disjointness and density gap assumptions of~\Cref{pack}. Set $t=M_0/M$ and $\delta=R/(2M_0)$. Then
\begin{equation}\label{intermediate_density_gap}
 \mathcal G\big(f(h\ast\Delta_u(\cdot))\big)\ge\frac23
 \qquad\text{for every }h\in\mathcal P\text{ and every }u\in[t,1].
\end{equation}
Moreover,
\begin{equation}\label{admissible_packing}
 \text{the sets }h\ast\Delta_t(B_\delta)\text{ with }h\in\mathcal P
 \text{ are pairwise disjoint}.
\end{equation}
\end{lemma}

\begin{proof}
To prove~\Cref{intermediate_density_gap}, fix $h\in\mathcal P$ and $u\in[t,1]$. Observe that
\begin{equation*}
 \Delta_u\circ\Psi_{Mu}=D_{u,1}\circ D_{1/(Mu),4}=\Psi_M.
\end{equation*}
Since the vector fields $X_\ell$ and $Y$ are left invariant, and since $\Delta_u$ maps each $X_\ell$ to $uX_\ell$ and fixes $Y$, the function $f(h\ast\Delta_u(\cdot))$ still satisfies~\Cref{exact_conditions}. In particular,
\begin{equation*}
 \mathcal D_N\big(f(h\ast\Delta_u(\cdot))\big)=0
 \qquad\text{for every }N\ge1.
\end{equation*}
Since $u\ge t=M_0/M$, we have $Mu\ge M_0$. We can therefore apply~\Cref{propagate} to this function with parameter $Mu$ and $S=S_h$, obtaining
\begin{equation}\label{persistence}
 \mathcal G\big(f(h\ast\Delta_u(\cdot))\big)
 \ge \mathcal G\big(f(h\ast(\Psi_M\circ S_h)(\cdot))\big)\ge\frac23.
\end{equation}
To prove~\Cref{admissible_packing}, it suffices to show that
\begin{equation}\label{box_inclusion}
 h\ast\Delta_t(B_\delta)\subseteq h\ast(\Psi_M\circ S_h)(B_R)
 \qquad\text{for every }h\in\mathcal P,
\end{equation}
since the sets on the right-hand side of~\Cref{box_inclusion} are pairwise disjoint by assumption. To this end, recalling that $Mt=M_0$, we have
\begin{equation*}
 (\Psi_M\circ S_h)^{-1}\circ\Delta_t
 =S_h^{-1}\circ D_{Mt,1/4}=S_h^{-1}\circ D_{M_0,1/4}.
\end{equation*}
This map fixes $e$ and has Lipschitz constant at most $2M_0$, since $\operatorname{Lip}(S_h^{-1})\le2$ and $\|D_{M_0,1/4}\|=M_0$. Hence, recalling that $\delta=R/(2M_0)$, it maps $B_\delta$ into $B_R$, proving~\Cref{box_inclusion}.
\end{proof}

In view of~\Cref{tangential_reduction}, we can now set aside the parameter $M$ and the maps $\Psi_M$ and $S_h$, and work with tangential dilations alone. Keeping $\delta$ fixed, we will estimate $\Card(\mathcal P)$ under assumptions~\Cref{exact_conditions,intermediate_density_gap,admissible_packing} for arbitrary $0<t\le1$. As we shall see in~\Cref{sec_packing_proof}, the advantage of having a lower bound on the density gap throughout $[t,1]$ is that we can repeat the argument at intermediate tangential scales. More precisely, by suitably rescaling $f$ and the centers at a scale $r\in[t,1]$, we will obtain a family satisfying~\Cref{intermediate_density_gap,admissible_packing} with $t/r$ in place of $t$. The difficulty is that these rescalings of $f$ need not be invariant in the additional directions required by the induction hypothesis.

\subsection{Almost invariance in additional directions}\label{sec_almost_invariance}

We call $Z\in\g$ an \emph{invariant direction} of $f\in L^1_{\loc}(\G)$ if $Zf=0$ in the sense of distributions. To identify the additional directions needed for the inductive argument in~\Cref{sec_packing_proof}, suppose for the moment that $f$ is smooth and that $Z$ is an invariant direction of $f$. Although $f$ is constant along the integral curves of $Z$, its derivative $Yf$ need not be. Indeed, we have
\begin{equation}\label{bracket_derivative}
 Z(Yf)=-[Y,Z]f.
\end{equation}
Thus, we can estimate the derivative of $f$ in the direction $[Y,Z]$ by studying how $Yf$ varies along these curves. In view of~\Cref{bracket_derivative}, starting from the invariant directions $X_\ell$ in~\Cref{exact_conditions}, we are led to consider the successive brackets
\begin{equation}\label{chain}
 A_{j,\ell}=(\ad_Y)^j(X_\ell)
 \qquad\text{for every }j=0,\ldots,s-1\text{ and every }\ell=1,\ldots,m-1,
\end{equation}
where $\ad_Z(X)=[Z,X]$ for every $Z,X\in\g$. Although $A_{j,\ell}\in V_{j+1}$, all the vector fields in~\Cref{chain} scale in the same way under tangential dilations. Indeed, since $\Delta_r$ preserves Lie brackets, fixes $Y$ and maps $X_\ell$ to $rX_\ell$, we have
\begin{equation}\label{bracket_scaling}
 \Delta_r(A_{j,\ell})=rA_{j,\ell}\qquad\text{for every }r>0.
\end{equation}
For every $j=0,\ldots,s-1$, we denote by $\mathcal F_j$ the class of measurable functions $f\colon\G\to[0,1]$ satisfying, in the sense of distributions,
\begin{equation*}
 Yf\ge0,\qquad A_{i,\ell}f=0
 \qquad\text{for every }i=0,\ldots,j\text{ and every }\ell=1,\ldots,m-1.
\end{equation*}
Since $A_{0,\ell}=X_\ell$, the differential conditions defining $\mathcal F_0$ are precisely~\Cref{exact_conditions}. In~\Cref{sec_packing_proof}, we will estimate the number of centers by descending induction on $j$, proceeding through the nested classes
\begin{equation*}
 \mathcal F_{s-1}\subseteq\mathcal F_{s-2}\subseteq\cdots\subseteq\mathcal F_0.
\end{equation*}
It is easy to see that, for every $j=0,\ldots,s-1$ and every $f\in\mathcal F_j$, there exists a sequence of smooth functions $f_k\in\mathcal F_j$ such that
\begin{equation}\label{invariant_approximation}
 f_k\longrightarrow f\qquad\text{in }L^1_{\loc}(\G).
\end{equation}
To prove~\Cref{height_gap_upper_bound} for every $f\in\mathcal F_{s-1}$, we first show that the vector fields in~\Cref{chain} generate the Lie algebra of $\Pi$. Denote by $\mathfrak h$ the Lie subalgebra they generate. Clearly,
\begin{equation}\label{lie_pi}
 \mathfrak h\subseteq\operatorname{Lie}(\Pi)
 =\operatorname{span}\{X_1,\ldots,X_{m-1}\}\oplus V_2\oplus\cdots\oplus V_s.
\end{equation}
Since $[Y,\mathfrak h]\subseteq\mathfrak h$, the space $\mathfrak h\oplus\R Y$ is a Lie subalgebra of $\g$. Moreover, since $A_{0,\ell}=X_\ell$, it contains $V_1$ and hence coincides with $\g$. In view of~\Cref{lie_pi}, we conclude that $\mathfrak h=\operatorname{Lie}(\Pi)$. Let $f\in\mathcal F_{s-1}$ be smooth. Since all the vector fields in~\Cref{chain} and their brackets annihilate $f$, it follows that $f$ is constant on each level set of $y$. Together with $Yf\ge0$, this implies that $f$ is a nondecreasing function of the height, and hence satisfies~\Cref{height_gap_upper_bound}. By~\Cref{invariant_approximation}, the same inequality holds for every $f\in\mathcal F_{s-1}$, since both weighted averages of $f(h\ast\cdot)$ are continuous with respect to local $L^1$ convergence for every fixed $h\in\G$. Thus, taking $u=1$ in~\Cref{intermediate_density_gap}, we conclude that $\mathcal P=\varnothing$. For the inductive step, fix $0\le j<s-1$ and suppose that we have estimated $\Card(\mathcal P)$ under assumptions~\Cref{intermediate_density_gap,admissible_packing} for functions in $\mathcal F_{j+1}$. Given $f\in\mathcal F_j$, we will exploit this estimate to count the centers of $\mathcal P$ lying near a given point $h\in\G$. To this end, for every $0<r\le1$, we consider the rescaling
\begin{equation}\label{tangential_rescaling}
 g_h(x)=f(h\ast\Delta_r(x))\qquad\text{for every }x\in\G.
\end{equation}
Since $\Delta_r$ fixes $Y$, it follows from~\Cref{bracket_scaling} and left invariance that $g_h\in\mathcal F_j$. In order to apply the induction hypothesis directly, we would need $g_h\in\mathcal F_{j+1}$. However, in~\Cref{sec_packing_proof}, we will show by a compactness argument that, at any fixed scale, it suffices that $g_h$ have sufficiently small variation in the directions $A_{j+1,\ell}$ on a suitably large ball. To estimate this variation, we exploit a consequence of the nilpotency of $\g$. As we shall see in the proof of~\Cref{commutator_estimate}, if $f$ is smooth and $Zf=0$, then $Yf$ is a polynomial along each integral curve of $Z$. Recalling~\Cref{bracket_derivative} and the nonnegativity of $Yf$, we are thus led to the following elementary estimate for nonnegative polynomials.

\begin{lemma}\label{polynomial_lemma}
Let $P$ be a polynomial of degree at most $s-1$, nonnegative on $[-2,2]$. Then, for every measurable set $I\subseteq[-1,1]$, we have
\begin{equation}\label{poly}
 \int_I |P'|\dd t
 \le C_s\left(\int_I P\dd t\right)^{2/3}
          \left(\int_{-2}^2 P\dd t\right)^{1/3},
\end{equation}
where $C_s>0$ depends only on $s$.
\end{lemma}

\begin{proof}
If $P\equiv0$, the thesis is trivial. Otherwise, by homogeneity, we may assume that $\int_{-2}^2P\dd t=1$. Since the space of polynomials of degree at most $s-1$ is finite-dimensional, by equivalence of norms and the nonnegativity of $P$, we have
\begin{equation*}
 \|P''\|_{L^\infty(-2,2)}\le K_s\|P\|_{L^1(-2,2)}=K_s,
\end{equation*}
where $K_s>0$ depends only on $s$. For every $0<\tau\le1$ and every $t\in[-1,1]$, Taylor's formula with Lagrange remainder at $t$ and the nonnegativity of $P(t\pm\tau)$ give
\begin{equation*}
 \tau|P'(t)|\le P(t)+\frac{K_s}{2}\tau^2.
\end{equation*}
Hence
\begin{equation*}
 |P'|\le\left(1+\frac{K_s}{2}\right)\frac{P}{\tau}
 \qquad\text{on }I\cap\{P>\tau^2\}.
\end{equation*}
To estimate the integral of $|P'|$ over $I\cap\{P\le\tau^2\}$, we divide $[-1,1]$ into at most $s$ intervals on which $P$ is monotone. On each such interval, the set where $P\le\tau^2$ is itself an interval, possibly empty, on which the variation of $P$ is at most $\tau^2$. Consequently,
\begin{equation*}
 \int_I|P'|\dd t\le s\tau^2+\left(1+\frac{K_s}{2}\right)\frac1\tau\int_I P\dd t.
\end{equation*}
If $\int_I P\dd t=0$, it suffices to let $\tau\downarrow0$. Otherwise, since $\int_I P\dd t\le1$ by our normalization, we take
\begin{equation*}
 \tau=\left(\int_I P\dd t\right)^{1/3},
\end{equation*}
obtaining~\Cref{poly} with $C_s=s+1+K_s/2$.
\end{proof}

We now apply~\Cref{polynomial_lemma} to $Yf$ along the integral curves of an invariant direction $Z$ of $f$. In view of~\Cref{bracket_derivative}, this yields an $L^1$ estimate for $[Y,Z]f$.

\begin{lemma}\label{commutator_estimate}
Let $Z\in\g$ and let $f\colon\G\to[0,1]$ be a smooth function satisfying $Yf\ge0$ and $Zf=0$. Then, for every $L>0$ and every Borel set $D\subseteq B_L$, we have
\begin{equation}\label{tail_bound}
 \int_D|[Y,Z]f|\dd g\le C\left(\int_D Yf\dd g\right)^{2/3},
\end{equation}
where $C>0$ depends only on $\G$, $Z$ and $L$.
\end{lemma}

\begin{proof}
Since $Zf=0$, by definition,
\begin{equation}\label{iterated_derivative}
 Z^k(Yf)=\big((\ad_Z)^kY\big)f
 \qquad\text{for every integer }k\ge1.
\end{equation}
Since $\g$ is nilpotent of step $s$, we have $(\ad_Z)^sY=0$, and hence $Z^s(Yf)=0$ by~\Cref{iterated_derivative}. It follows that, for every $x\in\G$, the function
\begin{equation*}
 P(t)=Yf(x\ast\exp(tZ))
\end{equation*}
is a nonnegative polynomial of degree at most $s-1$ (see also~\cite[Remark~4.9]{AKLD}). Moreover, by~\Cref{bracket_derivative},
\begin{equation*}
 P'(t)=-([Y,Z]f)(x\ast\exp(tZ))
 \qquad\text{for every }t\in\R.
\end{equation*}
To estimate $[Y,Z]f$ on $D$, we apply~\Cref{polynomial_lemma} to $P$ and the set
\begin{equation*}
 I_x=\{t\in[-1,1]:x\ast\exp(tZ)\in D\}.
\end{equation*}
To integrate~\Cref{poly} with respect to $x$, set
\begin{equation*}
 L_Z=\max_{|t|\le2}d(e,\exp(tZ)).
\end{equation*}
Observe that, for every $t\in[-1,1]$, we have
\begin{equation*}
 t\in I_x\quad\Longleftrightarrow\quad x\in D\ast\exp(-tZ).
\end{equation*}
Since $D\subseteq B_L$, we have $D\ast\exp(-tZ)\subseteq B_{L+L_Z}$. We may therefore restrict the integration to $B_{L+L_Z}$. Moreover, by Tonelli's theorem and the right invariance of Haar measure, for every nonnegative Borel function $v$ on $\G$, we have
\begin{equation}\label{curve_integral_identity}
 \begin{split}
 \int_{B_{L+L_Z}}\int_{I_x}v(x\ast\exp(tZ))\dd t\dd x
=\int_{-1}^1\int_{D\ast\exp(-tZ)}v(x\ast\exp(tZ))\dd x\dd t=2\int_D v\dd g.
 \end{split}
\end{equation}
Similarly, since $B_{L+L_Z}\ast\exp(tZ)\subseteq B_{L+2L_Z}$ for every $t\in[-2,2]$, we obtain
\begin{equation}\label{curve_integral_bound}
 \int_{B_{L+L_Z}}\int_{-2}^2v(x\ast\exp(tZ))\dd t\dd x
 \le4\int_{B_{L+2L_Z}}v\dd g.
\end{equation}
We now integrate~\Cref{poly} over $B_{L+L_Z}$ and apply H\"older's inequality with exponents $3/2$ and $3$. Using~\Cref{curve_integral_identity} with $v=|[Y,Z]f|$ and $v=Yf$, and~\Cref{curve_integral_bound} with $v=Yf$, we obtain
\begin{equation*}
 2\int_D |[Y,Z]f|\dd g
 \le C_s\left(2\int_D Yf\dd g\right)^{2/3}
         \left(4\int_{B_{L+2L_Z}}Yf\dd g\right)^{1/3}.
\end{equation*}
It remains to bound the integral over $B_{L+2L_Z}$ independently of $f$. To this end, fix a nonnegative function $\varphi\in C_c^\infty(\G)$ equal to one on $B_{L+2L_Z}$ and depending only on $\G$, $Z$ and $L$. Since $Yf\ge0$ and $0\le f\le1$, we have
\begin{equation*}
 \int_{B_{L+2L_Z}}Yf\dd g\le\int_{\G}\varphi Yf\dd g
 =-\int_{\G}fY\varphi\dd g\le\int_{\G}|Y\varphi|\dd g,
\end{equation*}
which proves~\Cref{tail_bound}.
\end{proof}

We now return to the rescalings $g_h$ defined in~\Cref{tangential_rescaling} for $f\in\mathcal F_j$, with $0\le j<s-1$. To estimate their variation in the directions $A_{j+1,\ell}$, we shall first apply~\Cref{commutator_estimate} with $Z=A_{j,\ell}$ in the smooth case, and then pass to the general case by means of~\Cref{invariant_approximation}. For every $f\in L^1_{\loc}(\G)$, every $Z\in\g$ and every open set $\Omega\subseteq\G$, we define the \emph{variation of $f$ in the direction $Z$} on $\Omega$ by
\begin{equation*}
 |Zf|(\Omega)=\sup\big\{|\langle Zf,\varphi\rangle|:\varphi\in C_c^\infty(\Omega),\ \|\varphi\|_\infty\le1\big\},
\end{equation*}
allowing the value $+\infty$. Observe that, being the supremum of a family of continuous functionals, the map $f\mapsto |Zf|(\Omega)$ is lower semicontinuous with respect to convergence in $L^1_{\loc}(\Omega)$. Consider a finite family of pairwise disjoint sets $h\ast\Delta_r(B_\delta)$ with $h\in\overline B_{3R}$. For fixed $H,\eta>0$, we call a center $h$ \emph{exceptional} if
\begin{equation}\label{exceptional_center}
 \sum_{\ell=1}^{m-1}|A_{j+1,\ell}g_h|(B_H)>\eta.
\end{equation}
The following lemma shows that the sets with exceptional centers have total volume at most $Cr^3$, where $C$ may depend on $H$ and $\eta$.

\begin{lemma}\label{derivative}
Let $\delta$ be as in~\Cref{tangential_reduction}. Let $0\le j<s-1$, $f\in\mathcal F_j$ and $0<r\le1$. Suppose that $\mathcal A\subseteq\overline B_{3R}$ is finite and that the sets $h\ast\Delta_r(B_\delta)$, with $h\in\mathcal A$, are pairwise disjoint. For every $H>0$ and every $\eta>0$, denote by $\mathcal A'$ the set of exceptional centers in $\mathcal A$, in the sense of~\Cref{exceptional_center}. Then
\begin{equation}\label{improvement}
 J_{r,1}\Card(\mathcal A')\le C_H\frac{r^3}{\eta^3},
\end{equation}
where $C_H>0$ depends only on $\G$, $R$, $\delta$ and $H$.
\end{lemma}

\begin{proof}
Fix $H,\eta>0$. By discarding the nonexceptional centers, we may assume that $\mathcal A=\mathcal A'$. Set $V=J_{r,1}\Card(\mathcal A)$. In view of~\Cref{exceptional_center}, we have
\begin{equation}\label{exceptional_variation}
 \eta V\le J_{r,1}\sum_{h\in\mathcal A}\sum_{\ell=1}^{m-1}|A_{j+1,\ell}g_h|(B_H).
\end{equation}
It therefore suffices to prove that
\begin{equation}\label{total_variation_rescalings}
 J_{r,1}\sum_{h\in\mathcal A}\sum_{\ell=1}^{m-1}|A_{j+1,\ell}g_h|(B_H)
 \le K_HrV^{2/3},
\end{equation}
where $K_H>0$ depends only on $\G$, $R$, $\delta$ and $H$. We shall prove~\Cref{total_variation_rescalings} without assuming that the centers are exceptional. Suppose first that $f$ is smooth. In order to apply~\Cref{commutator_estimate}, we consider the set
\begin{equation*}
 D=\bigcup_{h\in\mathcal A}h\ast\Delta_r(B_H).
\end{equation*}
Since $r\le1$, we have $\operatorname{Lip}(\Delta_r)\le1$ and hence $D\subseteq B_{3R+H}$. Moreover, the sets in the union have bounded overlap, in the sense that every point of $\G$ belongs to at most a fixed number of them, independently of $r$ and $\mathcal A$. To see this, we argue as in the discussion preceding~\Cref{pack}. Since $\Delta_{1/r}$ is a group automorphism, for every $h\in\mathcal A$ we have
\begin{equation*}
 \begin{split}
 \Delta_{1/r}(h\ast\Delta_r(B_H))&=B(\Delta_{1/r}(h),H),\\
 \Delta_{1/r}(h\ast\Delta_r(B_\delta))&=B(\Delta_{1/r}(h),\delta).
 \end{split}
\end{equation*}
By assumption, the balls of radius $\delta$ are pairwise disjoint. Suppose that a point $x\in\G$ belongs to $k$ of the balls of radius $H$. Then their centers belong to $B(x,H)$, and hence the corresponding $k$ balls of radius $\delta$ are contained in $B(x,H+\delta)$. Comparing volumes, we obtain
\begin{equation*}
 k|B_\delta|\le |B_{H+\delta}|,
\end{equation*}
which gives the desired bound. Recall from~\Cref{tangential_rescaling} that $g_h(x)=f(h\ast\Delta_r(x))$ for every $x\in\G$. Since $\Delta_r$ fixes $Y$ and, by~\Cref{bracket_scaling}, maps $A_{j+1,\ell}$ to $rA_{j+1,\ell}$, the change of variables $z=h\ast\Delta_r(x)$ gives, for every $h\in\mathcal A$ and every $\ell=1,\ldots,m-1$,
\begin{equation}\label{rescaled_normal_derivative}
 J_{r,1}\int_{B_H}Yg_h\dd x=\int_{h\ast\Delta_r(B_H)}Yf\dd z,
\end{equation}
\begin{equation}\label{rescaled_derivatives}
 J_{r,1}\int_{B_H}|A_{j+1,\ell}g_h|\dd x=r\int_{h\ast\Delta_r(B_H)}|A_{j+1,\ell}f|\dd z.
\end{equation}
Since $Yg_h\ge0$ and $0\le g_h\le1$, arguing as at the end of the proof of~\Cref{commutator_estimate}, we obtain $\int_{B_H}Yg_h\dd x\le c_H$ for every $h\in\mathcal A$, where $c_H>0$ depends only on $H$ and $\G$. Thus, recalling that $Yf\ge0$ and using~\Cref{rescaled_normal_derivative}, we have
\begin{equation}\label{normal_variation_union}
 \begin{split}
 \int_D Yf\dd z
 \le\sum_{h\in\mathcal A}\int_{h\ast\Delta_r(B_H)}Yf\dd z=J_{r,1}\sum_{h\in\mathcal A}\int_{B_H}Yg_h\dd x\le c_HV.
 \end{split}
\end{equation}
Since $A_{j,\ell}f=0$ and $A_{j+1,\ell}=[Y,A_{j,\ell}]$, we can apply~\Cref{tail_bound} with $Z=A_{j,\ell}$ and $L=3R+H$. Summing over $\ell=1,\ldots,m-1$ and using~\Cref{normal_variation_union}, we obtain
\begin{equation}\label{commutator_variation_union}
 \sum_{\ell=1}^{m-1}\int_D|A_{j+1,\ell}f|\dd z
 \le C\left(\int_D Yf\dd z\right)^{2/3}\le Cc_H^{2/3}V^{2/3},
\end{equation}
where $C>0$ depends only on $\G$, $R$ and $H$. By~\Cref{rescaled_derivatives}, the bounded overlap and~\Cref{commutator_variation_union},
\begin{equation*}
 \begin{split}
 J_{r,1}\sum_{h\in\mathcal A}\sum_{\ell=1}^{m-1}\int_{B_H}|A_{j+1,\ell}g_h|\dd x
 &=r\sum_{\ell=1}^{m-1}\sum_{h\in\mathcal A}\int_{h\ast\Delta_r(B_H)}|A_{j+1,\ell}f|\dd z\\
 &\le r\frac{|B_{H+\delta}|}{|B_\delta|}\sum_{\ell=1}^{m-1}\int_D|A_{j+1,\ell}f|\dd z\\
 &\le K_HrV^{2/3}.
 \end{split}
\end{equation*}
This proves~\Cref{total_variation_rescalings} for smooth functions. For an arbitrary $f\in\mathcal F_j$, choose a sequence of smooth functions $f_k\in\mathcal F_j$ as in~\Cref{invariant_approximation}. Since $r$ is fixed, for every $h\in\mathcal A$ it holds that
\begin{equation*}
 f_k(h\ast\Delta_r(\cdot))\longrightarrow g_h\qquad\text{in }L^1(B_H).
\end{equation*}
Applying~\Cref{total_variation_rescalings} to $f_k$ with the same set of centers $\mathcal A$, and passing to the limit by lower semicontinuity of the variations, we obtain~\Cref{total_variation_rescalings} for $f$. Combining~\Cref{exceptional_variation,total_variation_rescalings}, we obtain~\Cref{improvement} with $C_H=K_H^3$.
\end{proof}
In~\Cref{sec_packing_proof}, we shall use~\Cref{improvement} to estimate the contribution of the exceptional centers. At the remaining centers, a compactness argument will allow us to exploit the induction hypothesis, provided that $H$ is sufficiently large and $\eta$ sufficiently small.

\subsection{Proof of the packing estimate}\label{sec_packing_proof}

Both in the induction and in the final step of the proof of~\Cref{pack}, we will need to preserve a lower bound on the number of centers when passing to the limit at a fixed scale.

\begin{lemma}\label{fixed_count}
Let $f_i\colon\G\to[0,1]$ be measurable functions converging weakly$^*$ in $L^\infty(\G)$ to $f$, and let $k$ be a positive integer. Fix $0<t\le1$ and suppose that, for every $i$, there exists a finite set $\mathcal P_i\subseteq\overline B_{3R}$ of at least $k$ centers such that $f_i$ and $\mathcal P_i$ satisfy~\Cref{intermediate_density_gap,admissible_packing}. Then there exists a set $\mathcal P\subseteq\overline B_{3R}$ of $k$ centers such that $f$ and $\mathcal P$ satisfy the same conditions. The conclusion remains valid if, for a fixed $M\ge M_0$, we replace~\Cref{intermediate_density_gap,admissible_packing} by the density gap and disjointness assumptions of~\Cref{pack}, allowing the maps $S_h\in\mathcal U$ to depend on $i$.
\end{lemma}

\begin{proof}
For every $i$, choose $k$ distinct centers $h_{i,1},\ldots,h_{i,k}$ in $\mathcal P_i$. By compactness, up to a subsequence, we may assume that
\begin{equation*}
 h_{i,j}\longrightarrow h_j\in\overline B_{3R}
 \qquad\text{for every }j=1,\ldots,k.
\end{equation*}
In the case of~\Cref{pack}, denote by $S_{i,j}\in\mathcal U$ the map associated with $h_{i,j}$. By compactness of $\mathcal U$, up to a further subsequence, we may assume that
\begin{equation*}
 S_{i,j}\longrightarrow S_j\in\mathcal U
 \qquad\text{for every }j=1,\ldots,k.
\end{equation*}
For every $j=1,\ldots,k$ and every $x\in h_j\ast\Delta_t(B_\delta)$, we have
\begin{equation*}
 \Delta_{1/t}(h_{i,j}^{-1}\ast x)
 \longrightarrow\Delta_{1/t}(h_j^{-1}\ast x)\in B_\delta.
\end{equation*}
Since $B_\delta$ is open, it follows that $x\in h_{i,j}\ast\Delta_t(B_\delta)$ for every sufficiently large $i$. Similarly, in the case of~\Cref{pack}, for every $x\in h_j\ast(\Psi_M\circ S_j)(B_R)$, we have
\begin{equation*}
 (S_{i,j}^{-1}\circ\Psi_M^{-1})(h_{i,j}^{-1}\ast x)
 \longrightarrow(S_j^{-1}\circ\Psi_M^{-1})(h_j^{-1}\ast x)\in B_R,
\end{equation*}
so that $x\in h_{i,j}\ast(\Psi_M\circ S_{i,j})(B_R)$ for every sufficiently large $i$. It follows that, in both cases, the sets obtained in the limit are pairwise disjoint. Since each of them contains its center, the points $h_1,\ldots,h_k$ are distinct. To pass to the limit in the density gap, fix $j\in\{1,\ldots,k\}$. In~\Cref{intermediate_density_gap}, we fix $u\in[t,1]$ and make the change of variables $x=h_{i,j}\ast\Delta_u(g)$. In the case of~\Cref{pack}, we set $x=h_{i,j}\ast(\Psi_M\circ S_{i,j})(g)$, as in the proof of~\Cref{propagate}. In both cases, the two averages are integrals of $f_i$ against probability densities which, by the convergence of the centers and of the corresponding automorphisms, converge uniformly and have supports contained in a common compact set. Hence they converge in $L^1(\G)$, and the lower bound on the density gap passes to the limit by the weak$^*$ convergence of $f_i$. This concludes the proof with $\mathcal P=\{h_1,\ldots,h_k\}$.
\end{proof}

As in the discussion preceding~\Cref{pack}, we estimate the number of centers by considering the total volume of the disjoint sets in~\Cref{admissible_packing}. Fix $0<t\le1$. Since $\operatorname{Lip}(\Delta_t)\le1$, we have
\begin{equation*}
 h\ast\Delta_t(B_\delta)\subseteq B(h,\delta)\subseteq B_{3R+\delta}
 \qquad\text{for every }h\in\overline B_{3R}.
\end{equation*}
Hence, for every finite set $\mathcal P\subseteq\overline B_{3R}$ satisfying~\Cref{admissible_packing}, we obtain
\begin{equation}\label{packing_volume_bound}
 \left|\bigcup_{h\in\mathcal P}h\ast\Delta_t(B_\delta)\right|
 =|B_\delta|J_{t,1}\Card(\mathcal P)\le |B_{3R+\delta}|.
\end{equation}
For every $j=0,\ldots,s-1$, we set
\begin{equation*}
 \beta_j(t)=\sup_{f,\mathcal P}J_{t,1}\Card(\mathcal P),
\end{equation*}
where the supremum is taken over all $f\in\mathcal F_j$ and finite sets $\mathcal P\subseteq\overline B_{3R}$ satisfying~\Cref{intermediate_density_gap,admissible_packing}. By~\Cref{packing_volume_bound}, the functions $\beta_j$ are uniformly bounded. In the following lemma, we will exploit the lower bound on the density gap in~\Cref{intermediate_density_gap} to obtain a quantitative estimate on their decay as $t\downarrow0$.

\begin{lemma}\label{persistent_volume}
For every $j=0,\ldots,s-1$ and every $0<\alpha<3$, we have
\begin{equation}\label{volume_limit}
 \lim_{t\downarrow0}t^{-\alpha}\beta_j(t)=0.
\end{equation}
\end{lemma}

\begin{proof}
We argue by descending induction on $j$. By~\Cref{sec_almost_invariance}, we have $\beta_{s-1}(t)=0$ for every $0<t\le1$. Fix now $0\le j<s-1$ and suppose that~\Cref{volume_limit} holds with $j+1$ in place of $j$ for every $0<\alpha<3$. We shall first prove that, for every $K>1$, there exists a constant $C_K>0$ such that
\begin{equation}\label{packing_recursion}
 \beta_j(t)\le\beta_j(Kt)\beta_{j+1}(1/K)+C_Kt^3
 \qquad\text{for every }0<t\le1/K.
\end{equation}
Fix $K>1$ and $0<t\le1/K$, and set $r=Kt$. We shall first select a maximal family of pairwise disjoint sets at scale $r$, and estimate its cardinality by means of $\beta_j(r)$. We shall then rescale at each of the selected centers by $\Delta_{1/r}$, so that the original scale $t$ becomes $t/r=1/K$. At the nonexceptional centers, we shall obtain the bound given by $\beta_{j+1}(1/K)$. The last term in~\Cref{packing_recursion} accounts for the exceptional centers of~\Cref{derivative}. Consider $f\in\mathcal F_j$ and a finite set $\mathcal P\subseteq\overline B_{3R}$ satisfying~\Cref{intermediate_density_gap,admissible_packing}. Choose a maximal subset $\mathcal A\subseteq\mathcal P$ such that the sets $h\ast\Delta_r(B_\delta)$, with $h\in\mathcal A$, are pairwise disjoint. Since $[r,1]\subseteq[t,1]$, \Cref{intermediate_density_gap} holds for every $h\in\mathcal A$ and every $u\in[r,1]$. Hence, by the definition of $\beta_j(r)$, we obtain
\begin{equation}\label{coarse_count}
 J_{r,1}\Card(\mathcal A)\le\beta_j(r).
\end{equation}
By the maximality of $\mathcal A$, for every $c\in\mathcal P$ there exists at least one $h\in\mathcal A$ such that $c\ast\Delta_r(B_\delta)$ meets $h\ast\Delta_r(B_\delta)$. We assign each $c$ to one such $h$, and denote by $\mathcal P_h$ the set of centers assigned to $h$. In this way, we obtain a (possibly nonunique) partition $(\mathcal P_h)_{h\in\mathcal A}$ of $\mathcal P$. Fix $h\in\mathcal A$. To estimate $\Card(\mathcal P_h)$, we consider the map
\begin{equation}\label{packing_rescaling}
 x\longmapsto\Delta_{1/r}(h^{-1}\ast x).
\end{equation}
For every $c\in\mathcal P_h$, denote by $z=\Delta_{1/r}(h^{-1}\ast c)$ its image under this map. Since the tangential dilations are graded automorphisms, the images of $c\ast\Delta_r(B_\delta)$ and $h\ast\Delta_r(B_\delta)$ are $B(z,\delta)$ and $B_\delta$, respectively. These balls intersect, whence $z\in B_{2\delta}\subseteq B_{3R}$. Moreover, recalling that $c=h\ast\Delta_r(z)$ and that $\Delta_r\circ\Delta_u=\Delta_{ru}$, we have
\begin{equation}\label{local_scaling}
 h\ast\Delta_r(z\ast\Delta_u(x))=c\ast\Delta_{ru}(x)
 \qquad\text{for every }x\in\G\text{ and every }u>0.
\end{equation}
Taking $u=1/K$ in~\Cref{local_scaling}, we see that the map in~\Cref{packing_rescaling} sends $c\ast\Delta_t(B_\delta)$ onto $z\ast\Delta_{1/K}(B_\delta)$. By~\Cref{admissible_packing}, the latter sets are pairwise disjoint as $c$ varies in $\mathcal P_h$ (see~\Cref{fig_packing}). Moreover, for every $u\in[1/K,1]$, we have $ru\in[t,r]$. Hence, recalling the definition of $g_h$ in~\Cref{tangential_rescaling}, by~\Cref{local_scaling} and~\Cref{intermediate_density_gap} we obtain
\begin{equation*}
 \mathcal G\big(g_h(z\ast\Delta_u(\cdot))\big)=\mathcal G\big(f(c\ast\Delta_{ru}(\cdot))\big)\ge2/3.
\end{equation*}
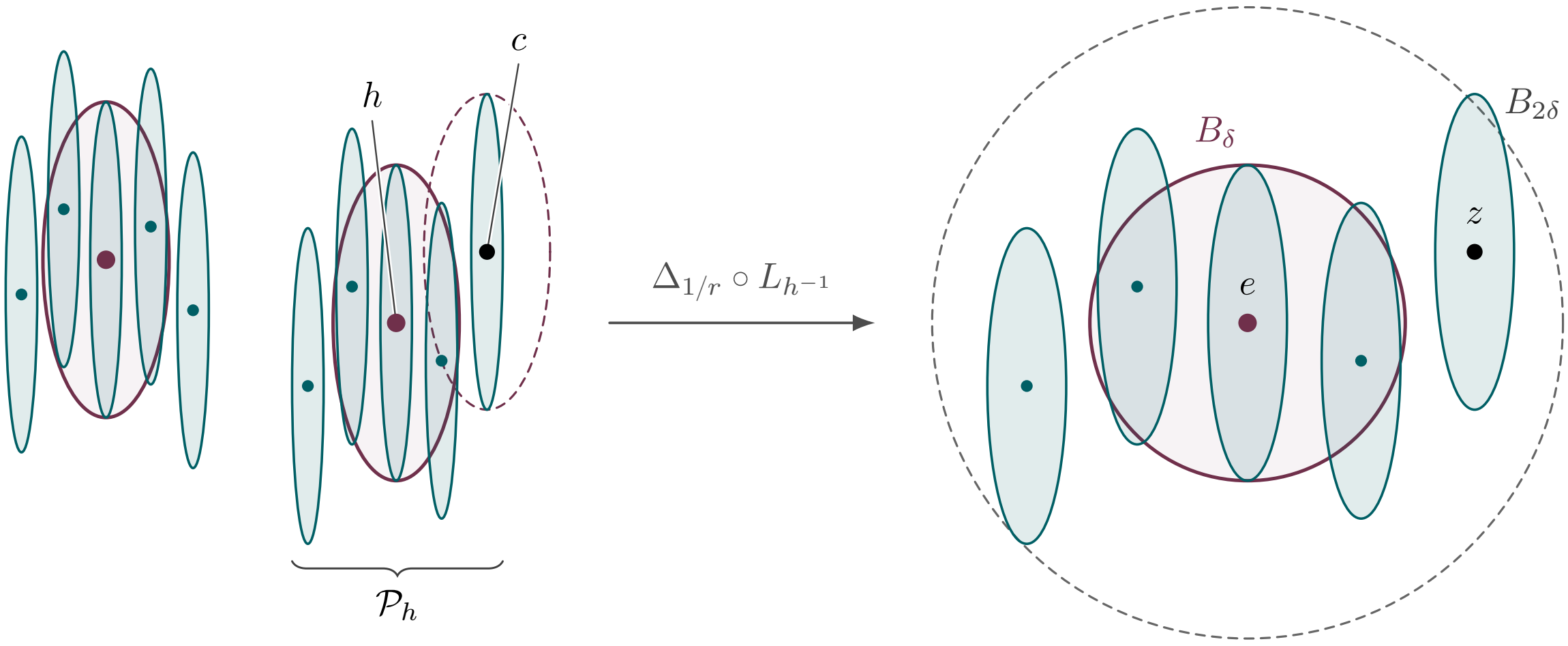
\begin{figure}[H]
\centering
\begin{tikzpicture}[
  font=\small, line cap=round,
  fine/.style={draw=DeepTeal,fill=DeepTeal,fill opacity=0.12,line width=0.68pt},
  selected/.style={draw=Burgundy,fill=Burgundy,fill opacity=0.055,line width=0.95pt},
  guide/.style={draw=black!60,line width=0.6pt,dash pattern=on 2.5pt off 2pt},
  leader/.style={draw=black!75,line width=0.45pt,preaction={draw=white,line width=1.4pt}}
]
\def\assigned{-1.40/-0.40,-0.70/0.23,0/0,0.72/-0.24,1.44/0.45}
\begin{scope}[xscale=0.612,yscale=1.53]
  \foreach \cx/\cy in {-4.60/0.40,0/0}{
    \path[selected] (\cx,\cy) circle (1);
  }
  \draw[guide,Burgundy] (1.44,0.45) circle (1);
  \foreach \cx/\cy in {-5.94/0.18,-5.27/0.72,-4.60/0.40,-3.89/0.61,-3.22/0.08}{
    \path[fine] (\cx,\cy) ellipse [x radius=0.25,y radius=1];
    \node[circle,fill=DeepTeal,inner sep=1.15pt] at (\cx,\cy) {};
  }
  \foreach \cx/\cy in \assigned {
    \path[fine] (\cx,\cy) ellipse [x radius=0.25,y radius=1];
    \node[circle,fill=DeepTeal,inner sep=1.15pt] at (\cx,\cy) {};
  }
  \draw[leader] (0,0) -- (-0.38,1.28) node[above] {$h$};
  \draw[leader] (1.44,0.45) -- (1.94,1.64) node[above] {$c$};
  \foreach \cx/\cy in {-4.60/0.40,0/0}{
    \node[circle,fill=Burgundy,inner sep=1.8pt] at (\cx,\cy) {};
  }
  \node[circle,fill=black,inner sep=1.55pt] at (1.44,0.45) {};
  \draw[draw=black!75,line width=0.55pt,decorate,decoration={brace,mirror,amplitude=4pt}]
    (-1.65,-1.51) -- (1.69,-1.51) node[midway,below=4pt] {$\mathcal P_h$};
\end{scope}
\draw[black!70,line width=0.7pt,-{Latex[length=2.2mm]}]
  (2.07,0) -- (4.65,0) node[midway,above=2pt] {$\Delta_{1/r}\circ L_{h^{-1}}$};
\begin{scope}[shift={(8.26,0)},scale=1.53]
  \draw[guide] (0,0) circle (2);
  \path[selected] (0,0) circle (1);
  \foreach \cx/\cy in \assigned {
    \path[fine] (\cx,\cy) ellipse [x radius=0.25,y radius=1];
    \node[circle,fill=DeepTeal,inner sep=1.15pt] at (\cx,\cy) {};
  }
  \node[circle,fill=Burgundy,inner sep=1.8pt] at (0,0) {};
  \node[circle,fill=black,inner sep=1.55pt] at (1.44,0.45) {};
  \node[inner sep=0pt] at (0,0.23) {$e$};
  \node[inner sep=0pt] at (1.44,0.68) {$z$};
  \node[Burgundy] at (-0.20,1.21) {$B_\delta$};
  \node[black!75] at (1.81,1.39) {$B_{2\delta}$};
\end{scope}
\end{tikzpicture}
\caption{On the left, the narrow ellipses represent the disjoint sets at scale $t$. The ellipses drawn with thicker lines represent a maximal disjoint family at scale $r=Kt$, with centers in $\mathcal A$. The dashed ellipse centered at $c$ meets the one centered at $h$, so that $c$ can be assigned to $h$. On the right, the corresponding rescaled sets at scale $1/K$, whose centers lie in $B_{2\delta}$. The points $h$ and $c$ are mapped to $e$ and $z$, respectively.}
\label{fig_packing}
\end{figure}
If $g_h$ belonged to $\mathcal F_{j+1}$, we could estimate $\Card(\mathcal P_h)$ directly by the definition of $\beta_{j+1}(1/K)$. However, as anticipated in~\Cref{sec_almost_invariance}, since the scale $1/K$ is fixed, it suffices that $g_h$ have sufficiently small variation in the directions $A_{j+1,\ell}$ on a suitably large ball. More precisely, we claim that there exists an integer $N_K\ge1$, independent of $t$, $f$ and $\mathcal P$, such that, for every $h\in\mathcal A$,
\begin{equation}\label{successor}
 \sum_{\ell=1}^{m-1}|A_{j+1,\ell}g_h|(B_{N_K})\le\frac1{N_K}
 \quad\Longrightarrow\quad
 J_{1/K,1}\Card(\mathcal P_h)\le\beta_{j+1}(1/K).
\end{equation}
Let $k$ be the smallest positive integer such that
\begin{equation*}
 J_{1/K,1}k>\beta_{j+1}(1/K).
\end{equation*}
Suppose by contradiction that~\Cref{successor} fails for every choice of $N_K$. Then, for every positive integer $i$, we can find a rescaling $g_i\in\mathcal F_j$ and a set $\mathcal P_i\subseteq\overline B_{3R}$ of $k$ centers such that $g_i$ and $\mathcal P_i$ satisfy~\Cref{intermediate_density_gap,admissible_packing} at scale $1/K$ and
\begin{equation*}
 \sum_{\ell=1}^{m-1}|A_{j+1,\ell}g_i|(B_i)\le\frac1i.
\end{equation*}
Up to a subsequence, we may assume that $g_i$ converges weakly$^*$ in $L^\infty(\G)$ to some $g_\infty\in\mathcal F_j$. It follows that $A_{j+1,\ell}g_i\to0$ in the sense of distributions for every $\ell=1,\ldots,m-1$. Consequently, $g_\infty\in\mathcal F_{j+1}$. By~\Cref{fixed_count}, we can pass to the limit in~\Cref{intermediate_density_gap,admissible_packing} at scale $1/K$ while preserving $k$ distinct centers. This contradicts the definition of $\beta_{j+1}(1/K)$. Denote by $\mathcal A'$ the set of exceptional centers in $\mathcal A$, in the sense of~\Cref{exceptional_center}, with $H=N_K$ and $\eta=1/N_K$. For every $h\in\mathcal A'$, applying~\Cref{packing_volume_bound} to the rescaled family at scale $1/K$, we obtain
\begin{equation*}
 J_{1/K,1}\Card(\mathcal P_h)\le C.
\end{equation*}
Hence, by~\Cref{derivative},
\begin{equation}\label{exceptional_contribution}
 J_{r,1}\sum_{h\in\mathcal A'}J_{1/K,1}\Card(\mathcal P_h)
 \le C J_{r,1}\Card(\mathcal A')\le C_Kr^3.
\end{equation}
Since $(\mathcal P_h)_{h\in\mathcal A}$ is a partition of $\mathcal P$ and $J_{t,1}=J_{r,1}J_{1/K,1}$, combining~\Cref{successor,exceptional_contribution} with~\Cref{coarse_count}, we obtain
\begin{equation*}
 \begin{split}
 J_{t,1}\Card(\mathcal P)
 &=J_{r,1}\sum_{h\in\mathcal A}J_{1/K,1}\Card(\mathcal P_h)\\
 &\le J_{r,1}\Card(\mathcal A\setminus\mathcal A')\beta_{j+1}(1/K)+C_Kr^3\\
 &\le\beta_j(r)\beta_{j+1}(1/K)+C_Kr^3.
 \end{split}
\end{equation*}
Recalling that $r=Kt$ and taking the supremum over $f$ and $\mathcal P$, we obtain~\Cref{packing_recursion}. It remains to deduce~\Cref{volume_limit} from~\Cref{packing_recursion}. Fix $0<\alpha<3$ and choose $\gamma\in(\alpha,3)$. Since $\gamma>\alpha$, it suffices to prove that there exists $B>0$ such that
\begin{equation}\label{packing_power_bound}
 \beta_j(t)\le Bt^\gamma
 \qquad\text{for every }0<t\le1.
\end{equation}
We now exploit the induction hypothesis, according to which~\Cref{volume_limit} holds with $j+1$ in place of $j$ for every exponent in $(0,3)$. In particular, taking $\gamma$ as exponent and setting $t=1/K$, we obtain
\begin{equation*}
 \lim_{K\to\infty}K^\gamma\beta_{j+1}(1/K)=0.
\end{equation*}
We may therefore fix $K>1$ sufficiently large that
\begin{equation}\label{packing_choice_K}
 K^\gamma\beta_{j+1}(1/K)\le\frac12.
\end{equation}
In view of~\Cref{packing_volume_bound}, we can then choose $B\ge2C_K$ sufficiently large that~\Cref{packing_power_bound} holds for every $t\in[1/K,1]$. Fix $0<t\le1/K$ and suppose that~\Cref{packing_power_bound} holds at $Kt$. Combining~\Cref{packing_recursion,packing_choice_K}, we obtain
\begin{equation*}
 \begin{split}
 \beta_j(t)\le B(Kt)^\gamma\beta_{j+1}(1/K)+C_Kt^3\le\frac B2t^\gamma+\frac B2t^3\le Bt^\gamma,
 \end{split}
\end{equation*}
where we also used that $B\ge2C_K$ and $\gamma<3$. We have thus shown that~\Cref{packing_power_bound} holds at $t$ whenever it holds at $Kt$. In particular, since~\Cref{packing_power_bound} holds on $[1/K,1]$ by our choice of $B$, it also holds on $[1/K^2,1/K]$. Iterating this argument, we conclude that~\Cref{packing_power_bound} holds on $[K^{-n-1},K^{-n}]$ for every $n=0,1,\ldots$, and hence on the whole interval $(0,1]$. Consequently,
\begin{equation*}
 0\le t^{-\alpha}\beta_j(t)\le Bt^{\gamma-\alpha}\longrightarrow0
 \qquad\text{as }t\downarrow0,
\end{equation*}
since $\gamma>\alpha$. This proves~\Cref{volume_limit}.
\end{proof}

\begin{proof}[Proof of \Cref{pack}]
We first prove~\Cref{center_volume} under the stronger assumption~\Cref{exact_conditions}, that is, for $f\in\mathcal F_0$. By~\Cref{tangential_reduction}, $f$ and $\mathcal P$ satisfy~\Cref{intermediate_density_gap,admissible_packing} with $t=M_0/M$. Hence, by the definition of $\beta_0$ and~\Cref{persistent_volume} with $j=0$ and $\alpha=5/2$, we obtain
\begin{equation*}
 J_{1/M,4}\Card(\mathcal P)=J_{1/M_0,4}J_{t,1}\Card(\mathcal P)\le J_{1/M_0,4}\,\beta_0(t)=o(M^{-5/2})
\end{equation*}
as $M\to\infty$. Fix now $M\ge M_0$ sufficiently large that~\Cref{center_volume} holds for every $f\in\mathcal F_0$, and let $k$ be the smallest positive integer such that
\begin{equation*}
 J_{1/M,4}k>M^{-5/2}.
\end{equation*}
We now argue as in the proof of~\Cref{successor}. If~\Cref{center_volume} fails for arbitrarily large $N$, we can find a sequence $N_i\to\infty$ and measurable functions $f_i\colon\G\to[0,1]$ such that, for every $i$,
\begin{equation*}
 \mathcal D_{N_i}(f_i)\le\frac1{N_i},
\end{equation*}
and we can choose a set $\mathcal P_i\subseteq\overline B_{3R}$ of $k$ centers and corresponding maps in $\mathcal U$ satisfying, together with $f_i$, the disjointness and density gap assumptions of~\Cref{pack}. Up to a subsequence, we may assume that $f_i$ converges weakly$^*$ in $L^\infty(\G)$ to a function $f$ with $0\le f\le1$ almost everywhere. Since $\mathcal D_{N_i}(f_i)\to0$, \Cref{lem_defect_limits}\,\textup{(ii)} yields $f\in\mathcal F_0$. Since $M$ is fixed, \Cref{fixed_count} allows us to pass to the limit in the disjointness and density gap conditions while preserving $k$ distinct centers. Applying~\Cref{center_volume} to the limiting family contradicts the choice of $k$.
\end{proof}

\section{From summability to the blow-up theorem}\label{sec_sum}

In this section, we complete the proof of~\Cref{main}. Let $E\subseteq\G$ be a set of locally finite horizontal perimeter. In~\Cref{sec_free}, we studied the consequences of the failure of~\Cref{tangent_inclusion} at a given point $p\in\partial_{\hhh}^*E$. More precisely, we considered the condition
\begin{equation*}\tag*{\Cref{tangent_condition}}
 |H_{\nu_E(p)}\cap F^c|>0\qquad\text{for some }F\in\operatorname{Tan}(E,p).
\end{equation*}
Our aim is now to show that the set of points $p\in\partial_{\hhh}^*E$ at which~\Cref{tangent_condition} holds is $\mu_E$-negligible. As explained in the introduction, this suffices to prove~\Cref{main}. By the localization argument of~\Cref{sec_tangents}, we may assume that $\mu_E(\G)<\infty$. Suppose therefore that~\Cref{tangent_condition} holds at a point $p\in\partial_{\hhh}^*E$. As we shall see in~\Cref{sec_end}, we can find a positive integer $A$ and a sequence of anisotropic balls of scales $Ab_j,b_j$, with $b_j\downarrow0$ dyadic, whose centers $q_j$ satisfy
\begin{equation*}
 d(p,q_j)=2b_j.
\end{equation*}
Along this sequence, the density gap converges to one and the defect converges to zero for every fixed $N\ge1$. Since $A$ ranges over a countable set and $\mu_E\ll\mathcal S^{Q-1}$, it suffices to establish the $\mathcal S^{Q-1}$-negligibility of the set of points admitting such a sequence for each ratio $A$ separately. Fix now a positive integer $A$, and consider the set of all points admitting such a sequence with ratio $A$. Since the scales $b_j$ may vary from point to point, we will need to cover this set by balls of different radii. As explained in the introduction, at each dyadic scale $b=2^{-k}$, we will select a family of pairwise disjoint anisotropic balls of scales $Ab,b$ with sufficiently large density gap and sufficiently small defect, and use Carnot--Carath\'eodory balls with the same centers and radius proportional to $b$ for the covering. Denote by $\mathcal P_k$ the set of these centers. In order to control the sum of the $(Q-1)$-st powers of the radii of the covering balls, we are therefore led to establish the summability estimate
\begin{equation}\label{cardinality_summability}
 \sum_{k\ge1}2^{-k(Q-1)}\Card(\mathcal P_k)<\infty.
\end{equation}
As we will see in~\Cref{sec_dyadic_summability}, the estimate~\Cref{positive_weight_perimeter} yields a lower bound of $c_A b^{Q-1}$ for the perimeter of $E$ in each of these anisotropic balls. By disjointness, we will then obtain
\begin{equation*}
 2^{-k(Q-1)}\Card(\mathcal P_k)
 \le C_A\mu_E(\G).
\end{equation*}
The difficulty in summing over the scales is that disjointness at each scale does not prevent us from counting the same portion of the perimeter infinitely many times. To overcome this difficulty, we will compare families of anisotropic balls at different scales. In~\Cref{sec_dyadic_summability}, we will associate a weight with each anisotropic ball, and establish a weighted summability estimate (\Cref{sum}), from which~\Cref{cardinality_summability} follows. The proof relies on a recursive estimate (\Cref{descend}), which we prove in~\Cref{sec_weight_comparison}. There, we will exploit~\Cref{propagate} to control the decrease in the density gap at each center, and~\Cref{pack} to control the overlap of the balls at the new scales. Finally, in~\Cref{sec_end}, we will apply~\Cref{sum} to rule out~\Cref{tangent_condition} at $\mu_E$-almost every point, and hence to complete the proof of~\Cref{main}.

\subsection{The summability estimate}\label{sec_dyadic_summability}

To prove~\Cref{sum}, we shall compare a family of pairwise disjoint anisotropic balls with the family obtained by passing from the scales $a,b$ to $Ma,b/4$. In order to estimate the number of balls at the original scales in terms of the number of balls at the new scales, we must take into account that some of the balls may cease to satisfy the requirements on the density gap and the defect. For this reason, it is convenient to replace the cardinality of each family by a weighted sum. The advantage of introducing a weight is that we can quantitatively control its decrease under the change of scales. As explained in~\Cref{sec_packing}, the new balls may overlap. To estimate how many of them can meet a given one, we will exploit~\Cref{pack}, which requires a lower bound for the density gap in each of the corresponding original balls and an upper bound for the defect in the fixed new ball. We are thus led to associate with each anisotropic ball a \emph{weight} taking both quantities into account. We fix $M\ge M_0$ sufficiently large for~\Cref{pack} to hold. We further require that $4/\sqrt M\le1/2$, as explained after~\Cref{pack}. For the moment, we take $N\ge\max\{N_M,2/\varepsilon\}$, where $N_M\ge R$ is given by~\Cref{pack}. For every measurable function $f\colon\G\to[0,1]$, we set
\begin{equation}\label{weight}
 \omega(f)=\big(\mathcal G(f)-2/3-N\mathcal D_N(f)\big)_+.
\end{equation}
In particular, $0\le\omega(f)\le1/3$, and $\omega(f)>0$ implies both $\mathcal G(f)>2/3$ and $\mathcal D_N(f)<1/(3N)$. Recall from the discussion preceding~\Cref{propagate} that the rescalings $f$ and $f'$ of $\pE$ at the same center and at scales $a,b$ and $Ma,b/4$, respectively, satisfy
\begin{equation*}
 f=f'\circ\Psi_M\circ S,
\end{equation*}
where $S$ accounts for the change of direction. The advantage of~\Cref{weight} is that any loss of weight can be controlled by the defect at the new scales alone. Indeed, for every pair of measurable functions $f,f'\colon\G\to[0,1]$ satisfying this identity for some $S\in\mathcal U$, combining~\Cref{weight} with~\Cref{propagate} applied to $f'$, we obtain
\begin{equation}\label{weight_loss}
 \big(\omega(f)-\omega(f')\big)_+\le(C_M+N)\mathcal D_N(f').
\end{equation}
Since $N\ge R$, the supports of $\rho_-$ and $\rho_+$ are contained in $B_N$ by~\Cref{propagate}. Thus, by~\Cref{error_continuity,endpoints}, both the defect and the density gap are continuous with respect to convergence in $L^1(B_N)$, and hence so is the weight. We now seek a lower bound for the perimeter of $E$ in an anisotropic ball of positive weight. For this purpose, we shall apply the following lemma with $Z=Y$. In the proof of~\Cref{continue}, we will also need the estimate in all directions $Z\in\Gamma_{2/\varepsilon}$. Fix $\varphi_0\in\mathcal T(B_R)$ strictly positive on $B_{R/2}$.

\begin{lemma}\label{positive_pairing}
There exist $N_0\ge R$ and $c_*>0$, depending only on $\G$, $R$, $\varepsilon$, $\rho_\pm$ and $\varphi_0$, such that for every $N\ge N_0$ and every measurable function $f\colon\G\to[0,1]$ satisfying
\begin{equation*}
 \mathcal D_N(f)\le1/N,\qquad \mathcal G(f)\ge2/3,
\end{equation*}
we have
\begin{equation}\label{mass}
 \langle Zf,\varphi_0\rangle\ge c_*
 \qquad\text{for every }Z\in\Gamma_{2/\varepsilon}.
\end{equation}
\end{lemma}

\begin{proof}
Suppose by contradiction that the assertion is false. Then, for every positive integer $i$, we can find $N_i\ge\max\{R,i\}$, a measurable function $f_i\colon\G\to[0,1]$ and a direction $Z_i\in\Gamma_{2/\varepsilon}$ such that
\begin{equation*}
 \mathcal D_{N_i}(f_i)\le\frac1{N_i},\qquad
 \mathcal G(f_i)\ge\frac23,\qquad \langle Z_i f_i,\varphi_0\rangle<\frac1i.
\end{equation*}
Up to a subsequence, we have
\begin{equation*}
 f_i\stackrel{*}{\rightharpoonup}f\quad\text{in }L^\infty(\G),\qquad
 Z_i\longrightarrow Z\in\Gamma_{2/\varepsilon}.
\end{equation*}
Since $N_i\to\infty$ and $\mathcal D_{N_i}(f_i)\to0$, it follows from~\Cref{lem_defect_limits}\,\textup{(ii)} that $f$ satisfies~\Cref{exact_conditions}. Since $Z_i\varphi_0\to Z\varphi_0$ in $L^1(\G)$, passing to the limit yields
\begin{equation*}
 \mathcal G(f)\ge2/3,\qquad \langle Zf,\varphi_0\rangle\le0.
\end{equation*}
By~\Cref{exact_conditions}, $Zf=Yf$ is a nonnegative Radon measure. Since $\varphi_0$ is strictly positive on $B_{R/2}$, we deduce that $Yf$ vanishes on this ball. Thus, all horizontal derivatives of $f$ vanish on $B_{R/2}$ and, by taking iterated brackets in the sense of distributions, so do all its first derivatives. Hence $f$ is constant almost everywhere on this ball, which contains the supports of both probability densities by~\Cref{propagate}. Consequently, $\mathcal G(f)=0$, a contradiction.
\end{proof}

From now on, we fix $N\ge\max\{N_M,N_0,2/\varepsilon\}$. In particular, by~\Cref{weight}, \Cref{positive_pairing} applies whenever $\omega(f)>0$. Throughout this section, $c$ and $C$ denote positive constants which may depend on $M$ and $N$, but are independent of $E$ and the scales. We now apply~\Cref{positive_pairing} to the rescalings of $\pE$. Fix $a\ge b>0$, a center $q\in\G$ and a unit vector $\nu\in V_1$. Given $\varphi\in C_c^\infty(\G)$, we set
\begin{equation*}
 f(g)=\pE(q\ast\Lambda_{\nu,a,b}(g)),\qquad
 \widehat\varphi(x)=\varphi\big(\Lambda_{\nu,a,b}^{-1}(q^{-1}\ast x)\big).
\end{equation*}
We call $\omega(f)$ the weight of the anisotropic ball $\mathcal B_R(q,\nu;a,b)$. Observe that, even when $a=b$ and this ball coincides with $B(q,Rb)$, its weight may depend on $\nu$ through $R_\nu$. Since $\Lambda_{\nu,a,b}$ is a graded automorphism, the change of variables $x=q\ast\Lambda_{\nu,a,b}(g)$ gives, for every $Z\in V_1$,
\begin{equation}\label{normalization}
 \langle Zf,\varphi\rangle
 =\frac1{J_{a,b}}\int_{\G}\widehat\varphi\,\langle\Lambda_{\nu,a,b}Z,\nu_E\rangle\dd\mu_E.
\end{equation}
Suppose now that $\omega(f)>0$. Since $\Lambda_{\nu,a,b}Y=b\nu$, taking $Z=Y$ and $\varphi=\varphi_0$ in~\Cref{normalization} and using~\Cref{mass}, we obtain
\begin{equation}\label{positive_weight_perimeter}
 c_*\le\langle Yf,\varphi_0\rangle
 =\frac b{J_{a,b}}\int_{\G}\widehat\varphi_0\langle\nu,\nu_E\rangle\dd\mu_E
 \le\frac b{J_{a,b}}\,\mu_E(\mathcal B_R(q,\nu;a,b)).
\end{equation}
Thus, the perimeter of $E$ in every anisotropic ball of positive weight is at least $c_*J_{a,b}/b$, independently of its center and direction. This suggests multiplying each weight by $J_{a,b}/b$ to compare the sum over pairwise disjoint balls with the perimeter of $E$. In order to control the loss of weight under a change of scales, we will introduce the additional factor $(b/a)^2$, and set
\begin{equation}\label{cost}
 \mathcal E(a,b)=\left(\frac ba\right)^2\frac{J_{a,b}}b=\frac b{a^2}J_{a,b}.
\end{equation}
The reason for this choice will become clear in the proof of~\Cref{continue}. Consider a finite set of centers $\mathcal P\subseteq\G$ and, for every $q\in\mathcal P$, choose a unit vector $\nu(q)\in V_1$. We denote by $f_q$ the rescaling of $\pE$ associated with the anisotropic ball $\mathcal B_R(q,\nu(q);a,b)$. In~\Cref{sec_end}, we will need to estimate the number of pairwise disjoint anisotropic balls of scales $a,b$ whose weight is bounded below by a fixed positive constant. To this end, we set
\begin{equation}\label{family_weight}
 P(a,b)=\mathcal E(a,b)\sup\sum_{q\in\mathcal P}\omega(f_q),
\end{equation}
where the supremum is taken over all choices of centers and directions for which the anisotropic balls $\mathcal B_R(q,\nu(q);a,b)$ are pairwise disjoint. To understand the relationship between~\Cref{family_weight} and~\Cref{cardinality_summability}, observe that $D_{Ab,b}=\delta_b\circ\Delta_A$, and hence $J_{Ab,b}=b^QJ_{A,1}$ for every $A\ge1$ and $b>0$. Thus, by~\Cref{cost},
\begin{equation}\label{fixed_ratio_cost}
 \mathcal E(Ab,b)=\frac{J_{A,1}}{A^2}b^{Q-1}.
\end{equation}
Consequently, if the balls $\mathcal B_R(q,\nu(q);Ab,b)$, $q\in\mathcal P$, are pairwise disjoint and their weights are bounded from below by a fixed positive constant, then
\begin{equation*}
 b^{Q-1}\Card(\mathcal P)\le C_A P(Ab,b),
\end{equation*}
where $C_A$ also depends on the lower bound for the weights. In order to prove~\Cref{cardinality_summability}, it therefore suffices to establish the summability of $P(Ab,b)$ over the dyadic scales $b=2^{-k}$, with $k\ge1$. In fact, we will prove a stronger estimate, involving all $k\in\mathbb Z$. In computing the supremum in~\Cref{family_weight}, we may clearly restrict ourselves to balls of positive weight. Since the balls are pairwise disjoint and $\omega(f_q)\le1/3$ for every $q\in\mathcal P$, it follows from~\Cref{positive_weight_perimeter,cost} that
\begin{equation}\label{one_scale}
 P(a,b)\le C\left(\frac ba\right)^2\mu_E(\G).
\end{equation}
For each fixed $A\ge1$, \Cref{one_scale} gives a uniform bound for the individual terms of the series. In the following proposition, we estimate their sum.

\begin{proposition}\label{sum}
There exists a constant $C>0$ such that, for every set $E\subseteq\G$ of finite horizontal perimeter and every $A\ge1$,
\begin{equation}\label{packing_sum}
 \sum_{k\in\mathbb Z}P(A2^{-k},2^{-k})\le C(1+\log A)\mu_E(\G).
\end{equation}
\end{proposition}

We shall deduce~\Cref{sum} from a recursive estimate relating $P(a,b)$ to $P(a',b')$, where
\begin{equation}\label{levels}
 a'=Ma,\qquad b'=b/4.
\end{equation}
Our aim is to estimate $P(a,b)$ from above in terms of $P(a',b')$. However, a ball of positive weight at scales $a,b$ may have smaller or even zero weight at scales $a',b'$. We therefore need to control both the sum of the new weights and the possible loss of weight at the individual centers. The main point of the following lemma is that the contribution of the latter can be controlled by an increment of a suitable nondecreasing function bounded from above by the perimeter of $E$.

\begin{lemma}\label{descend}
There exist constants $0<c<1<C$ such that, for every set $E\subseteq\G$ of finite horizontal perimeter, there exists a nondecreasing function
\begin{equation*}
 T\colon(0,\infty)\to[0,\mu_E(\G)]
\end{equation*}
such that, for every $a\ge b>0$,
\begin{equation}\label{density_decay}
 P(a,b)\le C\bigg[T\bigg(\frac Ca\bigg)-T\bigg(c\frac b{a^2}\bigg)\bigg]
             +\frac12P(Ma,b/4).
\end{equation}
\end{lemma}

We defer the proof of~\Cref{descend} to~\Cref{sec_weight_comparison}.

\begin{proof}[Proof of \Cref{sum}]
Let $T$ be as in~\Cref{descend}. For every $A\ge1$ and every positive integer $n$, set
\begin{equation*}
 S_n(A)=\sup_{j\in\mathbb Z}\sum_{k=j}^{j+n-1}P(A2^{-k},2^{-k}).
\end{equation*}
By~\Cref{one_scale}, we have $S_n(A)\le Cn\mu_E(\G)$, uniformly in $A\ge1$. For $b=2^{-k}$ and $a=Ab$, the ratio of the two arguments of $T$ in~\Cref{density_decay} is $CA/c$. Let $\ell$ be the least integer such that $2^\ell\ge CA/c$. By the monotonicity of $T$, for every $j\in\mathbb Z$ we have
\begin{equation}\label{dyadic_increments}
 \begin{split}
 \sum_{k=j}^{j+n-1}\left[T\left(\frac{C2^k}{A}\right)-T\left(\frac{c2^k}{A^2}\right)\right]
 &\le\sum_{k=j}^{j+n-1}\left[T\left(\frac{c2^{k+\ell}}{A^2}\right)-T\left(\frac{c2^k}{A^2}\right)\right]\\
 &=\sum_{k=j+n}^{j+n+\ell-1}T\left(\frac{c2^k}{A^2}\right)
 -\sum_{k=j}^{j+\ell-1}T\left(\frac{c2^k}{A^2}\right)\\
 &
 \le\ell\mu_E(\G).
 \end{split}
\end{equation}
Observe that $\ell\le C(1+\log A)$. Moreover, by~\Cref{levels}, $b'=2^{-(k+2)}$ and $a'/b'=4MA$. Thus,
\begin{equation*}
 \sum_{k=j}^{j+n-1}P(MA2^{-k},2^{-(k+2)})
 =\sum_{k=j+2}^{j+n+1}P(4MA2^{-k},2^{-k})
 \le S_n(4MA).
\end{equation*}
Summing~\Cref{density_decay} with $a=A2^{-k}$ and $b=2^{-k}$ over $k=j,\ldots,j+n-1$, using~\Cref{dyadic_increments} and taking the supremum over $j\in\mathbb Z$, we obtain
\begin{equation}\label{dyadic_recursion}
 S_n(A)\le C(1+\log A)\mu_E(\G)+\frac12 S_n(4MA).
\end{equation}
Iterating~\Cref{dyadic_recursion}, for every positive integer $i$ we obtain
\begin{equation*}
 \begin{split}
 S_n(A)\le{}& C\mu_E(\G)\sum_{h=0}^{i-1}2^{-h}\big(1+\log A+h\log(4M)\big)+2^{-i}S_n((4M)^iA).
 \end{split}
\end{equation*}
By~\Cref{one_scale}, the remainder $2^{-i}S_n((4M)^iA)$ is bounded by $C2^{-i}n\mu_E(\G)$. Thus, letting $i\to\infty$ for fixed $n$ and recalling that $M$ is fixed, we obtain
\begin{equation*}
 S_n(A)\le C(1+\log A)\mu_E(\G),
\end{equation*}
uniformly in $n$. Since the sum over $k=-j,\ldots,j$ is bounded by $S_{2j+1}(A)$, letting $j\to\infty$ proves~\Cref{packing_sum}.
\end{proof}

\subsection{Proof of the recursive estimate}\label{sec_weight_comparison}

We turn to the proof of~\Cref{descend}. In passing from the scales $a,b$ to $a',b'$ as in~\Cref{levels}, we will use a Lipschitz continuous vector field $\mathbf U\colon\G\to V_1$ of norm at most one to determine, at each center, whether to introduce a new anisotropic ball and, if so, its direction. As we shall see in~\Cref{continue}, whenever the weight decreases at a center $q$, we can suitably modify $\mathbf U$ near $q$ so that the resulting increase in
\begin{equation*}
 \int_{\G}\langle\mathbf U,\nu_E\rangle\dd\mu_E
\end{equation*}
controls the loss of weight multiplied by $\mathcal E(a,b)$. These modifications will preserve the bound $|\mathbf U|\le1$, but may increase the Lipschitz constant of $\mathbf U$. For every $t>0$, we therefore set
\begin{equation*}
 T(t)=\sup\left\{\int_{\G}\langle\mathbf U,\nu_E\rangle\dd\mu_E:
 \mathbf U\colon\G\to V_1,\ |\mathbf U|\le1,\ \operatorname{Lip}(\mathbf U)\le t\right\}.
\end{equation*}
Clearly, $T$ is nondecreasing and $0\le T(t)\le\mu_E(\G)$ for every $t>0$. Fix now $a\ge b>0$, and let $a',b'$ be as in~\Cref{levels}. We first consider a single anisotropic ball $\mathcal B_R(q,\nu;a,b)$ of positive weight, and denote by $f$ the corresponding rescaling of $\pE$. Let $\mathbf U\colon\G\to V_1$ be a vector field satisfying
\begin{equation}\label{incoming_field}
 |\mathbf U|\le1,\qquad \operatorname{Lip}(\mathbf U)\le c\,b/a^2,
\end{equation}
where $c>0$ will be chosen sufficiently small. Set $v=\mathbf U(q)$. Whenever $|v|\ge1/2$, we write $\nu'=v/|v|$. We introduce a new anisotropic ball at $q$ precisely when
\begin{equation}\label{close_normal}
 |v|\ge\frac12,\qquad |\nu'-\nu|<\varepsilon\frac ba.
\end{equation}
In this case, the new ball has direction $\nu'$ and scales $a',b'$, and we denote by $f'$ the corresponding rescaling of $\pE$. We write $\omega_q=\omega(f)$ for the original weight, and set $\omega'_q=\omega(f')$ if~\Cref{close_normal} holds, and $\omega'_q=0$ otherwise. In either case,
\begin{equation}\label{weight_decomposition}
 \omega_q\le(\omega_q-\omega'_q)_++\omega'_q.
\end{equation}
The following lemma shows how to modify $\mathbf U$ near $q$ to control the loss of weight $(\omega_q-\omega'_q)_+$.

\begin{lemma}\label{continue}
If the constant $c$ in~\Cref{incoming_field} is sufficiently small, there exists a vector field $\mathbf V_q\colon\G\to V_1$ such that
\begin{equation}\label{continued}
 \begin{split}
 &|\mathbf U+\mathbf V_q|\le1,\qquad \operatorname{Lip}(\mathbf V_q)\le C/a,\\
 &\mathcal E(a,b)(\omega_q-\omega'_q)_+
 \le C\int_{\G}\langle\mathbf V_q,\nu_E\rangle\dd\mu_E.
 \end{split}
\end{equation}
The support of $\mathbf V_q$ is contained in $\mathcal B_N(q,\nu';a',b')$ if~\Cref{close_normal} holds, and in $\mathcal B_R(q,\nu;a,b)$ otherwise.
\end{lemma}

\begin{proof}
If $\omega_q\le\omega'_q$, we take $\mathbf V_q=0$. Assume therefore that $\omega_q>\omega'_q$. We will take $\mathbf V_q$ to be a positive multiple of $\widehat\varphi\,w$, where $w\in V_1$ and $\varphi$ is a nonnegative test function. To preserve the norm bound when $|v|\ge1/2$, we shall also require $\langle v,w\rangle\le-b/8$. Suppose first that~\Cref{close_normal} fails. In order to apply~\Cref{mass}, we take $\varphi=\varphi_0$ and seek $w=\Lambda_{\nu,a,b}Z$ with $Z\in\Gamma_{2/\varepsilon}$. If $|v|<1/2$, it suffices to take $Z=Y$. If $|v|\ge1/2$, the second inequality in~\Cref{close_normal} must fail, so that $|\nu'-\nu|\ge\varepsilon b/a$. We set
\begin{equation*}
 w=\frac{b(\nu-\nu')}{1-\langle\nu',\nu\rangle},\qquad Z=\Lambda_{\nu,a,b}^{-1}w.
\end{equation*}
Then $\langle w,\nu\rangle=b$, $\langle v,w\rangle=-b|v|\le-b/2$ and, by the definition of $\Lambda_{\nu,a,b}$,
\begin{equation*}
 \langle Z,Y\rangle=1,\qquad
 |Z-Y|\le\frac{|w|}a=\frac{2b}{a|\nu'-\nu|}\le\frac2{\varepsilon}.
\end{equation*}
In either case, $Z\in\Gamma_{2/\varepsilon}$, so that $\langle Zf,\varphi_0\rangle\ge c_*$ by~\Cref{mass}. Suppose now that~\Cref{close_normal} holds. As in~\Cref{sec_changes_of_scale}, we have
\begin{equation*}
 \Lambda_{\nu',a',b'}^{-1}\circ\Lambda_{\nu,a,b}=\Psi_M\circ S,\qquad
 S=\Lambda_{\nu',a,b}^{-1}\circ\Lambda_{\nu,a,b}.
\end{equation*}
By~\Cref{admissible_frame_change,close_normal}, we have $S\in\mathcal U$. Since $f=f'\circ\Psi_M\circ S$ and $\omega_q>\omega'_q$, it follows from~\Cref{weight_loss} that $\mathcal D_N(f')>0$. By the definition of the defect, we can therefore choose $Z\in-\Gamma_N$ and $\varphi\in\mathcal T(B_N)$ such that
\begin{equation}\label{defect_test}
 \langle Zf',\varphi\rangle\ge\tfrac12\mathcal D_N(f')
 \ge\frac{\omega_q-\omega'_q}{2(C_M+N)}.
\end{equation}
We now set
\begin{equation*}
 w=\Lambda_{\nu',a',b'}Z,\qquad
 \widehat\varphi(x)=\varphi\big(\Lambda_{\nu',a',b'}^{-1}(q^{-1}\ast x)\big).
\end{equation*}
Since $v=|v|\nu'$ and $Z\in-\Gamma_N$, we have
\begin{equation*}
 \langle v,w\rangle=b'|v|\langle Z,Y\rangle=-b'|v|\le-b/8.
\end{equation*}
Since $N\ge\max\{R,2/\varepsilon\}$, in both cases we have $|Z|\le\sqrt{1+N^2}$ and $\varphi\in\mathcal T(B_N)$. Consequently,
\begin{equation*}
 |w|\le Ca,\qquad \operatorname{Lip}(\widehat\varphi)\le\frac4b,\qquad
 \spt\widehat\varphi\subseteq B(q,Na').
\end{equation*}
By~\Cref{incoming_field}, $|\mathbf U(x)-v|\le cMN\,b/a$ for every $x\in\spt\widehat\varphi$. Hence, for $c$ sufficiently small, we have
\begin{equation*}
 \left.
 \begin{aligned}
  |\mathbf U|&\le3/4 &&\text{if }|v|<1/2,\\
  \langle\mathbf U,w\rangle&\le-b/16 &&\text{if }|v|\ge1/2
 \end{aligned}
 \right\}
 \qquad\text{on }\spt\widehat\varphi.
\end{equation*}
In both cases, we set
\begin{equation}\label{local_modification}
 \mathbf V_q=\tau\frac b{a^2}\widehat\varphi\,w,
\end{equation}
where $\tau>0$ will be chosen sufficiently small. If $|v|\ge1/2$, expanding the square and using $0\le\widehat\varphi\le1$, we obtain
\begin{equation*}
 |\mathbf U+\mathbf V_q|^2
 \le 1+\tau\left(\frac ba\right)^2\widehat\varphi
 \left(-\frac18+C\tau\right).
\end{equation*}
If $|v|<1/2$, then $|\mathbf U+\mathbf V_q|\le3/4+C\tau$ on $\spt\widehat\varphi$. We can therefore fix $\tau>0$ sufficiently small so that $|\mathbf U+\mathbf V_q|\le1$ throughout $\G$. By~\Cref{local_modification}, $\spt\mathbf V_q\subseteq\spt\widehat\varphi$, which, by the choice of $\varphi$, is contained in $\mathcal B_N(q,\nu';a',b')$ if~\Cref{close_normal} holds, and in $\mathcal B_R(q,\nu;a,b)$ otherwise. Moreover, $\operatorname{Lip}(\mathbf V_q)\le C\tau/a$. We can now see the role of the factor $(b/a)^2$ introduced in~\Cref{cost}. Indeed, when $|v|\ge1/2$, the coefficient $b/a^2$ in~\Cref{local_modification} allows us to absorb the quadratic term in the expansion of $|\mathbf U+\mathbf V_q|^2$ into the linear one, uniformly in $a,b$. On the other hand, multiplying this coefficient by the Jacobian $J_{a,b}$ gives precisely
\begin{equation*}
 \frac b{a^2}J_{a,b}=\left(\frac ba\right)^2\frac{J_{a,b}}b=\mathcal E(a,b).
\end{equation*}
Thus, by~\Cref{normalization,local_modification}, we obtain
\begin{equation*}
 \begin{split}
 \int_{\G}\langle\mathbf V_q,\nu_E\rangle\dd\mu_E=\tau\mathcal E(a,b)
 \begin{cases}
  \langle Zf,\varphi_0\rangle & \text{if~\Cref{close_normal} fails},\\[4pt]
  \displaystyle\frac{J_{a',b'}}{J_{a,b}}\langle Zf',\varphi\rangle & \text{otherwise}.
 \end{cases}
 \end{split}
\end{equation*}
In the first case, \Cref{continued} follows from~\Cref{mass} and the bound $\omega_q\le1/3$. In the second case, it follows from~\Cref{defect_test}, since $J_{a',b'}/J_{a,b}=1/J_{1/M,4}$ is fixed.
\end{proof}

\begin{proof}[Proof of \Cref{descend}]
Fix $c>0$ so small that~\Cref{continue} holds and $32cM^2N\le\varepsilon$. Let $\mathbf U$ satisfy~\Cref{incoming_field}, and consider a finite family of pairwise disjoint anisotropic balls as in~\Cref{family_weight}, with $\omega_q=\omega(f_q)>0$ for every $q\in\mathcal P$. For every $q\in\mathcal P$, choose $\mathbf V_q$ as in~\Cref{continue}, and set $\Lambda_q=\Lambda_{\nu(q),a,b}$. For every $q\in\mathcal P$ satisfying~\Cref{close_normal}, denote the new direction and the corresponding rescaling by $\nu'(q)$ and $f'_q$, respectively, and set $\Lambda'_q=\Lambda_{\nu'(q),a',b'}$. We denote by $k_N$ the largest number of balls of the form $q\ast\Lambda'_q(B_N)$ meeting any one of them, including the ball itself. We define $k_R^+$ analogously for the balls $q\ast\Lambda'_q(B_R)$ with $\omega'_q>0$. We set either number equal to zero if the corresponding family is empty. We will use the bound on $k_N$ to estimate the total loss of weight, and the bound on $k_R^+$ to estimate the sum of the new weights. Since $R\le N$, whenever two new balls of radius $R$ intersect, so do the corresponding new balls of radius $N$. Fix a center $q_0\in\mathcal P$ satisfying~\Cref{close_normal}, and consider all the centers $q\in\mathcal P$ satisfying~\Cref{close_normal} such that
\begin{equation*}
 \big(q\ast\Lambda'_q(B_N)\big)\cap\big(q_0\ast\Lambda'_{q_0}(B_N)\big)\ne\varnothing.
\end{equation*}
By~\Cref{sec_anisotropic_balls}, the two balls are contained in $B(q,Na')$ and $B(q_0,Na')$, respectively, whence $d(q,q_0)\le2Na'$. By~\Cref{close_normal}, $|\mathbf U|\ge1/2$ at both centers. Observe that, for every pair of nonzero vectors $u,v\in V_1$,
\begin{equation*}
 \left|\frac{u}{|u|}-\frac{v}{|v|}\right|
 \le\frac{|u-v|+\big||u|-|v|\big|}{|u|}\le\frac{2|u-v|}{|u|}.
\end{equation*}
Hence, recalling~\Cref{levels,incoming_field}, we obtain
\begin{equation*}
 \begin{split}
 |\nu'(q)-\nu'(q_0)|\le4\operatorname{Lip}(\mathbf U)d(q,q_0)
 \le8cMN\frac ba=32cM^2N\frac{b'}{a'}\le\varepsilon\frac{b'}{a'}.
 \end{split}
\end{equation*}
Using also~\Cref{close_normal}, we obtain
\begin{equation*}
 \begin{split}
 |\nu(q)-\nu'(q_0)|\le|\nu(q)-\nu'(q)|+|\nu'(q)-\nu'(q_0)|
 \le\varepsilon\frac ba+\varepsilon\frac{b'}{a'}\le2\varepsilon\frac ba.
 \end{split}
\end{equation*}
As in~\Cref{packing_change_of_direction}, we set $S_q=\Lambda_{\nu'(q_0),a,b}^{-1}\circ\Lambda_q$. Applying~\Cref{admissible_frame_change} at scales $a',b'$ and $a,b$, respectively, we deduce that both $(\Lambda'_{q_0})^{-1}\circ\Lambda'_q$ and $S_q$ belong to $\mathcal U$. Hence, recalling the definition of $\Psi_M$, we obtain
\begin{equation}\label{relative_frames}
 \operatorname{Lip}\big((\Lambda'_{q_0})^{-1}\circ\Lambda'_q\big)\le2,\qquad
 (\Lambda'_{q_0})^{-1}\circ\Lambda_q=\Psi_M\circ S_q.
\end{equation}
As in the discussion preceding~\Cref{pack}, we apply the map
\begin{equation*}
 x\longmapsto(\Lambda'_{q_0})^{-1}(q_0^{-1}\ast x)
\end{equation*}
to the balls $q\ast\Lambda'_q(B_N)$ and $q\ast\Lambda_q(B_R)$. We denote by $h_q$ the image of $q$. This map sends $q_0\ast\Lambda'_{q_0}(B_N)$ onto $B_N$ and, by~\Cref{relative_frames}, $q\ast\Lambda'_q(B_N)$ into $B(h_q,2N)$. Thus, $B_N\cap B(h_q,2N)\ne\varnothing$, whence $h_q\in B_{3N}$. Similarly, if
\begin{equation*}
 \big(q\ast\Lambda'_q(B_R)\big)\cap\big(q_0\ast\Lambda'_{q_0}(B_R)\big)\ne\varnothing,
\end{equation*}
we obtain $h_q\in B_{3R}$. The images of the balls $q\ast\Lambda_q(B_R)$ are pairwise disjoint. Moreover, by~\Cref{relative_frames}, we have
\begin{equation}\label{old_boxes}
 \begin{split}
 q\ast\Lambda_q(B_R)&\longmapsto h_q\ast(\Psi_M\circ S_q)(B_R),\\
 f_q(g)&=f'_{q_0}\big(h_q\ast(\Psi_M\circ S_q)(g)\big)
 \end{split}
\end{equation}
for every $g\in\G$. We first estimate $k_N$, which we may assume to be positive. Choose $q_0$ so that exactly $k_N$ balls of the form $q\ast\Lambda'_q(B_N)$ meet $q_0\ast\Lambda'_{q_0}(B_N)$. As in the discussion preceding~\Cref{pack}, since $h_q\in B_{3N}$ and $\operatorname{Lip}(\Psi_M\circ S_q)\le8$, we have
\begin{equation*}
 h_q\ast(\Psi_M\circ S_q)(B_R)\subseteq B(h_q,8R)\subseteq B_{3N+8R}.
\end{equation*}
Moreover, since $|\det S_q|=1$, each of the $k_N$ pairwise disjoint sets in~\Cref{old_boxes} has volume $J_{1/M,4}|B_R|$. Consequently,
\begin{equation*}
 k_N J_{1/M,4}|B_R|\le|B_{3N+8R}|,
\end{equation*}
whence
\begin{equation}\label{overlap_bounds}
 J_{1/M,4}k_N\le\frac{|B_{3N+8R}|}{|B_R|}=\left(\frac{3N+8R}{R}\right)^Q.
\end{equation}
We now estimate $k_R^+$, which we may likewise assume to be positive. Choose $q_0$ with $\omega'_{q_0}>0$ so that exactly $k_R^+$ balls of the form $q\ast\Lambda'_q(B_R)$ with $\omega'_q>0$ meet $q_0\ast\Lambda'_{q_0}(B_R)$. For every such $q$, we have $h_q\in B_{3R}$ and $S_q\in\mathcal U$. Moreover, since $\omega'_{q_0}>0$ and $\omega_q>0$, it follows from~\Cref{weight,old_boxes} that
\begin{equation*}
 \mathcal D_N(f'_{q_0})\le\frac1N,\qquad
 \mathcal G\big(f'_{q_0}(h_q\ast(\Psi_M\circ S_q)(\cdot))\big)=\mathcal G(f_q)>\frac23.
\end{equation*}
We can therefore apply~\Cref{pack} to $f'_{q_0}$ and the $k_R^+$ distinct centers $h_q$, obtaining
\begin{equation}\label{positive_overlap_bound}
 J_{1/M,4}k_R^+\le M^{-5/2}.
\end{equation}
As observed at the beginning of~\Cref{sec_packing}, a finite family in which each ball meets at most $D$ members, including itself, can be partitioned into at most $D$ subfamilies of pairwise disjoint balls. Indeed, we assign the balls one at a time. Since each ball meets at most $D-1$ previously assigned balls, at least one of the $D$ subfamilies is available. Applying this observation to the balls $q\ast\Lambda'_q(B_N)$, we partition the centers $q\in\mathcal P$ satisfying~\Cref{close_normal} into at most $k_N$ subfamilies. Since the balls $q\ast\Lambda_q(B_R)$ are pairwise disjoint, we can group all the remaining centers into a single additional subfamily. Thus, by~\Cref{continue}, we obtain a partition of $\mathcal P$ into at most $k_N+1$ subfamilies $\mathcal A$ such that the supports of the vector fields $\mathbf V_q$, with $q\in\mathcal A$, are pairwise disjoint. For every such subfamily $\mathcal A$, we set
\begin{equation*}
 \widetilde{\mathbf U}=\mathbf U+\sum_{q\in\mathcal A}\mathbf V_q.
\end{equation*}
Since the supports of the vector fields $\mathbf V_q$ are pairwise disjoint, at most one term of the sum is nonzero at any given point, and at most two terms contribute to the difference at any pair of points. Thus, by~\Cref{incoming_field,continued},
\begin{equation*}
 |\widetilde{\mathbf U}|\le1,\qquad \operatorname{Lip}(\widetilde{\mathbf U})\le\frac Ca.
\end{equation*}
In particular, by the definition of $T$,
\begin{equation*}
 \int_{\G}\langle\widetilde{\mathbf U},\nu_E\rangle\dd\mu_E\le T(C/a).
\end{equation*}
Summing~\Cref{continued} over $q\in\mathcal A$, we obtain
\begin{equation*}
 \begin{split}
 \mathcal E(a,b)\sum_{q\in\mathcal A}(\omega_q-\omega'_q)_+
 \le C\int_{\G}\langle\widetilde{\mathbf U}-\mathbf U,\nu_E\rangle\dd\mu_E\le C\left[T(C/a)-\int_{\G}\langle\mathbf U,\nu_E\rangle\dd\mu_E\right].
 \end{split}
\end{equation*}
Since $k_N+1\le C$ by~\Cref{overlap_bounds}, summing over all the subfamilies and enlarging $C$ if necessary, we obtain
\begin{equation}\label{total_gain}
 \mathcal E(a,b)\sum_{q\in\mathcal P}(\omega_q-\omega'_q)_+
 \le C\left[T(C/a)-\int_{\G}\langle\mathbf U,\nu_E\rangle\dd\mu_E\right].
\end{equation}
We now estimate the sum of the new weights. Since the balls $q\ast\Lambda'_q(B_R)$ with $\omega'_q>0$ need not be pairwise disjoint, we cannot apply~\Cref{family_weight} directly to the whole family. Arguing as above, we can partition this family into at most $k_R^+$ subfamilies of pairwise disjoint balls. Applying~\Cref{family_weight} to each subfamily, we obtain
\begin{equation}\label{new_weight_sum}
 \mathcal E(a',b')\sum_{q\in\mathcal P}\omega'_q\le k_R^+P(a',b').
\end{equation}
In order to combine~\Cref{total_gain,new_weight_sum}, we need to replace $\mathcal E(a',b')$ by $\mathcal E(a,b)$. Since $D_{a,b}=D_{a',b'}\circ\Psi_M$, it follows from~\Cref{cost,levels} that
\begin{equation}\label{cost_ratio}
 \frac{\mathcal E(a,b)}{\mathcal E(a',b')}=4M^2 J_{1/M,4}.
\end{equation}
Consequently, using also~\Cref{positive_overlap_bound}, we obtain
\begin{equation}\label{new_weights}
 \begin{split}
 \mathcal E(a,b)\sum_{q\in\mathcal P}\omega'_q
 &\le4M^2 J_{1/M,4}k_R^+P(a',b')\\
 &\le\frac4{\sqrt M}P(a',b').
 \end{split}
\end{equation}
Summing~\Cref{weight_decomposition} over $q\in\mathcal P$, and using~\Cref{total_gain,new_weights}, together with $4/\sqrt M\le1/2$, we obtain
\begin{equation*}
 \mathcal E(a,b)\sum_{q\in\mathcal P}\omega_q
 +C\int_{\G}\langle\mathbf U,\nu_E\rangle\dd\mu_E
 \le C T(C/a)+\frac12P(a',b').
\end{equation*}
Since the weights $\omega_q$ are independent of $\mathbf U$, we can take the supremum first over all vector fields satisfying~\Cref{incoming_field}, and then over all choices of centers and directions in~\Cref{family_weight}. This proves~\Cref{density_decay}.
\end{proof}

\subsection{Proof of the blow-up theorem}\label{sec_end}

We now apply~\Cref{sum} to rule out~\Cref{tangent_condition} at $\mu_E$-almost every point of the reduced boundary of $E$. Along the sequence of anisotropic balls described at the beginning of this section, the density gap converges to one and the defect to zero. Hence, by~\Cref{weight}, the weights converge to $1/3$. In the covering argument below, it will therefore suffice to consider anisotropic balls of weight at least $1/6$.

\begin{proof}[Proof of \Cref{main}]
By the localization argument of~\Cref{sec_tangents}, it suffices to prove the theorem for sets of finite horizontal perimeter. Let $E\subseteq\G$ be such a set. We first prove~\Cref{tangent_inclusion}. Fix a positive integer $A$, and denote by $\mathcal N_A$ the set of points $p\in\G$ for which, at infinitely many dyadic scales $b=2^{-k}$ with $k\ge1$, there exists an anisotropic ball of scales $Ab,b$ and weight at least $1/6$ with center in $\overline B(p,2b)$. We claim that
\begin{equation*}
 \mathcal S^{Q-1}(\mathcal N_A)=0.
\end{equation*}
To this end, for every integer $k\ge1$, set $b=2^{-k}$ and $a=Ab$. We consider all finite sets $\mathcal P\subseteq\G$ of centers at mutual distance at least $2Ra$ such that, for every $q\in\mathcal P$, there exists a unit vector $\nu(q)\in V_1$ for which the anisotropic ball $\mathcal B_R(q,\nu(q);a,b)$ has weight $\omega(f_q)\ge1/6$. Since $\mathcal B_R(q,\nu(q);a,b)\subseteq B(q,Ra)$ for every $q\in\mathcal P$, the anisotropic balls are pairwise disjoint. Thus, by~\Cref{family_weight,one_scale},
\begin{equation*}
 \frac16\mathcal E(a,b)\Card(\mathcal P)
 \le\mathcal E(a,b)\sum_{q\in\mathcal P}\omega(f_q)
 \le P(a,b)<\infty.
\end{equation*}
Among all such sets, we may therefore choose a set $\mathcal P_k$ of maximum cardinality, possibly empty. Summing over $k\ge1$ and using~\Cref{fixed_ratio_cost,packing_sum}, we obtain
\begin{equation}\label{dyadic_cardinality}
 \begin{split}
 \sum_{k\ge1}(A2^{-k})^{Q-1}\Card(\mathcal P_k)
 \le\frac{6A^{Q+1}}{J_{A,1}}\sum_{k\ge1}P(A2^{-k},2^{-k})<\infty.
 \end{split}
\end{equation}
Fix $k\ge1$, and let $q\in\G$ be such that $\mathcal B_R(q,\nu;a,b)$ has weight at least $1/6$ for some unit vector $\nu\in V_1$. There exists $q_0\in\mathcal P_k$ such that $d(q,q_0)<2Ra$, since otherwise we could add $q$ to $\mathcal P_k$, contrary to the choice of $\mathcal P_k$. Since $R>2$ and $a\ge b$, we have
\begin{equation*}
 \overline B(q,2b)\subseteq B(q_0,2Ra+2b)\subseteq B(q_0,3Ra).
\end{equation*}
It follows from the definition of $\mathcal N_A$ that, for every positive integer $k_0$,
\begin{equation*}
 \mathcal N_A\subseteq\bigcup_{k\ge k_0}\bigcup_{q\in\mathcal P_k}B(q,3RA2^{-k}).
\end{equation*}
By~\Cref{dyadic_cardinality}, the sum of the $(Q-1)$-st powers of the radii of these balls is
\begin{equation*}
 (3R)^{Q-1}\sum_{k\ge k_0}(A2^{-k})^{Q-1}\Card(\mathcal P_k)
 \longrightarrow0\qquad\text{as }k_0\to\infty.
\end{equation*}
Hence $\mathcal S^{Q-1}(\mathcal N_A)=0$, as claimed. By~\Cref{prop_tangents}, we have
\begin{equation*}
 \mu_E\left(\bigcup_{A=1}^{\infty}\mathcal N_A\right)=0.
\end{equation*}
Fix now a point $p\in\partial_{\hhh}^*E$ at which~\Cref{tangent_condition} holds. To conclude the proof of~\Cref{tangent_inclusion}, it suffices to show that $p\in\mathcal N_A$ for some positive integer $A$. Suppose by contradiction that this is not the case. Then, for every positive integer $A$, there exists $k_0=k_0(p,A)$ such that
\begin{equation}\label{small_weights}
 \omega\big(\pE(q\ast\Lambda_{\nu,Ab,b}(\cdot))\big)<\frac16
\end{equation}
for every dyadic scale $b=2^{-k}$ with $k\ge k_0$, every $q\in\overline B(p,2b)$ and every unit vector $\nu\in V_1$. Set $\nu=\nu_E(p)$. In order to apply~\Cref{small_weights}, we first show that the tangent $F$ in~\Cref{tangent_condition} can be chosen along a sequence of dyadic scales. Given $r>0$, choose a dyadic number $b$ such that $r\le b<2r$. Since $E_{p,r}=\delta_{b/r}(E_{p,b})$ and $H_\nu$ is invariant under group dilations, for every $L>0$ we have
\begin{equation}\label{dyadic_comparison}
 \begin{split}
 |B_L\cap H_\nu\cap E_{p,r}^c|
 =\left(\frac br\right)^Q|B_{Lr/b}\cap H_\nu\cap E_{p,b}^c|\le 2^Q|B_L\cap H_\nu\cap E_{p,b}^c|.
 \end{split}
\end{equation}
By~\Cref{tangent_condition} and the definition of a tangent, there exist $L>0$ and a sequence $r_j\downarrow0$ such that
\begin{equation*}
 \lim_{j\to\infty}|B_L\cap H_\nu\cap E_{p,r_j}^c|>0.
\end{equation*}
For every $j$, choose a dyadic number $b_j$ such that $r_j\le b_j<2r_j$. By~\Cref{prop_tangents}, up to a subsequence, we may assume that $b_j\downarrow0$ and
\begin{equation*}
 \ind_{E_{p,b_j}}\longrightarrow\ind_F
 \qquad\text{in }L^1_{\loc}(\G)
\end{equation*}
for some $F\in\operatorname{Tan}(E,p)$. Passing to the limit in~\Cref{dyadic_comparison}, we obtain
\begin{equation*}
 |B_L\cap H_\nu\cap F^c|
 \ge 2^{-Q}\lim_{j\to\infty}|B_L\cap H_\nu\cap E_{p,r_j}^c|>0.
\end{equation*}
Thus,~\Cref{tangent_condition} holds with the tangent $F$ obtained along the dyadic scales $b_j$. Since $R_\nu(H_Y)=H_\nu$, we can choose $x_+\in\G$ such that
\begin{equation*}
 y(x_+)>0,\qquad R_\nu(x_+)\in\spt(\ind_{F^c}\dd g).
\end{equation*}
As in~\Cref{sec_changes_of_scale}, we may assume that $y(x_+)\ge4$. To keep the scales dyadic, we dilate $F$ by a power of two. Choose an integer $\ell$ such that
\begin{equation*}
 y(\delta_{2^\ell}(x_+))=2^\ell y(x_+)\ge4.
\end{equation*}
As observed in~\Cref{sec_tangents}, $\delta_{2^\ell}(F)$ is a tangent of $E$ at $p$ along the scales $2^{-\ell}b_j$. Since $R_\nu$ commutes with group dilations, we may therefore replace $F$, $x_+$ and $b_j$ by $\delta_{2^\ell}(F)$, $\delta_{2^\ell}(x_+)$ and $2^{-\ell}b_j$, respectively. We now set
\begin{equation*}
 \widetilde F=\exp(-2Y)\ast R_\nu^{-1}(F).
\end{equation*}
As observed in~\Cref{sec_free}, $\widetilde F$ has locally finite horizontal perimeter and constant horizontal inner normal $Y$. By~\Cref{prop_tangents}, $e\in\spt(\ind_F\dd g)$. Hence, by the choice of $x_+$, we have
\begin{equation*}
 \begin{split}
 \exp(-2Y)&\in\spt(\ind_{\widetilde F}\dd g),\\
 \exp(-2Y)\ast x_+&\in\spt(\ind_{\widetilde F^c}\dd g).
 \end{split}
\end{equation*}
These two points have heights $-2$ and $y(x_+)-2\ge2$, respectively. We can therefore apply~\Cref{detect}, and fix a positive integer $A$ sufficiently large that
\begin{equation}\label{tangent_density_gap}
 \mathcal G(\ind_{\widetilde F}\circ\Delta_A)=1.
\end{equation}
We now return to the blow-ups of $E$ at $p$. By the definition of $\widetilde F$, we have
\begin{equation*}
 \ind_{\widetilde F}\circ\Delta_A
 =\ind_F\circ R_\nu\circ L_{\exp(2Y)}\circ\Delta_A.
\end{equation*}
Composing $\ind_{E_{p,b_j}}$ with the same map, we obtain, for every $g\in\G$,
\begin{equation*}
 \begin{split}
 \ind_{E_{p,b_j}}\big(R_\nu(\exp(2Y)\ast\Delta_A(g))\big)
 &=\pE\big(p\ast\delta_{b_j}(R_\nu(\exp(2Y)\ast\Delta_A(g)))\big)\\
 &=\pE\big(p\ast\exp(2b_j\nu)\ast\Lambda_{\nu,Ab_j,b_j}(g)\big),
 \end{split}
\end{equation*}
where we used that $R_\nu(Y)=\nu$ and $D_{Ab_j,b_j}=\delta_{b_j}\circ\Delta_A$. Thus, if we set
\begin{equation*}
 q_j=p\ast\exp(2b_j\nu),
\end{equation*}
this composition is precisely the rescaling $f_{q_j}$ of $\pE$ associated with the anisotropic ball $\mathcal B_R(q_j,\nu;Ab_j,b_j)$. Since the map $R_\nu\circ L_{\exp(2Y)}\circ\Delta_A$ is independent of $j$ and has constant Jacobian, the convergence of $\ind_{E_{p,b_j}}$ to $\ind_F$ in $L^1_{\loc}(\G)$ yields
\begin{equation}\label{rescaling_convergence}
 f_{q_j}\longrightarrow\ind_{\widetilde F}\circ\Delta_A
 \qquad\text{in }L^1(B_N).
\end{equation}
As observed in~\Cref{sec_anisotropic_balls}, the set $\Delta_{1/A}(\widetilde F)$ has constant horizontal inner normal $Y$. Hence its characteristic function $\ind_{\widetilde F}\circ\Delta_A$ satisfies~\Cref{exact_conditions}, and consequently has vanishing defect. Recalling the continuity of the weight established in~\Cref{sec_dyadic_summability}, by~\Cref{weight,tangent_density_gap,rescaling_convergence} we obtain
\begin{equation*}
 \lim_{j\to\infty}\omega(f_{q_j})
 =\omega(\ind_{\widetilde F}\circ\Delta_A)=\frac13.
\end{equation*}
Since $d(p,q_j)=2b_j$ and the scales $b_j$ are dyadic, applying~\Cref{small_weights} with the integer $A$ chosen in~\Cref{tangent_density_gap}, we obtain
\begin{equation*}
 \omega(f_{q_j})<\frac16
\end{equation*}
for all sufficiently large $j$, a contradiction. This proves~\Cref{tangent_inclusion}. Since $\mu_{E^c}=\mu_E$, we may apply~\Cref{tangent_inclusion} to $E^c$ as well. The sets $E$ and $E^c$ have the same reduced boundary, with opposite horizontal inner normals. Moreover, $(E^c)_{p,r}=(E_{p,r})^c$ for every $r>0$, so that
\begin{equation*}
 F\in\operatorname{Tan}(E,p)\quad\Longleftrightarrow\quad
 F^c\in\operatorname{Tan}(E^c,p).
\end{equation*}
Hence, for $\mu_E$-almost every $p\in\partial_{\hhh}^*E$ and every $F\in\operatorname{Tan}(E,p)$, we have
\begin{equation*}
 H_{\nu_E(p)}\subseteq F,\qquad H_{-\nu_E(p)}\subseteq F^c,
\end{equation*}
up to Haar-null sets. Since $\Pi_{\nu_E(p)}$ is Haar-null, we conclude that
\begin{equation*}
 \operatorname{Tan}(E,p)=\{H_{\nu_E(p)}\}.
\end{equation*}
The relative compactness of the blow-ups in $L^1_{\loc}(\G)$ (see~\Cref{prop_tangents}) yields~\Cref{eq_flat}. 
\end{proof}

\raggedbottom
\bibliographystyle{abbrv}
\bibliography{biblio_carnot}

\end{document}